\PassOptionsToClass{11pt}{amsart}

\documentclass{amsart}

\usepackage{mathrsfs}
\usepackage{amssymb}
\usepackage{amsmath}
\usepackage{amsfonts}
\usepackage{mathtools}
\usepackage{geometry}
\usepackage[english]{babel}
\usepackage[algosection, ruled, vlined, linesnumbered]{algorithm2e}
\usepackage{enumitem}
\usepackage{tikz}
\usepackage[font={footnotesize}]{caption}
\usepackage{xcolor}
\usepackage{xparse}
\usepackage{bbm}
\usepackage{trimclip}
\usepackage{float}
\usepackage[LGR,OT1]{fontenc}
\usepackage{csquotes}
\usepackage[e]{esvect}
\usepackage{upgreek}
\usepackage{chngcntr}
\usepackage{datatool}
\usepackage{lastpage}
\usepackage{microtype}
\usepackage{xpatch}
\usepackage{etoolbox}
\usepackage{aliascnt}
\usepackage{subcaption}
\usepackage{url}
\usepackage[noadjust]{cite}
\usepackage{hyperref}
\usepackage[capitalise]{cleveref}

\hypersetup{
bookmarksopen=true,
bookmarksopenlevel=1,
colorlinks=true,
linkcolor=darkblue,
linktoc=page,
citecolor=darkblue,
urlcolor=black
}

\crefname{enumi}{}{}
\Crefname{enumi}{}{}

\crefname{appendix}{Appendix}{Appendices}
\Crefname{appendix}{Appendix}{Appendices}

\usetikzlibrary{math, calc, patterns.meta}

\makeatletter
\newcommand{\nAlph}[1]{\@Alph{#1}}
\newcommand{\nalph}[1]{\@alph{#1}}
\makeatother
\newcommand{\ngreekname}[1]{\ifcase#1\or alpha\or beta\or gamma\or delta\or varepsilon\or zeta\or eta\or vartheta\or iota\or kappa\or lambda\or mu\or nu\or xi\or omicron\or pi\or rho\or sigma\or tau\or upsilon\or phi\or chi\or psi\or omega\else \@ctrerr \fi}
\newcommand{\nGreekname}[1]{\ifcase#1\or Alpha\or Beta\or Gamma\or Delta\or Theta\or Lambda\or Pi\or Sigma\or Upsilon\or Phi\or Psi\or Omega\else \@ctrerr \fi}
\newcommand{\ngreek}[1]{\expandafter\csname\ngreekname{#1}\endcsname}
\newcommand{\nGreek}[1]{\expandafter\csname\nGreekname{#1}\endcsname}

\newcommand{\safeEdef}[2]{
	\ifcsname#1\endcsname
		\errmessage{Command \csname#1\endcsname already defined}
	\else
		\expandafter\edef\csname#1\endcsname{#2}
	\fi
}

\let\hbar\undefined
\newcount\tmp
\loop
\safeEdef{b\nAlph{\tmp}}{\noexpand\mathbb{\nAlph{\tmp}}}
\safeEdef{c\nAlph{\tmp}}{\noexpand\mathcal{\nAlph{\tmp}}}
\safeEdef{cc\nAlph{\tmp}}{\noexpand\mathscr{\nAlph{\tmp}}}
\safeEdef{\nalph{\tmp}hat}{\noexpand\hat{\nalph{\tmp}}}
\safeEdef{\nAlph{\tmp}hat}{\noexpand\hat{\nAlph{\tmp}}}
\safeEdef{\nalph{\tmp}bar}{\noexpand\overline{\nalph{\tmp}}}
\safeEdef{\nAlph{\tmp}bar}{\noexpand\overline{\nAlph{\tmp}}}
\safeEdef{\nalph{\tmp}tilde}{\noexpand\tilde{\nalph{\tmp}}}
\safeEdef{\nAlph{\tmp}tilde}{\noexpand\tilde{\nAlph{\tmp}}}
\safeEdef{\nalph{\tmp}vec}{\noexpand\vec{\nalph{\tmp}}}
\safeEdef{bf\nalph{\tmp}}{\noexpand\mathbf{\nalph{\tmp}}}
\safeEdef{frak\nalph{\tmp}}{\noexpand\mathfrak{\nalph{\tmp}}}
\safeEdef{frak\nAlph{\tmp}}{\noexpand\mathfrak{\nAlph{\tmp}}}
\safeEdef{txt\nAlph{\tmp}}{\noexpand\text{\nAlph{\tmp}}}
\safeEdef{txt\nalph{\tmp}}{\noexpand\text{\nalph{\tmp}}}
\advance\tmp by 1
\ifnum\tmp<27
\repeat

\newcount\tmp
\loop
\safeEdef{\ngreekname{\tmp}hat}{\noexpand\hat{\ngreek{\tmp}}}
\safeEdef{\ngreekname{\tmp}bar}{\noexpand\overline{\ngreek{\tmp}}}
\safeEdef{\ngreekname{\tmp}tilde}{\noexpand\tilde{\ngreek{\tmp}}}
\advance\tmp by 1
\ifnum\tmp<25
\repeat

\newcount\tmp
\loop
\safeEdef{\nGreekname{\tmp}hat}{\noexpand\hat{\nGreek{\tmp}}}
\safeEdef{\nGreekname{\tmp}bar}{\noexpand\overline{\nGreek{\tmp}}}
\safeEdef{\nGreekname{\tmp}tilde}{\noexpand\tilde{\nGreek{\tmp}}}
\advance\tmp by 1
\ifnum\tmp<12
\repeat

\newcommand{\eps}{\varepsilon}

\makeatletter
\NewDocumentCommand{\operator}{%
	m %
	m %
	m %
	m %
}{%
	\expandafter\def\csname #1\endcsname{\expandafter\@ifstar{\csname #1@star\endcsname}{\csname #1@nostar\endcsname}}
	\expandafter\NewDocumentCommand\csname #1@star\endcsname{ O{#2} m }{##1\mathopen{}\left#3##2\right#4\mathclose{}}
	\expandafter\NewDocumentCommand\csname #1@nostar\endcsname{ O{} O{#2} m }{##2\mathopen##1#3##3\mathclose##1#4}
}
\makeatother

\operator{pr}{\bP}{[}{]}
\operator{ex}{\bE}{[}{]}
\operator{set}{}{\{}{\}}

\makeatletter
\NewDocumentCommand{\coperator}{%
	m %
	m %
	m %
	m %
	m %
}{%
	\expandafter\def\csname #1\endcsname{\expandafter\@ifstar{\csname #1@star\endcsname}{\csname #1@nostar\endcsname}}
	\expandafter\NewDocumentCommand\csname #1@star\endcsname{ O{#2} m m }{##1\mathopen{}\left#3##2\mathrel{}\middle#4\mathrel{}##3\right#5\mathclose{}}
	\expandafter\NewDocumentCommand\csname #1@nostar\endcsname{ O{} O{#2} m m }{##2\mathopen##1#3##3\mathrel##1#4##4\mathclose##1#5}
}
\makeatother

\coperator{cpr}{\bP}{[}{|}{]}
\coperator{cex}{\bE}{[}{|}{]}
\DeclareMathDelimiter{\colonDelimiter}{\mathord}{operators}{"3A}{operators}{"3A}
\coperator{cset}{}{\{}{\colonDelimiter}{\}}
\coperator{ctup}{}{\lparen}{\colonDelimiter}{\rparen}

\DeclarePairedDelimiter{\paren}{\lparen}{\rparen}

\DeclarePairedDelimiter{\abs}{\lvert}{\rvert}
\DeclarePairedDelimiter{\floor}{\lfloor}{\rfloor}
\DeclarePairedDelimiter{\ceil}{\lceil}{\rceil}
\DeclarePairedDelimiter{\norm}{\lVert}{\rVert}

\newcommand{\rightharpoonupline}{\mathchoice%
	{\clipbox{{0.0\width} {0.3\height} {0.7\width} {-0.425\height}}{$\scriptstyle\rightharpoonup$}}
	{\clipbox{{0.0\width} {0.3\height} {0.7\width} {-0.425\height}}{$\scriptstyle\rightharpoonup$}}
	{\clipbox{{0.0\width} {0.4\height} {0.7\width} {-0.425\height}}{$\scriptscriptstyle\rightharpoonup$}}
	{\clipbox{{0.0\width} {0.4\height} {0.7\width} {-0.425\height}}{$\scriptscriptstyle\rightharpoonup$}}
}

\newcommand{\rightharpoonupend}{\mathchoice%
	{\clipbox{{.675\width} {0.3\height} 0pt {-0.425\height}}{$\scriptstyle\rightharpoonup$}}
	{\clipbox{{.675\width} {0.3\height} 0pt {-0.425\height}}{$\scriptstyle\rightharpoonup$}}
	{\clipbox{{.675\width} {0.4\height} 0pt {-0.425\height}}{$\scriptscriptstyle\rightharpoonup$}}
	{\clipbox{{.675\width} {0.4\height} 0pt {-0.425\height}}{$\scriptscriptstyle\rightharpoonup$}}
}
\makeatletter
\newcommand{\overrightharpoonup}[1]{\mathchoice%
	{\vbox{\m@th\ialign{##\cr$\displaystyle\hbox{$\displaystyle\rightharpoonupline$}\mkern-1mu\cleaders\hbox{$\displaystyle\mkern-2mu\rightharpoonupline$}\hfill\mkern-2mu\rightharpoonupend$\cr\noalign{\nointerlineskip\vspace{-0pt}}$\displaystyle #1$\cr}}}
	{\vbox{\m@th\ialign{##\cr$\textstyle\hbox{$\textstyle\rightharpoonupline$}\mkern-1mu\cleaders\hbox{$\textstyle\mkern-2mu\rightharpoonupline$}\hfill\mkern-2mu\rightharpoonupend$\cr\noalign{\nointerlineskip\vspace{-0pt}}$\textstyle #1$\cr}}}
	{\vbox{\m@th\ialign{##\cr$\scriptstyle\hbox{$\scriptstyle\rightharpoonupline$}\mkern-1mu\cleaders\hbox{$\scriptstyle\mkern-2mu\rightharpoonupline$}\hfill\mkern-2mu\rightharpoonupend$\cr\noalign{\nointerlineskip\vspace{-0pt}}$\scriptstyle #1$\cr}}}
	{\vbox{\m@th\ialign{##\cr$\scriptscriptstyle\hbox{$\scriptscriptstyle\rightharpoonupline$}\mkern-1mu\cleaders\hbox{$\scriptscriptstyle\mkern-2mu\rightharpoonupline$}\hfill\mkern-2mu\rightharpoonupend$\cr\noalign{\nointerlineskip\vspace{-0pt}}$\scriptscriptstyle #1$\cr}}}
}
\makeatother

\DeclareMathOperator{\dom}{dom}
\DeclareMathOperator{\im}{Im}
\DeclareMathOperator{\id}{id}
\newcommand{\eul}{\mathrm{e}}

\newcommand{\ind}{\mathbbm{1}}
\newcommand{\stand}{\text{ and }}

\newcommand{\qtand}{\quad\text{and}\quad}

\newcommand{\stforall}{\text{ for all }}
\newcommand{\stforsome}{\text{ for some }}
\operator{pri}{\bP_i}{[}{]}
\operator{exi}{\bE_i}{[}{]}

\renewcommand{\theta}{\vartheta}

\def\phi{\varphi}
\newcommand{\injection}{\hookrightarrow}

\newcommand{\stwith}{\text{ with }}
\makeatletter
\newcommand{\@pom}[2]{\phantom{#1-}\llap{\smash{\ooalign{$#1-$\cr\hidewidth\rotatebox[origin=c]{45}{$#1+$}\hidewidth\cr}}}}
\newcommand{\pom}{{\mathbin{\mathpalette\@pom\relax}}}
\makeatother

\newcommand{\comp}{{\mathsf{c}}}
\newcommand{\restr}[1][]{#1|}

\definecolor{darkblue}{rgb}{0,0,0.5}
\definecolor{darkgreen}{rgb}{0,0.5,0}

\newcommand{\defenv}[2]{%
	\newaliascnt{#1}{algocf}
	\newtheorem{#1}[#1]{#2}
	\aliascntresetthe{#1}
}
\defenv{proposition}{Proposition}
\defenv{lemma}{Lemma}
\defenv{observation}{Observation}
\defenv{corollary}{Corollary}
\defenv{conjecture}{Conjecture}
\defenv{theorem}{Theorem}

\newtheoremstyle{claim}{\medskipamount}{\medskipamount}{\itshape}{0pt}{\itshape}{.}{.5em}{}
\theoremstyle{claim}
\newtheorem{claim}{Claim}
\newcounter{claimanchor}
\AtBeginEnvironment{claim}{\stepcounter{claimanchor}}

\newcounter{proofdepth}
\AtBeginEnvironment{proof}{\stepcounter{proofdepth}}
\AtEndEnvironment{proof}{\addtocounter{proofdepth}{-1}\ifnum\value{proofdepth}=0\setcounter{claim}{0}\fi}
\crefname{claim}{Claim}{Claims}
\Crefname{claim}{Claim}{Claims}

\theoremstyle{definition}

\crefname{equation}{}{}
\Crefname{equation}{}{}

\newcommand{\crefpairconjunction}{ and~}
\newcommand{\crefmiddleconjunction}{, }
\newcommand{\creflastconjunction}{ and~}

\newcommand{\newCustomList}[2]{%
	\newlist{#1}{enumerate}{1}%
	\setlist[#1,1]{#2}%
	\expandafter\let\csname cref@#1i@marker\endcsname\relax%
	\crefformat{#1i}{##2##1##3\csname cref@#1i@marker\endcsname}%
	\Crefformat{#1i}{##2##1##3\csname cref@#1i@marker\endcsname}%
	\crefrangeformat{#1i}{##3##1##4--##5##2##6}%
	\Crefrangeformat{#1i}{##3##1##4--##5##2##6}%
	\crefmultiformat{#1i}%
		{##2##1##3}%
		{\crefpairconjunction##2##1##3}%
		{\crefmiddleconjunction##2##1##3}%
		{\creflastconjunction##2##1##3}%
	\Crefmultiformat{#1i}%
		{##2##1##3}%
		{\crefpairconjunction##2##1##3}%
		{\crefmiddleconjunction##2##1##3}%
		{\creflastconjunction##2##1##3}%
	\crefrangemultiformat{#1i}%
		{##3##1##4--##5##2##6}%
		{\crefpairconjunction##3##1##4--##5##2##6}%
		{\crefmiddleconjunction##3##1##4--##5##2##6}%
		{\creflastconjunction##3##1##4--##5##2##6}%
	\Crefrangemultiformat{#1i}%
		{##3##1##4--##5##2##6}%
		{\crefpairconjunction##3##1##4--##5##2##6}%
		{\crefmiddleconjunction##3##1##4--##5##2##6}%
		{\creflastconjunction##3##1##4--##5##2##6}%
}

\newenvironment{renumerate}{\begin{enumerate}[label=\textup{(\roman*)}, leftmargin=*, labelindent=0pt, align=right, widest={xx}]}{\end{enumerate}}

\numberwithin{equation}{section}

\allowdisplaybreaks

\renewcommand{\partial}{\rightsquigarrow}

\newcommand{\excl}[1]{\langle#1\rangle}

\newcommand{\medcdot}{\mathbin{\hbox{\scalebox{0.5}{$\bullet$}}}}
\newcommand{\pexcl}[1]{\langle#1\rangle_{\medcdot}}

\newlist{prenumerate}{enumerate}{1}
\setlist[prenumerate]{label=(\roman*),leftmargin=0pt,itemindent=*,itemsep=\medskipamount}
\newcommand{\cnt}{\#}

\newcommand{\cUtilde}{\tilde{\cU}}
\newcommand{\infnorm}[1]{\norm{#1}_\infty}

\title[Rota's basis conjecture for random trees]{Rota's basis conjecture for random trees}

\author[M.~K\"uhn]{Marcus K\"uhn}
\address{Institute for Applied Mathematics, University of Bonn, Germany}
\email{marcus.kuehn@uni-bonn.de}

\date{December 8, 2026}

\thanks{The research leading to these results was supported by the Deutsche Forschungsgemeinschaft (DFG, German Research Foundation) under Germany's Excellence Strategy – EXC-2047/2 – 390685813.}

\makeatletter
\pretocmd{\@settitle}{\vspace*{-22mm}}{}{}
\makeatother

\makeatletter
\let\original@ps@firstpage\ps@firstpage
\def\ps@firstpage{%
  \original@ps@firstpage
  \addtolength{\footskip}{0.2cm}%
}
\makeatother

\begin{document}

    \begin{abstract}
        We show that the conclusion of Rota's basis conjecture holds with high probability for trees chosen independently and uniformly at random.
        More specifically, we show that if~$\cT_1,\ldots,\cT_{n-1}$ are trees chosen independently and uniformly at random among all spanning trees on a vertex set~$V$ with~$n$ elements, then, with probability~$1-o(1)$, there exists a family~$(e_{i,j})_{i,j\in\set{1,\ldots,n-1}}$ of edges such that for all~$i\in\set{1,\ldots,n-1}$, the set~$\set{e_{i,1},\ldots,e_{i,n-1}}$ is the edge set of~$\cT_i$ and such that for all~$j\in\set{1,\ldots,n-1}$, the set~$\set{e_{1,j},\ldots,e_{n-1,j}}$ is the edge set of a spanning tree.
        This solves a problem of Sauermann.
        As part of our proof, we further obtain a deterministic version of our result for a large and natural class of pseudorandom families of trees.

        Our proof relies on reducing the question to a tripartite triangle decomposition problem.
        We then show that in weakly pseudorandom settings, triangle decompositions using only triangles from a prescribed collection exist.
    \end{abstract}

    \maketitle
    \enlargethispage*{0.5cm}

    \vspace{-5mm}

\section{Introduction}

In 1989, Rota conjectured that given any~$n$ bases~$B_1,\ldots,B_n$ of a matroid~$M$ of rank~$n$, it is possible to order the elements of each basis such that for all~$i\in\set{1,\ldots,n}$, the set of~$i$-th elements again forms a basis, see~\cite[Conjecture~4]{huang_rota:1989} and see for example~\cite{montgomery_sauermann:2025} for the definitions and a broader overview in the general setting.
We say that two sequences~$A_1,\ldots,A_n$ and~$B_1,\ldots,B_n$ of sets are \emph{transversal} if there exists a family~$(a_{i,j})_{i,j\in\set{1,\ldots,n}}$ of elements such that for all~$i\in\set{1,\ldots,n}$, the sequence~$a_{i,1},\ldots,a_{i,n}$ is an \emph{ordering} of~$A_i$, that is, a sequence without repetitions and~$\set{a_{i,1},\ldots,a_{i,n}}=A_i$, and such that for all~$j\in\set{1,\ldots,n}$, the sequence~$a_{1,j},\ldots,a_{n,j}$ is an ordering of~$B_j$.

\begin{conjecture}[Rota's basis conjecture]\label{conjecture: rota}
  Let~$B_1,\ldots,B_n$ denote bases of a matroid~$M$ of rank~$n$.
  Then, there exist bases~$C_1,\ldots,C_n$ of~$M$ such that~$B_1,\ldots,B_n$ and~$C_1,\ldots,C_n$ are transversal.
\end{conjecture}

Despite considerable effort, including a \enquote{Polymath} project~\cite{polymath12}, \cref{conjecture: rota} remains open.
Progress includes work on the Alon-Tarsi conjecture, see~\cite{drisko:1997,glynn:2010}, that translates into progress on~\cref{conjecture: rota} via the connection in~\cite{huang_rota:1989,onn:1997}, confirmation for certain special classes of matroids~\cite{geelen_humphries:2006,wild:1994}, a proof for the fractional version \cite{aharoni_berger:2006}, and several results concerning packing and covering relaxations of \cref{conjecture: rota}, see~\cite{aharoni_berger:2006,dong_geelen:2019,geelen_webb:2007,bucic_kwan_pokrovskiy_sudakov:2020,pokrovskiy:2025,aharoni_berger_guo_kotlar:2025}, including the recent asymptotic resolution of these relaxations~\cite{montgomery_sauermann:2025}.
For an algorithmic perspective and recent advancements there, see~\cite{arndt_moseley_pruhs_swamy_zlatin:2026}.
One important special class of matroids is that of graphic matroids.
Here, \cref{conjecture: rota} asserts the following.

\begin{conjecture}[Rota's basis conjecture for trees]\label{conjecture: rota tree}
  Let~$\cS_1,\ldots,\cS_{n-1}$ denote trees sharing a common vertex set of size~$n$.
  Then, there exist trees~$\cT_1,\ldots,\cT_{n-1}$ such that~$E(\cS_1),\ldots,E(\cS_{n-1})$ and~$E(\cT_1),\ldots,E(\cT_{n-1})$ are transversal.
\end{conjecture}

\cref{conjecture: rota tree} may also be formulated as follows.
Given trees~$\cS_1,\ldots,\cS_{n-1}$ sharing a common vertex set of size~$n$ that are each monochromatically edge-colored but with distinct colors across the different trees, in the edge-colored multigraph given by their union, there exist edge-disjoint rainbow spanning trees~$\cT_1,\ldots,\cT_{n-1}$, that is, edge-disjoint spanning trees that each contain exactly one edge of every color.
Such rainbow decomposition statements have also attracted considerable attention in the past, see for example the surveys~\cite{montgomery:2024,pokrovskiy:2022,sudakov:2024}.
Solving a problem of Sauermann~\cite{sauermann:2024}, we show that for large~$n$, \cref{conjecture: rota tree} is almost always true in the following sense.

\begin{theorem}\label{theorem: random trees}
  There exists~$n_0$ such that the following holds.
  Suppose that~$V$ is a set of size~$n\geq n_0$ and that~$\cS_1,\ldots,\cS_{n-1}$ is a sequence of trees chosen independently and uniformly at random among all trees on~$V$.
  Then, with probability at least~$1-\exp(-\log^{12/11} n)$, there exist trees~$\cT_1,\ldots,\cT_{n-1}$ such that~$E(\cS_1),\ldots,E(\cS_{n-1})$ and~$E(\cT_1),\ldots,E(\cT_{n-1})$ are transversal.
\end{theorem}

This type of probabilistic perspective in the context of Rota's basis conjecture reportedly dates back to a suggestion of Ferber, see~\cite{sauermann:2024}, concerning the special case of representable matroids.
This special case of \cref{conjecture: rota} asserts that given~$n$ bases~$B_1,\ldots,B_n$ of an~$n$-dimensional vector space, there exist bases~$C_1,\ldots,C_n$ such that~$B_1,\ldots,B_n$ and~$C_1,\ldots,C_n$ are transversal.
Following Ferber's suggestion, Sauermann~\cite{sauermann:2024} proved that this is true with probability~$1-o(1)$ if the bases~$B_1,\ldots,B_n$ are chosen independently and uniformly at random.

At the heart of our proof of \cref{theorem: random trees} lie a seed step and an extension step.
As our seed step, we find~$n-1$ suitable, well-distributed trees that, however, are not spanning but linearly sized.
Then, we translate the problem of finding suitable extensions of these trees into the language of triangle decompositions of tripartite graphs.
Here, a \emph{triangle decomposition} of a graph corresponds to a partition of its edge set into edge sets of triangles.
The existence of partitions of the edge set of a partite or non-partite graph or hypergraph into edge sets of copies of a fixed graph or hypergraph has been extensively studied, see~\cite{kirkman:1847,wilson:1972,wilson:1972b,wilson:1975,keevash:2014,keevash:2018,glock_kuehn_lo_osthus:2023,delcourt_postle:2024,henderson_postle:2025,delcourt_postle:2026}.

We prove an existence statement that guarantees triangle decompositions of tripartite graphs with almost equally sized partition classes using only triangles from a collection of specifically allowed triangles provided that certain pseudorandomness conditions are satisfied, see \cref{theorem: pseudorandom triangle decomposition} below.
The restriction of the set of triangles admissible for the decomposition shares some similarities with the admissibility restrictions in~\cite{kwan_sah_sawhney_simkin:2024} and, due to the shared partite setting, in particular~\cite{kwan_sah_sawhney_simkin:2023}.
Notably, our pseudorandomness is weaker than the pseudorandomness one would encounter when building a well-distributed collection of edge-disjoint triangles starting from a complete tripartite graph and also too weak to permit a direct application of for example the very general result~\cite[Theorem~7.6]{keevash:2018} (see also~\cite[Theorem~7.4]{keevash:2019}).
Such a weak notion of pseudorandomness is, however, crucial to allow an application in the auxiliary setting provided by our aforementioned translation and hence for our proof of \cref{theorem: random trees}.

As part of our proof of~\cref{theorem: random trees}, we show that a transversal collection of trees exists for all families of trees exhibiting certain pseudorandomness properties derived from our translation into the decomposition setting and our notion of pseudorandomness.
Our proof of \cref{theorem: random trees} then establishes that the class of those families of trees is natural in the sense that trees chosen uniformly at random typically exhibit the properties and it also establishes that this class is very large.

To state the decomposition theorem, we introduce the following definitions.
Formally, we define a \emph{tripartite graph} to be a graph~$\cG$ together with a partition~$V_1,V_2,V_3$ of~$V(\cG)$ into independent sets.
We call this partition the \emph{tripartition} of~$\cG$ and we say that~$\cG$ is an \emph{equitable} tripartite graph if~$\abs{\abs{V_i}-\abs{V_j}}\leq 1$ for all~$i,j\in\set{1,2,3}$.
We say that~$\cG$ is \emph{triangle-divisible} if for all~$i\in \set{1,2,3}$,~$u\in V_i$ and~$j,k\in\set{1,2,3}\setminus\set{i}$, we have~$\abs{N_\cG(u)\cap V_j}=\abs{N_\cG(u)\cap V_k}$ where we set~$N_\cG(u):=\cset{v\in V(\cG)}{\set{u,v}\in E(\cG)}$.
A \emph{triangle graph} for a graph~$\cG$ is a~$3$-uniform hypergraph~$\cH$ with~$V(\cH)=E(\cG)$ such that all edges of~$\cH$ are edge sets of triangles in~$\cG$.
We then use~$\cH^*$ to denote the~$3$-uniform hypergraph with~$V(\cH^*)=V(\cG)$ and~$E(\cH^*)=\cset{\set{u,v,w}}{\set{\set{u,v},\set{v,w},\set{u,w}}\in E(\cH)}$.
For a graph~$\cG$ and~$U\subseteq V(\cG)$, we set~$N_\cG(U):=\bigcap_{u\in U}\cset{v\in V(\cG)}{\set{u,v}\in E(\cG)}$ and for a~$3$-uniform hypergraph~$\cH$ and a set~$\set{U_1,\ldots,U_\ell}=U'$ of subsets of~$V(\cH)$ with~$\abs{U_1}=\ldots=\abs{U_\ell}=2$, we set~$N_\cH(U'):=\bigcap_{U\in U'}\cset{v\in V(\cH)}{ U\cup\set{v}\in E(\cH)}$.
For a collection~$\cA$ of subsets of a set~$X$ and~$\alpha\geq 0$, we say that~$\cA$ is~\emph{$\alpha$-thin} in~$X$ if for all~$U\subseteq X$ with~$U\notin \cA$ and~$\ell\geq 1$, we have~$\abs{\cset{V\in \cA}{U\subseteq V\stand \abs{V}=\abs{U}+\ell}}\leq \alpha\abs{X}^\ell$.
For~$\eps,\delta,p,q\in[0,1]$, an equitable tripartite graph~$\cG$ with tripartition~$V_1,V_2,V_3$ and~$n:=\floor{\abs{V(\cG)}/3}\geq 1$, and a triangle graph~$\cH$ for~$\cG$, we say that the pair~$(\cG,\cH)$ is~\emph{$(p,q,\eps,\delta)$-pseudorandom} if for all~$j\in\set{1,2,3}$, the following hold.
\begin{enumerate}[label=\textup{(P\arabic*)}]
  \item\label{item: pseudorandom vertices} For all~$U\subseteq V(\cG)\setminus V_j$ with~$1\leq \abs{U}\leq 2$, we have~$\abs{N_\cG(U)\cap V_j}=(1\pm\eps)p^{\abs{U}}n$.
  \item\label{item: pseudorandom regular} For all~$e\in E(\cG)$, we have~$d_\cH(e)=(1\pm\eps)p^2qn$.
  \item\label{item: pseudorandom extendable} There exists a collection~$\cF_j$ of subsets of~$V(\cG)\setminus V_j$ with~$\abs{F}\geq 3$ for all~$F\in\cF_j$ such that~$\cF_j$ is~$n^{-3/4}$-thin in~$V(\cG)\setminus V_j$ while for all nonempty~$E\subseteq E(\cG[V(\cG)\setminus V_j])$ with~$\abs{E},\abs{\bigcup_{e\in E}e}\leq 8$ and~$\bigcup_{e\in E}e\notin\cF_j$, we have~$\abs{N_{\cH^*}(E)}\geq \delta n$.
  \item\label{item: pseudorandom exceptions} For all~$e\in E(\cG)$, we have
  \begin{equation*}
    \abs{\cset{ f\in E(\cG) }{ \abs{e\cap f}=1\stand \abs{N_{\cH^*}(\set{e,f})}>(1+\eps)p^3q^2n }}\leq \eps n.
  \end{equation*}
\end{enumerate}

\begin{theorem}\label{theorem: pseudorandom triangle decomposition}
  For all~$\delta,p,q\in(0,1]$, there exists~$\eps_0\in(0,1)$ such that for all~$\eps\in(0,\eps_0)$, there exists~$n_0$ such that for all~$n\geq n_0$, the following holds.
  Suppose that~$\cG$ is a triangle-divisible equitable tripartite graph on~$n$ vertices and that~$\cH$ is a triangle graph for~$\cG$ such that~$(\cG,\cH)$ is~$(p,q,\eps,\delta)$-pseudorandom.
  Then, there exists a perfect matching in~$\cH$.
\end{theorem}

We remark that~\cref{theorem: pseudorandom triangle decomposition} can also be applied in the setting of Latin squares to obtain statements that, provided that suitable pseudorandomness conditions are satisfied, guarantee the existence of Latin squares completing a given partial Latin square using, in every cell, only a symbol from a list of admissible symbols given for that cell.
Similar statements already exist in the literature, see for example~\cite{andren_casselgren_carl_markstrom:2019,jain_pham:2024,keevash:2022}, so we omit explicit statements here.

\subsection{Outline of the paper}
After introducing some notation and terminology in \cref{section: notation}, we provide the aforementioned seed step and the translation into the tripartite setting in \cref{section: seeds}.
Then, in \cref{section: properties of trees}, we gather some properties of random trees which allow us to deduce \cref{theorem: random trees} from \cref{theorem: pseudorandom triangle decomposition} in \cref{section: growing}.
Finally, we dedicate \cref{section: triangle decompositions} to proving \cref{theorem: pseudorandom triangle decomposition} and close with some concluding remarks in \cref{section: concluding remarks}.

\section{Notation and terminology}\label{section: notation}
For~$n\geq 0$, an~\emph{$n$-set} is a set of size~$n$.
For integers~$m,n\geq 0$, we set~$[m;n]:=\set{m,\ldots,n}$ if~$m\leq n$ and~$[m;n]:=\emptyset$ if~$m>n$ and we set~$[n]:=[1;n]$.
For integers~$n,k_1,\ldots,k_\ell\geq 0$ with~$\sum_{i\in[\ell]} k_i=n$, we write~$\binom{n}{k_1,\ldots,k_\ell}$ for the multinomial coefficient~$\frac{n!}{k_1!\,\cdot\ldots\cdot k_\ell!}$.
For elements~$x_1,\ldots,x_n$ with~$n\geq 2$, we write~$x_1\ldots x_n$ for the set~$\set{x_1,\ldots,x_n}$ and whenever we do so, we do not use this notation for the elements~$x_1,\ldots,x_n$ (to ensure that, for example,~$x_1x_2x_3$ uniquely refers to~$\set{x_1,x_2,x_3}$ and not to~$\set{\set{x_1,x_2},x_3}$).
For a sequence~$A=a_1,\ldots,a_n$ and an element~$b$, we use~$A,b$ to denote the sequence~$a_1,\ldots,a_n,b$ and~$b,A$ to denote the sequence~$b,a_1,\ldots,a_n$. %
For sets~$A$ and~$B$, we write~$f\colon A\injection B$ to mean that~$f$ is an injection from~$A$ to~$B$.

For a hypergraph~$\cH$, we write~$V(\cH)$ or~$V_\cH$ for the vertex set of~$\cH$ and~$E(\cH)$ or~$E_\cH$ for the edge set of~$\cH$.
Furthermore, for a set~$E$ of edges of a hypergraph, we set~$V_E:=\bigcup_{e\in E}e$.
We say that a hypergraph~$\cF$ is a \emph{subgraph} of~$\cH$ if~$V_\cF\subseteq V_\cH$ and~$E_\cF\subseteq E_\cH$.
We write~$\cF\subseteq\cH$ to mean that~$\cF$ is a subgraph of~$\cH$.
For~$U\subseteq V_\cH$, we use~$\cH[U]$ to denote the subgraph induced by~$U$, that is, the subgraph with vertex set~$U$ and edge set~$\cset{e\in E_\cH}{e\subseteq U}$, and we set~$\cH-U:=\cH[V_\cH\setminus U]$.
For a set~$E$, we use~$\cH\setminus E$ to denote the subgraph with vertex set~$V_\cH$ and edge set~$E_\cH\setminus E$.
For hypergraphs~$\cH,\cH'$, we use~$\cH\cup\cH'$ to denote the hypergraph with vertex set~$V_\cH\cup V_{\cH'}$ and edge set~$E_\cH\cup E_{\cH'}$,~$\cH\cap\cH'$ to denote the hypergraph with vertex set~$V_\cH\cap V_{\cH'}$ and edge set~$E_\cH\cap E_{\cH'}$ and we set~$\cH\setminus\cH':=\cH\setminus E_{\cH'}$.
Note that~$V_{\cH\setminus\cH'}=V_\cH$.
We extend such notions and notations introduced for graphs to tripartite graphs in the natural way, so, for example, for a tripartite graph~$\cG$ with tripartition~$V_1,V_2,V_3$ and~$U\subseteq V_\cG$, we use~$\cG-U$ to denote the tripartite graph~$\cG-U$ with tripartition~$V_1\setminus U,V_2\setminus U,V_3\setminus U$.
For~$k\geq 1$, a hypergraph~$\cH$ is~\emph{$k$-uniform} if~$\abs{e}=k$ holds for all~$e\in E(\cH)$. %
For a hypergraph~$\cH$ and~$v\in V_\cH$, we set~$d_\cH(v):=\abs{\cset{e\in E_\cH}{v\in e}}$ and we set~$\Delta(\cH):=\max_{v\in V_\cH}d_\cH(v)$ if~$V_\cH\neq\emptyset$ and~$\Delta_2(\cH):=\max_{U\subseteq V_\cH\colon\abs{U}=2}\abs{\cset{e\in E_\cH}{U\subseteq e}}$ if~$\abs{V_\cH}\geq 2$.
For a graph~$\cG$ and~$u\in V_\cG$, we set~$N_\cG(u):=\cset{v\in V_\cG}{uv\in E_\cG}$ and for a nonempty set~$U=\set{u_1,\ldots,u_\ell}\subseteq V_\cG$, we set~$N_\cG(U):=N_\cG(u_1,\ldots,u_\ell):=\bigcap_{u\in U}N_\cG(u)$ and~$d_\cG(U):=d_\cG(u_1,\ldots,u_\ell):=\abs{N_\cG(U)}$.
For a~$3$-uniform hypergraph~$\cH$ and~$U\subseteq V_\cH$ with~$\abs{U}=2$, we set~$N_\cH(U):=\cset{v\in V_\cH}{U\cup \set{v}\in E_\cH}$ and~$d_\cH(U):=\abs{N_\cH(U)}$ and for a nonempty set~$U'=\set{U_1,\ldots,U_\ell}$ of subsets of~$V_\cH$ with~$\abs{U_1}=\ldots=\abs{U_\ell}=2$, we set~$N_\cH(U'):=N_\cH(U_1,\ldots,U_\ell):=\bigcap_{U\in U'}N_\cH(U)$ and~$d_\cH(U'):=d_\cH(U_1,\ldots,U_\ell):=\abs{N_\cH(U')}$.

\section{Planting seeds}\label{section: seeds}

Here, our aim is to translate a setting as in \cref{theorem: random trees} given by a sequence~$S$ of random trees into a tripartite graph setting such that a matching as in \cref{theorem: pseudorandom triangle decomposition}, which itself corresponds to a triangle decomposition of the graph, corresponds to a sequence~$T$ of trees as desired.
During this translation, we introduce additional structure which is not inherent to the initial setting.
Firstly, we choose \emph{roots} for all trees we consider, thereby also giving their edges a \emph{direction} towards the root.
Secondly, given the trees in~$S$, we fix what we refer to as a \emph{transversal seed} for the trees in~$T$, which partially determines their structure.
More specifically, triangle decompositions in the tripartite setting we construct correspond to extensions of the non-spanning trees that form the transversal seed.
There is some freedom to make different choices; however, for our proof, it is crucial that, given the initial random trees, the choices typically lead to a setting as in \cref{theorem: pseudorandom triangle decomposition}.

Formally, it is convenient to consider the following notion of a directed rooted tree with nonempty edge set. 
A function~$f$ is a \emph{rooted tree} if there exists~$r\in\im(f)$ with~$\im(f)\setminus\dom(f)=\set{r}$ such that for all~$v\in\dom(f)$, we have~$f^\ell(v)=r$ for some~$\ell\geq 1$, where we use~$f^\ell$ to denote the~$\ell$-fold composition of~$f$ with itself.
We say that~$r$ is the \emph{root} of~$f$, that~$V_f:=\dom(f)\cup\im(f)=\dom(f)\cup\set{r}$ is the vertex set of~$f$ and that~$f$ is a rooted tree \emph{on}~$V_f$.
We may think of the pairs~$(v,f(v))$ with~$v\in \dom(f)$ as the (directed) edges of the rooted tree~$f$.

We extend the term \emph{transversal} to the setting of rooted trees as follows.
For two sequences~$F=f_1,\ldots,f_k$ and~$G=g_1,\ldots,g_\ell$ of rooted trees, we say that~$F$ and~$G$ are \emph{transversal} via a sequence~$\gamma_1,\ldots,\gamma_\ell$ of functions if for all~$i\in[\ell]$, the function $\gamma_i$ is an injection from~$\dom(g_i)$ to~$[k]$ with~$g_i(u)=f_{\gamma_i(u)}(u)$ for all~$u\in\dom(g_i)$ while for all distinct~$i,j\in[\ell]$ and~$u\in\dom(\gamma_i)\cap\dom(\gamma_j)$, we have~$\gamma_i(u)\neq\gamma_j(u)$.
We say that~$F$ and~$G$ are \emph{transversal} if such a sequence~$\gamma_1,\ldots,\gamma_\ell$ exists.
A convenient point of view here is to think of each of the rooted trees~$f_c$ with~$c\in[k]$ as a rooted tree whose edges have color~$c$.
Then, the rooted trees~$g_i$ with~$i\in[\ell]$ are assembled using these colored edges such that in a single rooted tree, no color is repeated and such that across all rooted trees, no colored edge is used twice.
For~$i\in[\ell]$, the role of the function~$\gamma_i$ is to map a vertex~$u$ to the color of the unique outgoing edge of~$u$ in~$g_i$.
Together with~$f_1,\ldots,f_k$, the function~$\gamma_i$ fully determines~$g_i$.
Our notation is usually inspired by this edge-coloring perspective. 

For a given sequence of rooted trees~$F$ and a transversal seed in the form of another sequence~$G$ of trees, we are now ready to define the corresponding tripartite setting.
If~$F=f_1,\ldots,f_k$ is a sequence of rooted trees on a common vertex set~$V$,~$G=g_1,\ldots,g_\ell$ a sequence of rooted trees on subsets of~$V$ and~$\Gamma=\gamma_1,\ldots,\gamma_\ell$ a sequence of functions such that~$F$ and~$G$ are transversal via~$\Gamma$, we define the \emph{associated} tripartite graph~$\cG$ with tripartition~$V_1,V_2,V_3$ and triangle graph~$\cH$ for~$\cG$ as follows.
First, for all~$\ell\geq 1$, we fix an~$\ell$-set~$I_\ell$ disjoint from~$[\ell]$ and a bijection between~$[\ell]$ and~$I_\ell$.
For~$i\in[\ell]$, we write~$\ihat$ for the image of~$i$.
Then, assuming that~$V$,~$[k]$, and~$I_\ell$ are disjoint, we choose~$\cG$ and~$\cH$ such that we have
\begin{equation*}
  \begin{gathered}
    V_1=V,\quad
    V_2=[k],\quad
    V_3=I_\ell,\\
    \begin{aligned}
    E_\cG&=\cset{ \set{ u,c } }{ u\in\dom(f_c)\stand c\in V_2\setminus\cset{\gamma_i(u)}{i\in[\ell]\stand  u\in\dom(\gamma_i)} }\\&\hspace{3cm}{}\cup \cset{ \set{u,\ihat} }{ u\in V_1\setminus V_{g_i}\stand i\in [\ell] }\cup
    \cset{ \set{c,\ihat} }{ c\in V_2\setminus \im(\gamma_i)\stand i\in [\ell]},
    \end{aligned}\\
    E_{\cH^*}=\cset{ \set{ u,c,\ihat }\subseteq V_\cG }{ \set{u,c},\set{u,\ihat},\set{c,\ihat}\in E_\cG\stand f_c(u) \in \dom(g_i) }.
  \end{gathered}
\end{equation*}
If~$k=\ell=\abs{V}-1$, for~$\eps,\delta,p,q\in[0,1]$, we say that~$(F,G,\Gamma)$ is~\emph{$(p,q,\eps,\delta)$-pseudorandom} if~$(\cG,\cH)$ is~$(p,q,\eps,\delta)$-pseudorandom.
First, in \cref{lemma: triangle divisible}, we observe that the associated tripartite graph defined this way is triangle-divisible in the relevant setting.
Then, we turn to \cref{theorem: seed extension}, which is a consequence of \cref{theorem: pseudorandom triangle decomposition} and guarantees that, in pseudorandom settings given by a sequence of rooted trees~$F$ on a common vertex set~$V$ and a sequence of rooted trees~$G$ such that~$F$ and~$G$ are transversal, the trees in~$G$ can be extended to trees with vertex set~$V$ while maintaining the property of being transversal.

\begin{lemma}\label{lemma: triangle divisible}
  Let~$n\geq 2$ and consider an~$n$-set~$V$ disjoint from~$[n-1]$.
  Suppose that~$F=f_1,\ldots,f_{n-1}$ is a sequence of rooted trees on~$V$ with distinct roots, that~$G=g_1,\ldots,g_{n-1}$ is a sequence of rooted trees on subsets of~$V$ such that for all~$i\in[n-1]$, the rooted trees~$f_i$ and~$g_i$ have the same root and that~$\Gamma=\gamma_1,\ldots,\gamma_{n-1}$ is a sequence of functions such that~$F$ and~$G$ are transversal via~$\Gamma$.
  Let~$\cG$ denote the tripartite graph associated with~$F$,~$G$, and~$\Gamma$.
  Then,~$\cG$ is triangle-divisible.
\end{lemma}
\begin{proof}
  For~$c\in[n-1]$, let~$r_c$ denote the root of~$f_c$ and let~$R:=\set{r_1,\ldots,r_{n-1}}$.
  First, consider~$u\in V$.
  Let~$X:=\cset{\gamma_i(u)}{i\in[n-1]\stand u\in\dom(\gamma_i)}$ and~$Y:=\cset{ i\in[n-1] }{ u\in \dom(g_i) }$.
  Observe that if~$u\in R$, then we have~$\abs{N_\cG(u)\cap [n-1]}=n-2-\abs{X}$ as well as~$\abs{N_\cG(u)\cap I_{n-1}}=n-2-\abs{Y}$ and if~$u\notin R$, then we have~$\abs{N_\cG(u)\cap [n-1]}=n-1-\abs{X}$ as well as~$\abs{N_\cG(u)\cap I_{n-1}}=n-1-\abs{Y}$.
  Hence, our goal is to show that in any case, we have~$\abs{X}=\abs{Y}$.
  Choose~$\beta\colon X\to Y$ such that for all~$c\in X$, we have~$\gamma_{\beta(c)}(u)=c$.
  Then,~$\beta$ is a bijection, so we have~$\abs{X}=\abs{Y}$.

  Next, consider~$c\in [n-1]$.
  Now, let~$X:=\cset{ u }{ c\in\cset{\gamma_i(u)}{i\in[n-1]\stand u\in\dom(\gamma_i)} }$ and~$Y:=\cset{ i\in[n-1] }{ c\in\im(\gamma_i) }$.
  Observe that~$\abs{N_\cG(c)\cap V}=n-1-\abs{X}$ and~$\abs{N_\cG(c)\cap I_{n-1}}=n-1-\abs{Y}$.
  Now, choose~$\beta\colon X\to Y$ such that for all~$u\in X$, we have~$\gamma_{\beta(u)}(u)=c$.
  Similarly as above,~$\beta$ is a bijection, so we have~$\abs{X}=\abs{Y}$.

  Finally, consider~$\ihat\in I_{n-1}$.
  Observe that~$\abs{N_\cG(\ihat)\cap V}=n-1-\abs{\dom(g_i)}$ and~$\abs{N_\cG(\ihat)\cap [n-1]}=n-1-\abs{\im(\gamma_i)}$. Since~$\gamma_i$ is a bijection between~$\dom(g_i)=\dom(\gamma_i)$ and~$\im(\gamma_i)$, this yields~$\abs{N_\cG(\ihat)\cap V}=\abs{N_\cG(\ihat)\cap [n-1]}$.
\end{proof}

\begin{theorem}\label{theorem: seed extension}
  For all~$\delta,p,q\in(0,1]$, there exists~$\eps_0\in(0,1)$ such that for all~$\eps\in(0,\eps_0)$, there exists~$n_0$ such that for all~$n\geq n_0$, the following holds.
  Suppose that~$F=f_1,\ldots,f_{n-1}$ is a sequence of rooted trees on an~$n$-set~$V$ with distinct roots, that~$G=g_1,\ldots,g_{n-1}$ is a sequence of rooted trees on subsets of~$V$ such that for all~$i\in[n-1]$, the rooted trees~$f_i$ and~$g_i$ have the same root and that~$\Gamma=\gamma_1,\ldots,\gamma_{n-1}$ is a sequence of functions such that~$F$ and~$G$ are transversal via~$\Gamma$.
  Suppose that~$(F,G,\Gamma)$ is~$(p,q,\eps,\delta)$-pseudorandom.
  Then, there exists a sequence~$G'=g_1',\ldots,g_{n-1}'$ of rooted trees on~$V$ and a sequence of functions~$\Gamma'=\gamma_1',\ldots,\gamma_{n-1}'$ such that~$F$ and~$G'$ are transversal via~$\Gamma'$ and such that for all~$i\in[n-1]$, the rooted trees~$f_i$ and~$g_i'$ have the same root and we have~$g_i'\restr_{\dom(g_i)}=g_i$ and~$\gamma_i'\restr_{\dom(\gamma_i)}=\gamma_i$.
\end{theorem}

\begin{proof}
  We employ \cref{theorem: pseudorandom triangle decomposition} and then describe a construction that turns a perfect matching as provided by this theorem into sequences as desired.

  In detail, we argue as follows assuming that~$\eps\in (0,1)$ is sufficiently small in terms of~$\delta,p,q$ and that~$n$ is sufficiently large in terms of~$\eps$.
  We may assume that~$V$,~$[n-1]$, and~$I_{n-1}$ are disjoint.
  Let~$\cG$ with tripartition~$V,[n-1],I_{n-1}$ denote the tripartite graph and let~$\cH$ denote the triangle graph for~$\cG$ associated with~$F$,~$G$, and~$\Gamma$.
  By \cref{lemma: triangle divisible}, we may apply \cref{theorem: pseudorandom triangle decomposition} to obtain a perfect matching~$M$ in~$\cH$.
  For all~$i\in[n-1]$, using~$r_i$ to denote the root of~$f_i$, we choose~$\gamma_i'\colon V\setminus\set{r_i}\to[n-1]$ with~$\gamma_i'\restr_{\dom(\gamma_i)}=\gamma_i$ such that for all~$u\in V\setminus V_{g_i}$, the set~$\set{u,\gamma_i'(u),\ihat}$ is the vertex set of a triangle~$\cT$ with~$E_\cT\in M$.
  Then, we choose~$g_i'\colon V\setminus\set{r_i}\to V$ with~$g_i'(u)=f_{\gamma_i'(u)}(u)$ for all~$u\in V\setminus\set{r_i}$.
  It remains to verify that~$G':=g_1',\ldots,g_{n-1}'$ and~$\Gamma':=\gamma_1',\ldots,\gamma_{n-1}'$ are as desired.

  \begin{claim}\label{claim: is a tree}
    Let~$i\in[n-1]$.
    Then,~$g_i'$ is a rooted tree with root~$r_i$.
  \end{claim}

  \begin{proof}
    Fix~$u\in V\setminus\set{r_i}$.
    We wish to show that there exists~$\ell\geq 1$ with~$(g_i')^\ell(u)=r_i$.
    Since~$g_i$ is a rooted tree, we may assume~$u\notin V_{g_i}$.
    By construction of~$\cH^*$, we have~$g_i'(u)=f_{\gamma_i'(u)}(u)\in \dom(g_i)$, so there exists~$\ell\geq 1$ with~$g_i^\ell(g_i'(u))=r_i$ and thus~$(g_i')^{\ell+1}(u)=r_i$.
  \end{proof}

  \begin{claim}\label{claim: is injective}
    Let~$i\in[n-1]$.
    Then,~$\gamma_i'$ is injective.
  \end{claim}

  \begin{proof}
    Fix distinct~$u,v\in V\setminus\set{r_i}$.
    We wish to show that~$\gamma_i'(u)\neq\gamma_i'(v)$.
    Since~$\gamma_i$ is injective, we may assume~$u\notin V_{g_i}$.
    By construction of~$\cG$, for all~$w\in V\setminus V_{g_i}$, we have~$\gamma_i'(w)\notin \im(\gamma_i)$, so we may assume~$u,v\notin V_{g_i}$.
    Then,~$\gamma_i'(u)\neq\gamma_i'(v)$ follows from the fact that~$M$ is a matching in~$\cH$.
  \end{proof}

  \begin{claim}\label{claim: distinct images}
    Consider distinct~$i,j\in[n-1]$ and let~$u\in\dom(\gamma_i')\cap\dom(\gamma_j')$.
    Then,~$\gamma_i'(u)\neq\gamma_j'(u)$.
  \end{claim}

  \begin{proof}
    Since~$\gamma_i(u)\neq\gamma_j(u)$ holds for all~$u\in\dom(\gamma_i)\cap\dom(\gamma_j)$, we may assume~$u\notin\dom(\gamma_i)$.
    By construction of~$\cG$, for all~$v\in\dom(\gamma_i')\cap \dom(\gamma_j)$, we have~$\gamma_i'(v)\neq \gamma_j(v)$, so we may additionally assume~$u\notin\dom(\gamma_j)$.
    Then,~$\gamma_i'(u)\neq\gamma_j'(u)$ follows from the fact that~$M$ is a matching in~$\cH$.
  \end{proof}

  \cref{claim: is a tree,claim: is injective,claim: distinct images} show that~$F$ and~$G'$ are transversal via~$\Gamma'$.
\end{proof}

\begin{figure}[H]
  \begin{subfigure}{0.24\textwidth}
    \includegraphics{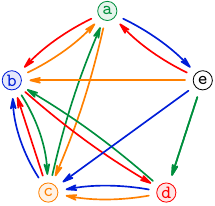}
    \caption{}
    \label{figure: trees}
  \end{subfigure}
  \hfill
  \begin{subfigure}{0.24\textwidth}
    \includegraphics{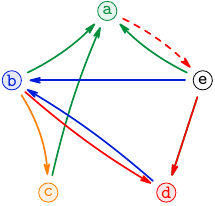}
    \caption{}
    \label{figure: seed of trees}
  \end{subfigure}
  \hfill
  \begin{subfigure}{0.24\textwidth}
    \includegraphics{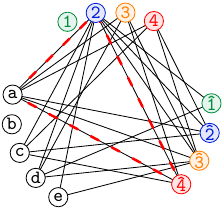}
    \caption{}
    \label{figure: graph}
  \end{subfigure}
  \hfill
  \begin{subfigure}{0.24\textwidth}
    \includegraphics{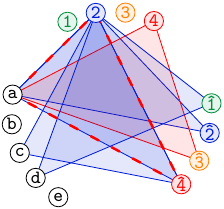}
    \caption{}
    \label{figure: triangle graph}
  \end{subfigure}
  \caption{\subref{figure: trees} Four rooted trees with vertex set~$\{a,b,c,d,e\}$ and distinct roots,~\subref{figure: seed of trees} the rooted trees belonging to the corresponding transversal seed,~\subref{figure: graph} the associated tripartite graph and~\subref{figure: triangle graph} the hypergraph~$\cH^*$ for the associated triangle graph~$\cH$. Choosing the dashed triangle as an element of a matching in the triangle graph corresponds to augmenting the red rooted tree with the dashed edge.%
  \label{figure: seed}
  }
\end{figure}

To employ \cref{theorem: seed extension} to find a sequence of trees as necessary to prove \cref{theorem: random trees}, we require a construction of a sequence of trees~$G$ as in \cref{theorem: seed extension}.
To this end, for a sequence~$F=f_1,\ldots,f_k$ of rooted trees on a set~$V$ disjoint from~$[k]$, we define
\begin{equation*}
  \begin{gathered}
    \excl{F}:=\set*{\setlength{\arraycolsep}{0pt}\begin{array}{ll}(u,c,f_c(u))\in V\times[k]\times V \mathrel{}\colonDelimiter\mathrel{}& f_c(v)\neq f_c(u)\stforall v\neq u\stwith v\in\dom(f_c)\\&\quad\text{and } f_d(u)\neq f_c(u)\stforall d\neq c\stwith u\in\dom(f_d) \end{array}},\\
    \excl{F}_1:=\cset{(c,v)}{(u,c,v)\in\excl{F}\stforsome u\in V},\\
    \excl{F}_2:=\cset{(u,v)}{(u,c,v)\in\excl{F}\stforsome c\in [k]},\\
    \excl{F}_3:=\cset{(u,c)}{(u,c,v)\in\excl{F}\stforsome v\in V},\\
    \pexcl{F}:=\excl{F}_1\cup\excl{F}_2\cup\excl{F}_3.
  \end{gathered}
\end{equation*}
Furthermore, for~$u,v\in V$, we write~$(u,v)\in F$ to mean that there exists~$c\in[k]$ with~$f_c(u)=v$.
Assuming that the trees in~$F$ have distinct roots, the \emph{transversal seed} for~$F$ is given by the sequences~$G=g_1,\ldots,g_k$ and~$\Gamma=\gamma_1,\ldots,\gamma_k$ of functions, which given~$F$ we construct as follows.
For all~$i\in[k]$, using~$r_i$ to denote the root of~$f_i$, we choose~$\gamma_i$ as a function with domain~$\cset{ u\in V }{ (u,r_i)\in\pexcl{F} }$ such that for all~$u\in V$ with~$(u,r_i)\in\pexcl{F}$, the image~$\gamma_i(u)$ is the unique color~$c\in[k]$ with~$(u,c,r_i)\in\excl{F}$.
Then, we choose~$g_i$ as the function with domain~$\dom(\gamma_i)$ and constant value~$r_i$, see~\cref{figure: seed}.
Note that if the functions~$g_i$ with~$i\in[k]$ have nonempty domain, then~$F$ and~$G$ are transversal via~$\Gamma$.
Then, for~$\eps,\delta,p,q\in[0,1]$, we say that~$F$ is~\emph{$(p,q,\eps,\delta)$-pseudorandom} if~$(F,G,\Gamma)$ is~$(p,q,\eps,\delta)$-pseudorandom.

We remark that other constructions could be used to define the transversal seed.
The crucial property that we rely on in our proof of \cref{theorem: random trees} is merely that for a sequence of rooted trees on a common vertex set with prescribed distinct roots but otherwise chosen independently uniformly at random, this construction leads to~$(F,G,\Gamma)$ being~$(p,q,\eps,\delta)$-pseudorandom for suitable~$\eps,\delta,p,q$ with high probability.

Relying on the above definitions, we formulate the following immediate consequence of \cref{theorem: seed extension}.

\begin{theorem}\label{theorem: pseudorandom transversal trees}
  For all~$\delta,p,q\in(0,1]$, there exists~$\eps_0\in(0,1)$ such that for all~$\eps\in(0,\eps_0)$, there exists~$n_0$ such that for all~$n\geq n_0$, the following holds.
  Suppose that~$F=f_1,\ldots,f_{n-1}$ is a~$(p,q,\eps,\delta)$-pseudorandom sequence of rooted trees on an~$n$-set~$V$ with distinct roots.
  Then, there exists a sequence~$G=g_1,\ldots,g_{n-1}$ of rooted trees on~$V$ such that~$F$ and~$G$ are transversal and such that for all~$c\in[n-1]$, the rooted trees~$f_c$ and~$g_c$ have the same root.
\end{theorem}

\begin{proof}
  This is an immediate consequence of \cref{theorem: seed extension}.
\end{proof}

\section{Properties of random trees}\label{section: properties of trees}

To conclude \cref{theorem: random trees} from \cref{theorem: pseudorandom transversal trees}, we show that, assuming a suitable choice of roots, the random setting typically, that is with high probability, yields a setting as in \cref{theorem: pseudorandom transversal trees}.
To enter the rooted setting, we simply choose distinct roots from the underlying vertex set for the trees and then consider a sequence of rooted trees chosen independently uniformly at random from all rooted trees with the given vertex set and root.
To show that such a sequence typically exhibits the desired properties, we rely on several insights concerning randomly chosen rooted trees that we present in this section.

Here, we generally bound and estimate probabilities of events, often directly related to the transversal seed construction from~\cref{section: seeds}, that are given by statements concerning the simultaneous existence and non-existence of given edges in rooted trees chosen uniformly at random among all rooted trees on a given vertex set with a given root.
First, we consider the setting of a single such random rooted tree (\cref{lemma: tree avoiding,lemma: tree degree bounds,lemma: exclusivity single,lemma: tree probability,lemma: tree probability vertices}), then the setting of multiple such random trees (\cref{lemma: two avoiding,lemma: tree block probability,lemma: exclusivity block,lemma: colors avoiding}).
Towards the end of this section, these insights allow us to prove the crucial statements that guarantee the desired regularity and extendability properties with high probability (\cref{lemma: triangle pseudorandomness,lemma: pseudorandom exceptions}).

For some of our estimates, we rely on Cayley's formula for the number of rooted trees on an~$n$-set (see \cref{theorem: cayley}), and some of our arguments employ Chernoff's inequality (see \cref{lemma: chernoff}) or McDiarmid's inequality (see \cref{lemma: mcdiarmid}).

\begin{lemma}[Cayley's formula~\cite{cayley:1889}]\label{theorem: cayley}
  Let~$n\geq 2$, let~$V$ denote an~$n$-set and let~$r\in V$.
  Then, the number of rooted trees on~$V$ with root~$r$ is~$n^{n-2}$.
\end{lemma}

\begin{lemma}[Chernoff's inequality]\label{lemma: chernoff}
  Suppose that~$X$ is a sum of independent Bernoulli random variables.
  Then, for all~$\delta\geq 0$,
  \begin{equation*}
    \pr{X\geq (1+\delta)\ex{X}}\leq \exp\paren[\bigg]{-\frac{\delta^2}{2+\delta}\ex{X}}
  \end{equation*}
  and, if~$0\leq \delta\leq 1$, then
  \begin{equation*}
    \pr{X\leq (1-\delta)\ex{X}}\leq \exp\paren[\bigg]{-\frac{\delta^2}{2}\ex{X}}.
  \end{equation*}
\end{lemma}

\begin{lemma}[McDiarmid's inequality]\label{lemma: mcdiarmid}
  Suppose that~$X_1,\ldots,X_n$ are independent random variables such that for all~$i\in[n]$, the random variables~$X_i$ takes values in a set~$\Lambda_i$.
  Let~$\Lambda:=\prod_{i\in[n]}\Lambda_i$ and~$f\colon\Lambda\to \bR$.
  For all~$i\in[n]$, suppose that changing the~$i$-the element of~$x\in \Lambda$ changes~$f(x)$ by at most~$c_i> 0$.
  Then, for all~$t\geq 0$
  \begin{equation*}
    \pr{\abs{f(X_1,\ldots,X_n)-\ex{f(X_1,\ldots,X_n)}}\geq t}\leq 2\exp\paren[\bigg]{-\frac{2t^2}{\sum_{i\in[n]}c_i^2}}.
  \end{equation*}
\end{lemma}

\begin{lemma}\label{lemma: tree avoiding}
  For all~$k\geq 0$, there exists~$n_0$ such that for all~$n\geq n_0$, the following holds.
  Let~$V$ denote an~$n$-set and let~$r\in V$.
  Suppose that~$f$ is chosen uniformly at random among all rooted trees on~$V$ with root~$r$.
  Consider distinct pairs~$(u_1,v_1),\ldots,(u_{kn},v_{kn})\in V^2$.
  Then, with probability at least~$1-\exp(-\log^{3/2} n)$, we have~$\abs{\cset{ i\in[kn] }{ u_i\in\dom(f)\stand f(u_i)=v_i }}\leq\log^2 n$.
\end{lemma}

\begin{proof}
  We instead consider a function~$f'\colon V\setminus\set{r}\to V$ where for all~$u\in V\setminus\set{r}$, the image~$f'(u)$ is chosen independently uniformly at random.
  Since the probability that~$f'$ is a rooted tree turns out to be sufficiently high, our insights concerning~$f'$ imply the desired statement.

  In detail, we argue as follows assuming that~$n$ is sufficiently large in terms of~$k$.
  Let~$\cG$ denote the event that~$f'$ is a rooted tree on~$V$.
  Note that for all sets~$F$ of functions from~$V\setminus\set{r}$ to~$V$, we have~$\pr{f\in F}=\cpr{f'\in F}{\cG}\leq \pr{f'\in F}/\pr{\cG}$.
  Thus, since \cref{theorem: cayley} entails~$\pr{\cG}=1/n$, it suffices to show that with probability at least~$1-\exp(-\log^{5/3} n)$, we have~$I:=\abs{\cset{ i\in[kn] }{ u_i\in\dom(f)\stand f'(u_i)=v_i }}\leq\log^2 n$.
  The random variable~$I$ is the sum of the indicator random variables of the independent events~$\set{f'(u)\in \cset{v_i}{u_i=u}}$ where~$u\in \set{u_1,\ldots,u_{kn}}\setminus\set{r}$, so by choice of~$f'$, we have~$\ex{I}\leq k$ and therefore from \cref{lemma: chernoff}, we obtain~$\pr{I\geq\log^2 n}\leq \exp(-\log^{5/3} n)$.
\end{proof}

\begin{lemma}\label{lemma: tree degree bounds}
  There exists~$n_0$ such that for all~$n\geq n_0$, the following holds.
  Let~$V$ denote an~$n$-set and let~$r\in V$.
  Suppose that~$f$ is chosen uniformly at random among all trees on~$V$ with root~$r$.
  Then, with probability at least~$1-\exp(-\log^{4/3} n)$, for all~$v\in V$, we have~$\abs{f^{-1}(v)}\leq \log^2 n$.
\end{lemma}

\begin{proof}
  Using a union bound, this immediately follows from the~$k=1$ special case of \cref{lemma: tree avoiding}.
\end{proof}

\begin{lemma}\label{lemma: exclusivity single}
  There exists~$\eps_0>0$ such that for all~$\eps\in(0,\eps_0)$, there exists~$n_0$ such that for all~$n\geq n_0$, the following holds.
  Let~$V$ denote an~$n$-set and let~$r\in V$.
  Suppose that~$f$ is chosen uniformly at random among all rooted trees on~$V$ with root~$r$ and let~$U\subseteq V$ with~$\abs{U}\geq\eps n$.
  Then, with probability at least~$1-\exp(-\eps^7 n)$, we have
  \begin{equation*}
    \abs{\cset{ u\in U }{ \abs{f^{-1}(u)}=1 }}=(1\pm\eps)\eul^{-1}\abs{U}\qtand
    \abs{\cset{ u\in U\setminus\set{r} }{ \abs{f^{-1}(f(u))}=1 }}=(1\pm\eps)\eul^{-1}\abs{U}.
  \end{equation*}
\end{lemma}

\begin{proof}
  As in the proof of \cref{lemma: tree avoiding}, we deduce the desired statement by considering a function~$f'\colon V\setminus\set{r}\to V$ where for all~$u\in V\setminus\set{r}$, the image~$f'(u)$ is chosen independently uniformly at random.

  In detail, we argue as follows assuming that~$n$ is sufficiently large in terms of~$\eps$.
  Let~$\cG$ denote the event that~$f'$ is a rooted tree on~$V$.
  An argument as in the proof of \cref{lemma: tree avoiding} shows that it suffices to prove that with probability at least~$1-\exp(-\eps^{6} n)$, for~$X:=\abs{\cset{ u\in U }{ \abs{f'^{-1}(u)}=1 }}$ and~$Y:=\abs{\cset{ u\in U\setminus\set{r} }{ \abs{f'^{-1}(f'(u))}=1 }}$, we have~$X=(1\pm\eps)\eul^{-1}\abs{U}$ and~$Y=(1\pm\eps)\eul^{-1}\abs{U}$.
  By choice of~$f'$, for all~$u\in U$, we have~$\pr{\abs{f'^{-1}(u)}=1}=(1-1/n)^{n-1}=(1\pm\eps^2)\eul^{-1}$ and for all~$u\in U\setminus\set{r}$, we have~$\pr{\abs{f'^{-1}(f'(u))}=1}=(1-1/n)^{n-2}=(1\pm\eps^2)\eul^{-1}$.
  Hence, we have~$\ex{X}=(1\pm\eps^2)\eul^{-1}\abs{U}$ and~$\ex{Y}=(1\pm\eps^2)\eul^{-1}\abs{U}$.
  Since changing~$f'(u)$ for some~$u\in V\setminus\set{r}$ changes both~$X$ and~$Y$ by at most~$2$, from \cref{lemma: mcdiarmid}, we obtain
  \begin{equation*}
    \pr{X\neq (1\pm\eps)\eul^{-1}\abs{U}}\leq \exp(-\eps^{5} n)
    \qtand 
    \pr{Y\neq (1\pm\eps)\eul^{-1}\abs{U}}\leq \exp(-\eps^{5} n).
  \end{equation*}
  A union bound completes the proof.
\end{proof}

\begin{lemma}\label{lemma: tree probability}
  For all~$\eps>0$ and~$m_0\geq 1$, there exists~$n_0$ such that for all~$n\geq n_0$, the following holds.
  Let~$V$ denote an~$n$-set and let~$r\in V$ and~$V':=V\setminus\set{r}$.
  Suppose that~$f$ is chosen uniformly at random among all rooted trees on~$V$ with root~$r$.
  Then, the following hold.
  \begin{renumerate}
    \item\label{item: tree probability injective subtree} Consider injective rooted trees~$g_1,\ldots,g_k$ on disjoint subsets of~$V$ with~$r\notin \dom(g_i)$ for all~$i\in[k]$ such that~$m:=\sum_{i\in[k]}\abs{\dom(g_i)}\leq m_0$.
    Then,
    \begin{equation*}
      \pr[\Big]{\bigcap_{i\in[k]}\bigcap_{v\in\im(g_i)}\set{f^{-1}(v)=g_i^{-1}(v)}}=(1\pm\eps)\frac{\eul^{-m}}{n^{m}}.
    \end{equation*}
    \item\label{item: tree probability subtree} Consider rooted trees~$g_1,\ldots,g_k$ on disjoint subsets of~$V$ with~$r\notin \dom(g_i)$ for all~$i\in[k]$ such that~$m:=\sum_{i\in[k]}\abs{\dom(g_i)}\leq m_0$. If there exists~$i\in[k]$ with~$r\in V_{g_i}$, let~$a:=\abs{V_{g_i}}$ and otherwise let~$a:=1$.
    Then,
    \begin{equation*}
      \pr[\Big]{\bigcap_{i\in[k]}\bigcap_{u\in\dom(g_i)}\set{f(u)=g_i(u)}}=\frac{a}{n^{m}}.
    \end{equation*}
    \item\label{item: tree probability avoid} Consider distinct~$(u_1,v_1),\ldots,(u_k,v_k)\in V'\times V'$ with~$u_i\neq v_i$ for all~$i\in[k]$ where~$k\leq m_0$.
    Then,
    \begin{equation*}
      \pr[\Big]{\bigcap_{i\in[k]}\set{f(u_i)\neq v_i}}=1-\frac{(1\pm\eps)k}{n}.
    \end{equation*}
  \end{renumerate}
\end{lemma}

\begin{proof}
  For~\cref{item: tree probability injective subtree,item: tree probability subtree}, we count trees with the relevant property using an appropriate mapping to trees on a smaller vertex set where we essentially shrink the given trees down to their roots.
  Here, for~\cref{item: tree probability injective subtree} we rely on \cref{theorem: cayley}, while for~\cref{item: tree probability subtree} we rely on the classical construction of Pr\"ufer codes (see~\cite{pruefer:1918}).
  Finally,~\cref{item: tree probability avoid} is a consequence of~\cref{item: tree probability subtree}.
  In detail, assuming that~$n$ is sufficiently large in terms of~$\eps$ and~$m_0$, we argue as follows.
  \begin{prenumerate}
    \item For~$i\in[k]$, let~$r_i$ denote the root of~$g_i$, set~$W:=V\setminus(\bigcup_{i\in[k]}\dom(g_i))$ and consider the function~$\pi\colon V\to W$ with~$\pi(\dom(g_i))=\set{r_i}$ for all~$i\in[k]$ and~$\pi(w)=w$ for all~$w\in W$.
    The function~$\pi$ induces a bijection~$\phi$ from the set~$\cT$ of rooted trees~$f$ on~$V$ with root~$r$ that satisfy~$f^{-1}(v)=g_i^{-1}(v)$ for all~$i\in[k]$ and~$v\in\im(g_i)$ to the set of rooted trees on~$W$ with root~$r$, where for~$f\in \cT$, the rooted tree~$\phi(f)$ satisfies~$\phi(f)(u)=\pi(f(u))$ for all~$u\in W\setminus\set{r}$.
    Therefore, from \cref{theorem: cayley}, we obtain
    \begin{equation*}
      \pr{f\in \cT}=\frac{(n-m)^{n-m-2}}{n^{n-2}}=(1\pm\eps)\frac{\eul^{-m}}{n^{m}}
    \end{equation*}
    as desired.
    \item For~$i\in[k]$, again let~$r_i$ denote the root of~$g_i$ and choose~$W$ and~$\pi$ precisely as in the proof of~\cref{item: tree probability injective subtree}.
    Similarly, we consider the surjection~$\phi$ from the set~$\cT$ of rooted trees~$f$ on~$V$ with root~$r$ that satisfy~$f(u)=g_i(u)$ for all~$i\in[k]$ and~$u\in\dom(g_i)$ to the set of rooted trees~$\cT_W$ on~$W$ with root~$r$, where for~$f\in \cT$, the rooted tree~$\phi(f)$ satisfies~$\phi(f)(u)=\pi(f(u))$ for all~$u\in W\setminus\set{r}$.

    Note that for all~$f\in\cT_W$, we have~$\abs{\phi^{-1}(f)}=\prod_{i\in[k]}\abs{V_{g_i}}^{\abs{f^{-1}(r_i)}}$.
    This yields
    \begin{equation}\label{equation: tree counting via degree fixing}
      \abs{\cT}
      =\sum_{f\in\cT_W}\abs{\phi^{-1}(f)}
      =\sum_{d_1,\ldots,d_k\geq 0}\prod_{i\in[k]}\abs{V_{g_i}}^{d_i}\abs{\cset{ f\in\cT_W }{ \abs{f^{-1}(r_i)}=d_i\stforall i\in[k] }}.
    \end{equation}
    To proceed, for given integers~$d_1,\ldots,d_k\geq 0$, we determine the number of trees~$f\in\cT_W$ with~$\abs{f^{-1}(r_i)}=d_i$ for all~$i\in[k]$.
    To this end, essentially relying on the classical construction of Pr\"ufer codes for undirected labeled trees~\cite{pruefer:1918}, for all rooted trees~$f$ on a subset of~$W$ with root~$r$, we inductively construct a sequence~$C_{f}$ of elements of~$W$ as follows.
    First, we fix an ordering of~$W$.
    If~$\abs{\dom(f)}=1$, for~$C_f$ we choose the empty sequence.
    If~$\abs{\dom(f)}\geq 2$, then we consider~$u:=\min(\dom(f)\setminus\im(f))$ and the tree~$g:=f\restr_{\dom(f)\setminus\set{u}}$ and set~$C_f:=f(u),C_g$.
    Observe that for all~$v\in W\setminus\set{r}$, for a sequence~$S$ and an element~$s$ using~$\cnt_s(S)$ to denote the number of occurrences of~$s$ in~$S$, we have~$\abs{f^{-1}(v)}=\cnt_v(C_f)$.
    Furthermore, we have~$\abs{f^{-1}(r)}=\cnt_r(C_f)+1$.
    Crucially, the above construction yields a bijection as stated in the following claim.

    \begin{claim}\label{claim: pruefer bijection}
      Let~$X\subseteq W$ with~$r\in X$ and~$\abs{X}\geq 2$ and let~$\cT_X$ denote the set of rooted trees on~$X$ with root~$r$. 
      Then,~$\Gamma\colon \cT_X\to X^{\abs{X}-2},f\mapsto C_f$ is a bijection.
    \end{claim}

    \begin{proof}
      We use induction on~$\abs{X}$.
      If~$\abs{X}=2$, then it is easy to see that~$\Gamma$ is a bijection, so let~$x\geq 3$ such that the statement holds whenever~$\abs{X}<x$ and suppose that~$\abs{X}=x$.
      
      To see that~$\Gamma$ is injective, consider~$f_1,f_2\in\cT_X$ with~$\Gamma(f_1)=\Gamma(f_2)=v,C$.
      By our above observation, we have
      \begin{equation*}
        \dom(f_1)\setminus\im(f_1)
        =\cset{u\in X\setminus\set{r}}{ \cnt_u(v,C)=0 }
        =\dom(f_2)\setminus\im(f_2)
      \end{equation*}
      and thus~$u:=\min(\dom(f_1)\setminus\im(f_1))=\min(\dom(f_2)\setminus\im(f_2))$.
      Let~$g_1:=f_1\restr_{X\setminus\set{r,u}}$ and~$g_2:=f_2\restr_{X\setminus\set{r,u}}$.
      By definition of~$C_{f_1}$ and~$C_{f_2}$, we have~$f_1(u)=v=f_2(u)$.
      Furthermore, again by definition of~$C_{f_1}$ and~$C_{f_2}$, we also have~$C_{g_1}=C=C_{g_2}$ and thus by induction hypothesis~$g_1=g_2$ and consequently~$f_1=f_2$.

      To see that~$\Gamma$ is surjective, consider~$v,C\in X^{\abs{X}-2}$.
      Let~$u:=\min(\cset{u\in X\setminus\set{r}}{\cnt_u(v,C)=0})$.
      By induction hypothesis, there exists a rooted tree~$g$ on~$X\setminus\set{u}$ with root~$r$ and~$C_g=C$.
      Let~$f\in\cT_X$ with~$f(u)=v$ and~$f\restr_{X\setminus\set{r,u}}=g$.
      Then, by construction of~$C_f$, we have~$C_f=v,C$.
    \end{proof}

    Returning to~\cref{equation: tree counting via degree fixing}, using \cref{claim: pruefer bijection} together with our above observation, we obtain
    \begin{equation*}
      \begin{aligned}
        \abs{\cT}
        &=a\sum_{\substack{d_1,\ldots,d_k\geq 0\colon\\ \sum_{i\in[k]}d_i\leq \abs{W}-2}}\prod_{i\in[k]}\abs{V_{g_i}}^{d_i}\cdot\binom{\abs{W}-2}{d_1,\ldots,d_k,\abs{W}-\sum_{i\in[k]}d_i-2}(\abs{W}-k)^{\abs{W}-\sum_{i\in[k]}d_i-2}\\
        &=an^{n-m-2}
      \end{aligned}
    \end{equation*}
    and thus, using \cref{theorem: cayley} (or alternatively the validity of \cref{claim: pruefer bijection}, which in fact proves \cref{theorem: cayley}), we conclude that~$\pr{f\in\cT}=an^{-m}$.

    \item Using inclusion-exclusion, from~\cref{item: tree probability subtree}, we obtain
    \begin{equation*}
      \begin{aligned}
        \pr[\Big]{\bigcap_{i\in[k]}\set{f(u_i)\neq v_i}}
        &=\sum_{I\subseteq[k]}(-1)^{\abs{I}}\pr[\Big]{\bigcap_{i\in I}\set{f(u_i)=v_i}}
        =1-\frac{k}{n}\pm\sum_{I\subseteq[k]\colon\abs{I}\geq 2}\pr[\Big]{\bigcap_{i\in I}\set{f(u_i)=v_i}}\\\\
        &=1-\frac{k}{n}\pm \frac{2^k-1}{n^2}
        =1-\frac{(1\pm\eps)k}{n}
      \end{aligned}
    \end{equation*}
    as desired.\qedhere
  \end{prenumerate}
\end{proof}

\begin{lemma}\label{lemma: tree probability vertices}
  For all~$\eps>0$ and~$k,k',\ell,\ell'\geq 0$, there exists~$n_0$ such that for all~$n\geq n_0$, the following holds.
  Let~$V$ denote an~$n$-set and let~$r\in V$ and~$V':=V\setminus\set{r}$.
  Suppose that~$f$ is chosen uniformly at random among all rooted trees on~$V$ with root~$r$.
  Consider distinct~$u_1,\ldots,u_k,u_1',\ldots,u_{k'}'\in V'$ and distinct~$y_1,\ldots,y_\ell,y_1',\ldots,y_{\ell'}'\in V$.
    Then,
    \begin{equation*}
      \begin{aligned}
        \pr[\Big]{\bigcap_{i\in[k]}\set{\abs{f^{-1}(f(u_i))}=1}\cap\! \bigcap_{i\in[k']}\set{\abs{f^{-1}(f(u_i'))}\geq 2}\cap\! \bigcap_{i\in[\ell]}\set{\abs{f^{-1}(y_i)}=1}\cap\! \bigcap_{i\in[\ell']}\set{\abs{f^{-1}(y_i')}\neq 1}}\hspace{-4.85cm}\\
        &=(1\pm\eps)\eul^{-k-\ell}(1-\eul^{-1})^{k'+\ell'}
      \end{aligned}
    \end{equation*}
\end{lemma}
\begin{proof}
  First, we rely on inclusion-exclusion to see that it suffices to consider the case~$k'=\ell'=0$.
  Then, we obtain the desired result in this case from \cref{lemma: tree probability}.
  
  In detail, we argue as follows assuming that~$\eps$ is sufficiently small in terms of~$k,k',\ell,\ell'$ and that~$n$ is sufficiently large in terms of~$\eps$.
  For~$i\in[k']$, let~$\cB_i:=\set{\abs{f^{-1}(f(u_i'))}\geq 2}$ and for~$i\in[\ell']$, let~$\cD_i:=\set{\abs{f^{-1}(y_i')}\neq 1}$.
  Let
  \begin{equation*}
      \cA:=\bigcap_{i\in[k]}\set{\abs{f^{-1}(f(u_i))}=1},\quad
      \cB:=\bigcap_{i\in[k']}\cB_i,\quad
      \cC:=\bigcap_{i\in[\ell]}\set{\abs{f^{-1}(y_i)}=1},\quad\cD:=\bigcap_{i\in[\ell']}\cD_i.
  \end{equation*}
  Suppose that the statement that we wish to prove is true if~$k'=\ell'=0$.
  Then, for all~$k',\ell'\geq 0$, by inclusion-exclusion, applying the~$k'=\ell'=0$ case of the statement, we have
  \begin{equation*}
    \begin{aligned}
      \pr{\cA\cap\cB\cap\cC\cap\cD}
      &=\pr{\cA\cap\cC}-\pr[\Big]{\bigcup_{i\in[k']} (\cA\cap\cB_i^\comp\cap \cC)\cup \bigcup_{i\in[\ell']} (\cA\cap \cC\cap\cD_i^\comp)}\\
      &=\pr{\cA\cap\cC}+\sum_{\substack{I\subseteq[k'],J\subseteq[\ell'],\\I\cup J\neq\emptyset}}(-1)^{\abs{I}+\abs{J}}\pr[\Big]{\bigcap_{i\in I}(\cA\cap \cB_i^\comp\cap\cC)\cap \bigcap_{j\in J}(\cA\cap\cC\cap\cD_j^\comp)}\\
      &=(1\pm\eps^2)\eul^{-k-\ell}+\sum_{i\in[k'+\ell']}(1\pm\eps^2)(-1)^{i}\binom{k'+\ell'}{i}\eul^{-k-\ell-i}\\
      &=\eul^{-k-\ell}\paren[\bigg]{1+\sum_{i\in[k'+\ell']}(-1)^{i}\binom{k'+\ell'}{i}\eul^{-i}\pm\eps^2\pm \eps^2\sum_{i\in[k'+\ell']}\binom{k'+\ell'}{i}\eul^{-i}}\\
      &=(1\pm\eps)\eul^{-k-\ell}(1-\eul^{-1})^{k'+\ell'}
    \end{aligned}
  \end{equation*}
  as desired.
  Thus, it suffices to consider the case~$k'=\ell'=0$, that is, to show that
  \begin{equation*}
    \pr{\cA\cap\cC}=(1\pm\eps)\eul^{-k-\ell}.
  \end{equation*}
  For~$U:=\set{u_1,\ldots,u_k}$ and~$Y:=\set{y_1,\ldots,y_\ell}$, by \cref{lemma: tree probability}~\cref{item: tree probability injective subtree}, we have
  \begin{equation}\label{equation: simultaneous uniqueness}
      \pr{\cA\cap\cC}
      =\sum_{\substack{g\colon U\injection V\\ h\colon Y\setminus g(U)\injection V\setminus U}}\pr[\Big]{\bigcap_{u\in U}\set{f^{-1}(g(u))=\set{u}}\cap\bigcap_{y\in Y\setminus g(U)} \set{f^{-1}(y)=\set{h(y)}}}.
  \end{equation}
  For all~$i\geq 0$,~$g\colon U\injection V$ with~$\abs{g(U)\cap Y}=i$ and~$h\colon Y\setminus g(U)\injection V\setminus U$, by \cref{lemma: tree probability}~\cref{item: tree probability injective subtree}, we have
  \begin{equation*}
    \pr[\Big]{\bigcap_{u\in U}\set{f^{-1}(g(u))=\set{u}}\cap\bigcap_{y\in Y\setminus g(U)} \set{f^{-1}(y)=\set{h(y)}}}\leq \frac{1}{n^{k+\ell-i}}
  \end{equation*}
  and there are at most~$k^i\ell^in^{k+\ell-2i}$ pairs~$(g,h)$ of functions as above.
  Therefore, returning to~\cref{equation: simultaneous uniqueness}, we obtain
  \begin{equation*}
    \begin{aligned}
      \pr{\cA\cap\cC}
      =\sum_{\substack{g\colon U\injection V\setminus Y\\ h\colon Y\injection V\setminus U}}\pr[\Big]{\bigcap_{u\in U}\set{f^{-1}(g(u))=\set{u}}\cap\bigcap_{y\in Y\setminus g(U)} \set{f^{-1}(y)=\set{h(y)}}}\pm \frac{1}{n^{1/2}}
    \end{aligned}
  \end{equation*}
  and similarly as above using \cref{lemma: tree probability}~\cref{item: tree probability injective subtree}, this yields
  \begin{equation*}
    \begin{aligned}
      \pr{\cA\cap\cC}
      &=\sum_{\substack{g\colon U\injection V\setminus (U\cup Y)\\ h\colon Y\injection V\setminus (U\cup Y\cup g(U))}}\pr[\Big]{\bigcap_{u\in U}\set{f^{-1}(g(u))=\set{u}}\cap\bigcap_{y\in Y\setminus g(U)} \set{f^{-1}(y)=\set{h(y)}}}\pm \frac{2}{n^{1/2}}\\
      &=(1\pm\eps)\eul^{-k-\ell},
    \end{aligned}
  \end{equation*}
  which completes the proof.
\end{proof}

\begin{lemma}\label{lemma: two avoiding}
  There exists~$n_0$ such that for all~$n\geq n_0$, the following holds.
  Let~$V$ denote an~$n$-set and let~$r_1,r_2\in V$.
  Suppose that for~$i\in[2]$, the rooted tree~$f_i$ is chosen independently uniformly at random among all rooted trees on~$V$ with root~$r_i$.
  Then, with probability at least~$1-\exp(-\log^{3/2}n)$, we have~$\abs{\cset{v\in V\setminus\set{r_1,r_2}}{f_1(v)=f_2(v)}}\leq\log^2 n$.
\end{lemma}

\begin{proof}
  This follows immediately from the~$k=1$ special case of~\cref{lemma: tree avoiding}.
\end{proof}

\begin{lemma}\label{lemma: exclusivity block}
  For all~$\eps>0$ and~$k\geq 1$, there exists~$n_0$ such that for all~$n\geq n_0$, the following holds.
  Let~$V$ denote an~$n$-set disjoint from~$[k]$ and let~$r_1,\ldots,r_k\in V$ and~$V':=V\setminus\set{r_1,\ldots,r_k}$.
  Suppose that~$F=f_1,\ldots,f_k$ is a sequence of rooted trees where for all~$i\in[k]$, the rooted tree~$f_i$ is chosen independently uniformly at random among all rooted trees on~$V$ with root~$r_i$.
  Then, with probability at least~$1-\exp(-\log^{5/4} n)$, for all distinct~$c_1,\ldots,c_{k_1},c'_1,\ldots,c'_{k_2}\in[k]$ with~$k_1+k_2=k$, we have
  \begin{equation*}
    \begin{aligned}
      \abs{\cset{ v\in V' }{ (v,c_i)\in\pexcl{F}\stforall i\in[k_1]\stand (v,c'_j)\notin\pexcl{F}\stforall j\in[k_2]  }}\hspace{-1.5cm}\\
      &=(1\pm\eps)\eul^{-k_1}(1-\eul^{-1})^{k_2}n
    \end{aligned}
  \end{equation*}
  and
  \begin{equation*}
    \begin{aligned}
      \abs{\cset{ v\in V }{ (c_i,v)\in\pexcl{F}\stforall i\in[k_1]\stand(c'_j,v)\notin\pexcl{F}\stforall j\in[k_2]  }}\hspace{-1.5cm}\\
      &=(1\pm\eps)\eul^{-k_1}(1-\eul^{-1})^{k_2}n.
    \end{aligned}
  \end{equation*}
\end{lemma}

\begin{proof}
  We may assume that~$\eps$ is sufficiently small in terms of~$k$ and that~$n$ is sufficiently large in terms of~$\eps$ and~$k$.
  Relying on \cref{lemma: exclusivity single} for the base case and \cref{lemma: exclusivity single,lemma: tree avoiding} for the induction step, we use induction on~$k$ to show that for all increasing sequences~$c_1,\ldots,c_{k_1}$ and~$c_1',\ldots,c_{k_2}'$ of elements in~$[k]$ with~$k_1+k_2=k$ such that the~$c_1,\ldots,c_{k_1},c'_1,\ldots,c'_{k_2}$ are distinct, each estimate with~$2k\eps^2$ in place of~$\eps$ holds with probability at least~$1-k\exp(-\log^{4/3} n)$.
  Then, a union bound completes the proof.

  We inductively argue as follows.
  If~$k=1$, the statement is an immediate consequence of \cref{lemma: exclusivity single}, so let~$k'\geq 2$ such that both estimates with~$2k\eps^2$ in place of~$\eps$ hold with probability at least~$1-k\exp(-\log^{4/3} n)$ if~$k\leq k'-1$.
  Suppose that~$k=k'$.
  First, suppose that~$k=c_{k_1}$ and focus on the first estimate.
  Let
  \begin{equation*}
    U:=\cset{ v\in V\setminus\set{r_1,\ldots,r_k} }{ (v,c_i)\in\pexcl{F}\stforall i\in[k_1]\stand (v,c'_j)\notin\pexcl{F}\stforall j\in[k_2]  }.
  \end{equation*}
  Furthermore, let~$F_-:=f_1,\ldots,f_{k-1}$,
  \begin{equation*}
    U_-:=\set*{\setlength{\arraycolsep}{0pt}\begin{array}{ll}v\in V\setminus \set{r_1,\ldots,r_{k-1}} \mathrel{}\colonDelimiter\mathrel{}& (v,c_i)\in\pexcl{F_-}\stforall i\in[k_1-1]\\&\quad\text{and } (v,c'_j)\notin\pexcl{F_-}\stforall j\in[k_2] \end{array}}
  \end{equation*}
  and
  \begin{equation*}
    U':=\cset{ u\in U_-\setminus\set{r_k} }{ \abs{f_k^{-1}(f_k(u))}=1 }
  \end{equation*}
  and consider the events
  \begin{equation*}
    \begin{gathered}
      \cA:=\set{\abs{U}=(1\pm 2k\eps^2)\eul^{-k_1}(1-\eul^{-1})^{k_2}n},\\
      \cA_-:=\set{\abs{U_-}= (1\pm 2(k-1)\eps^2)\eul^{-k_1+1}(1-\eul^{-1})^{k_2}n},\\
      \cA':=\set{\abs{U'}=(1\pm (2(k-1)+1)\eps^2)\eul^{-k_1}(1-\eul^{-1})^{k_2}n},\quad
      \cB:=\set{\abs{(U'\setminus U)\cup (U\setminus U')}\leq \log^2 n}.
    \end{gathered}
  \end{equation*}
  Note that
  \begin{equation*}
      \pr{\cA^\comp}
      \leq \pr{\cA'^\comp}+\pr{\cB^\comp}
      \leq\cpr{\cA'^\comp}{\cA_-}+\pr{\cA_-^\comp}+\pr{\cB^\comp}.
  \end{equation*}
  By \cref{lemma: exclusivity single}, the first probability on the right-hand side is at most~$\exp(-\log^{2} n)$, by induction hypothesis, the second probability is at most~$(k-1)\exp(-\log^{4/3} n)$ and by \cref{lemma: tree avoiding}, the third is at most~$\exp(-\log^{3/2} n)$, so we obtain~$\pr{\cA^\comp}\leq k\exp(-\log^{4/3} n)$ as desired.

  If~$k=c'_{k_2}$, we may argue similarly using the second estimate in \cref{lemma: exclusivity single} which yields the first desired estimate.
  For the second desired estimate, we may argue similarly as for the first by relying on the first estimate in \cref{lemma: exclusivity single} instead of the second.
\end{proof}

\begin{lemma}\label{lemma: tree block probability}
  For all~$k,k',\ell\geq 0$, there exists~$\eps_0>0$ such that for all~$\eps\in (0,\eps_0)$, there exist~$\delta_0>0$ and~$n_0$ such that for all~$\delta\in(0,\delta_0)$ and~$n\geq n_0$, the following holds.
  Let~$V$ denote an~$n$-set, choose distinct~$r_1,\ldots,r_t\in V$ where~$t\geq (1-\delta)n$ and suppose that~$V$ and~$[t]$ are disjoint.
  Suppose that~$F=f_1,\ldots,f_{t}$ is a sequence of rooted trees where for all~$c\in[t]$, the rooted tree~$f_c$ is chosen independently uniformly at random among all rooted trees on~$V$ with root~$r_c$.
  Consider distinct
  \begin{equation*}
    (u_1,v_1),\ldots,(u_k,v_k),(u_1',v_1'),\ldots,(u_{k'}',v_{k'}'),(x_1,y_1),\ldots,(x_\ell,y_\ell)\in V^2\setminus\cset{(v,v)}{v\in V}.
  \end{equation*}
  Then,
  \begin{equation*}
    \begin{aligned}
      \pr[\Big]{\bigcap_{i\in[k]}\set{(u_i,v_i)\in\pexcl{F}}\cap \bigcap_{i\in[k']}\set{(u_i',v_i')\notin\pexcl{F}}\cap \bigcap_{i\in[\ell]}\set{(x_i,y_i)\in F}}\hspace{-1.5cm}\\
      &=(1\pm\eps)\eul^{-2k}(1-\eul^{-2})^{k'}(1-\eul^{-1})^{\ell}.
    \end{aligned}
  \end{equation*}
\end{lemma}
\begin{proof}
  Using inclusion-exclusion, we show that it suffices to consider the~$k'=0$ case and furthermore, that we may then consider the setting obtained by replacing the events~$\set{(x_i,y_i)\in F}$ where~$i\in[\ell]$ with their complements.
  This modified special case then follows from \cref{lemma: tree probability}. 

  In detail, we argue as follows assuming that~$\eps$ is sufficiently small in terms of~$k,k',\ell$, that~$\delta$ is sufficiently small in terms of~$\eps$ and that~$n$ is sufficiently large in terms of~$\eps$.
  For~$i\in[k']$, let~$\cB_i:=\set{(u_i',v_i')\notin\pexcl{F}}$ and for~$i\in[\ell]$, let~$\cC_i:=\set{(x_i,y_i)\in F}$.
  Let
  \begin{equation*}
    \cA:=\bigcap_{i\in[k]}\set{(u_i,v_i)\in\pexcl{F}},\quad
    \cB:=\bigcap_{i\in[k']}\cB_i,\quad
    \cC:=\bigcap_{i\in[\ell]}\cC_i.
  \end{equation*}
  Suppose that the statement that we wish to prove is true if~$k'=0$.
  Then, for all~$k'\geq 0$, by inclusion-exclusion, we have
  \begin{equation*}
    \begin{aligned}
      \pr{\cA\cap \cB\cap \cC}
      &=\pr{\cA\cap \cC}-\pr[\Big]{\bigcup_{i\in[k']}(\cA\cap\cB_i^\comp\cap\cC)}
      =\pr{\cA\cap\cC}+\sum_{\emptyset\neq I\subseteq[k']}(-1)^{\abs{I}}\pr[\Big]{\bigcap_{i\in I}(\cA\cap\cB_i^\comp\cap\cC)}\\
      &=(1\pm\eps^2)\eul^{-2k}(1-\eul^{-1})^\ell+\sum_{i\in[k']}(1\pm\eps^2)(-1)^i \binom{k'}{i}\eul^{-2k-2i}(1-\eul^{-1})^\ell\\
      &=\eul^{-2k}(1-\eul^{-1})^\ell\paren[\bigg]{1+\sum_{i\in[k']}\binom{k'}{i}(-\eul^{-2})^i\pm\eps^2\pm\eps^2\sum_{i\in[k']}\binom{k'}{i}\eul^{-2i}}\\
      &=(1\pm\eps)\eul^{-2k}(1-\eul^{-2})^{k'}(1-\eul^{-1})^\ell
    \end{aligned}
  \end{equation*}
  as desired.
  Thus, it suffices to consider the case~$k'=0$, that is, it suffices to show that
  \begin{equation*}
    \pr{\cA\cap\cC}=(1\pm\eps)\eul^{-2k}(1-\eul^{-1})^{\ell}.
  \end{equation*}

  Suppose that for all distinct~$(x_1',y_1'),\ldots,(x_{\ell'}',y_{\ell'}')\in V^2\setminus\cset{(v,v)}{v\in V}$ with~$\ell'\leq \ell$ such that~$(u_i,v_i)\neq (x_j',y_j')$ for all~$i\in[k]$ and~$j\in[\ell']$, we have
  \begin{equation}\label{equation: simultaneous non element}
    \pr[\Big]{\cA\cap\bigcap_{j\in[\ell']}\set{(x_j',y_j')\notin F}}=(1\pm\eps^2)\eul^{-2k-\ell'}.
  \end{equation}
  Then, again by inclusion-exclusion,
  \begin{equation*}
    \begin{aligned}
      \pr{\cA\cap\cC}
      &=\pr{\cA}-\pr[\Big]{\bigcup_{i\in[\ell]}(\cA\cap \cC_{i}^\comp)}
      =\pr{\cA}+\sum_{\emptyset \neq I\subseteq [\ell]}(-1)^{\abs{I}}\pr[\Big]{\bigcap_{i\in I} (\cA\cap \cC_i^\comp)}\\
      &=(1\pm\eps^2)\eul^{-2k}+\sum_{i\in[\ell]}(1\pm\eps^2)(-1)^{i}\binom{\ell}{i}\eul^{-2k-i}\\
      &=\eul^{-2k}\paren[\bigg]{1+\sum_{i\in[\ell]}\binom{\ell}{i}(-\eul^{-1})^{i}\pm\eps^2\pm \eps^2\sum_{i\in[\ell]}\binom{\ell}{i}(\eul^{-1})^{i}}
      =(1\pm\eps)\eul^{-2k}(1-\eul^{-1})^\ell
    \end{aligned}
  \end{equation*}
  as desired.
  Thus, it suffices to obtain~\cref{equation: simultaneous non element} for~$(x_1',y_1'),\ldots,(x_{\ell'}',y_{\ell'}')$ as above.

  Let~$C:=\cset{c\in[t]}{ r_c\in \set{u_1,\ldots,u_k,v_1,\ldots,v_k,x'_1,\ldots,x'_{\ell'},y'_1,\ldots,y'_{\ell'}} }$ and for~$c\colon[k]\to[t]$ and~$c'\in[t]$, let
  \begin{equation*}
    \cE_{c,c'}:=\bigcap_{\substack{i\in [k]\colon\\ c(i)=c'}}\set{f_{c'}^{-1}(v_i)=\set{u_i}}\cap \bigcap_{\substack{i\in [k]\colon\\ u_i\neq r_{c'}\stand c(i)\neq c'}}\set{f_{c'}(u_i)\neq v_i}\cap \bigcap_{\substack{i\in[\ell']\colon\\ x_i'\neq r_{c'}}}\set{f_{c'}(x_i')\neq y_i'}.
  \end{equation*}
  \cref{lemma: tree probability}~\cref{item: tree probability injective subtree} yields
  \begin{equation}\label{equation: single out exclusivity}
      \pr[\Big]{\cA\cap\bigcap_{j\in[\ell']}\set{(x_j',y_j')\notin F}}
      =\sum_{c\colon[k]\to[t]}\prod_{c'\in[t]}\pr{\cE_{c,c'}}
      =\sum_{\substack{c\colon[k]\injection[t]\setminus C}}\prod_{c'\in[t]}\pr{\cE_{c,c'}}
      \pm \frac{k(3k+2\ell')}{n}.
  \end{equation}
  Fix~$c\colon[k]\injection[t]\setminus C$.
  Using \cref{lemma: tree probability}~\cref{item: tree probability avoid}, for all~$c'\in[t]\setminus(\im(c)\cup C)$, we have
  \begin{equation*}
    \pr{\cE_{c,c'}}
    =1-\frac{(1\pm\eps^3)(k+\ell')}{n},
  \end{equation*}
  for all~$c'\in C$, using~\cref{lemma: tree probability}~\cref{item: tree probability subtree}, we have
  \begin{equation*}
    \pr{\cE_{c,c'}}
    =1-\pr{\cE_{c,c'}^\comp}
    =1\pm\frac{2(k+\ell')}{n}
  \end{equation*}
  and for all~$c\colon[k]\injection[t]\setminus C$,~$i\in[k]$, and~$c':=c(i)$, using \cref{lemma: tree probability}~\cref{item: tree probability injective subtree,item: tree probability subtree}, we have
  \begin{equation*}
    \begin{aligned}
      \pr{\cE_{c,c'}}\hspace{-1cm}\\
      &=\pr{f_{c'}^{-1}(v_i)=\set{u_i}}-\pr[\Big]{\set{f_{c'}^{-1}(v_i)=\set{u_i}}\cap \paren[\Big]{ \bigcup_{j\in[k]\setminus\set{i}} \set{f_{c'}(u_j)=v_j}\cup \bigcup_{j\in[\ell']} \set{f_{c'}(x_j')=y_j'} }}\\
      &=(1\pm\eps^4)\frac{\eul^{-1}}{n}\pm \sum_{j\in[k]\setminus\set{i}}\pr{\set{f_{c'}(u_i)=v_i}\cap\set{f_{c'}(u_j)=v_j}}\\&\hphantom{=}\mathrel{}\quad\pm\sum_{j\in[\ell']}\pr{\set{f_{c'}(u_i)=v_i}\cap\set{f_{c'}(x_j')=y_j'}}\\
      &=(1\pm\eps^4)\frac{\eul^{-1}}{n}\pm\frac{3k+3\ell}{n^2}
      =(1\pm 2\eps^4)\frac{\eul^{-1}}{n}.
    \end{aligned}
  \end{equation*}
  Thus, from~\cref{equation: single out exclusivity}, we obtain
  \begin{equation*}
    \begin{aligned}
      \pr[\Big]{\cA\cap\bigcap_{j\in[\ell']}\set{(x_j',y_j')\notin F}}
      =(1\pm \eps^3)\sum_{c_1,\ldots,c_k\in[t]}\paren[\bigg]{1-\frac{(1\pm\eps^3)(k+\ell')}{n}}^{n-k}\frac{\eul^{-k}}{n^k}\pm \frac{k(3k+2\ell')}{n},
    \end{aligned}
  \end{equation*}
  which implies~\cref{equation: simultaneous non element}.
\end{proof}

\begin{lemma}\label{lemma: colors avoiding}
  For all~$k\geq 0$, there exists~$n_0$ such that for all~$n\geq n_0$, the following holds.
  Let~$V$ denote an~$n$-set and choose~$r_1,\ldots,r_{n-1}\in V$.
  Suppose that~$F=f_1,\ldots,f_{n-1}$ is a sequence of rooted trees where for all~$c\in[n-1]$, the rooted tree~$f_c$ is chosen independently uniformly at random among all rooted trees on~$V$ with root~$r_c$.
  Then, with probability at least~$1-\exp(-\log^{4/3}n)$, the following hold simultaneously.
  \begin{renumerate}
    \item\label{item: colors avoiding hitting vertex} For all~$v,v_1,\ldots,v_k\in V$, we have~$\abs{\cset{c\in[n-1]}{v\in f_c(\set{v_1,\ldots,v_k}\setminus\set{r_c})}}\leq \log^2 n$.
    \item\label{item: colors avoiding hitting same} For all distinct~$u,v\in V$, we have~$\abs{\cset{c\in[n-1]}{u,v\in\dom(f_c)\stand f_c(u)=f_c(v)}}\leq \log^2 n$.
  \end{renumerate}
\end{lemma}

\begin{proof}
  We show that as a consequence of \cref{lemma: tree probability}~\cref{item: tree probability subtree} and \cref{lemma: chernoff}, each part individually holds with probability at least~$1-\exp(-\log^{3/2}n)$.
  Then, a union bound completes the proof.
  \begin{prenumerate}
    \item Fix~$v,v_1,\ldots,v_k\in V$ and let~$C:=\cset{c\in[n-1]}{v\in f_c(\set{v_1,\ldots,v_k}\setminus\set{r_c})}$.
    It suffices to show that~$\pr{\abs{C}\geq \log^2 n}\leq \exp(-\log^{7/4}n)$.
    Note that for all~$c\in[n-1]$, using \cref{lemma: tree probability}~\cref{item: tree probability subtree} and a union bound, we have~$\pr{c\in C}\leq 2k/n$ and therefore~$\ex{\abs{C}}\leq 2k$.
    Thus, from \cref{lemma: chernoff}, we obtain~$\pr{\abs{C}\geq \log^2 n}\leq \exp(-\log^{7/4}n)$.
    \item Fix distinct~$u,v\in V$ and let~$C:=\cset{c\in[n-1]}{u,v\in\dom(f_c)\stand f_c(u)=f_c(v)}$.
    It suffices to show that~$\pr{\abs{C}\geq \log^2 n}\leq \exp(-\log^{7/4}n)$.
    Note that for all~$c\in[n-1]$, using \cref{lemma: tree probability}~\cref{item: tree probability subtree} and a union bound, we have~$\pr{c\in C}\leq 3/n$ and therefore~$\ex{\abs{C}}\leq 3$.
    Thus, from \cref{lemma: chernoff}, we obtain~$\pr{\abs{C}\geq \log^2 n}\leq \exp(-\log^{7/4}n)$.\qedhere
  \end{prenumerate}
\end{proof}

\begin{lemma}\label{lemma: triangle pseudorandomness}
  For all~$\eps>0$ and~$\khat$, there exists~$n_0$ such that for all~$n\geq n_0$, the following holds.
  Let~$V$ denote an~$n$-set disjoint from~$[n]$ and choose distinct~$r_1,\ldots,r_{n-1}\in V$.
  Suppose that~$F=f_1,\ldots,f_{n-1}$ is a sequence of rooted trees where for all~$c\in[n-1]$, the rooted tree~$f_c$ is chosen independently uniformly at random among all rooted trees on~$V$ with root~$r_c$.
  Then, with probability at least~$1-\exp(-\log^{9/8} n)$, the following statements hold simultaneously.
  \begin{renumerate}
    \item\label{item: triangle pseudorandomness vertex color} Consider distinct~$v_1,\ldots,v_{k_1}\in V$, distinct~$c_1,\ldots,c_{k_2}\in[n-1]$ with~$k_1+k_2\leq \khat$ and distinct~$(v'_1,c'_1),\ldots,(v'_{k_3},c'_ {k_3})\in \set{v_1,\ldots,v_{k_1}}\times \set{c_1,\ldots,c_{k_2}}$ with~$v'_i\neq r_{c'_i}$ for all~$i\in[k_3]$.
    Define~$V':=V\setminus\set{v_1,\ldots,v_{k_1}}$ and
    \begin{equation*}
      m:=\abs*{\set*{\setlength{\arraycolsep}{0pt}\begin{array}{ll} x\in V' \mathrel{}\colonDelimiter\mathrel{}& (v_i,x)\notin\pexcl{F}\stforall i\in[k_1]\stand (c_i,x)\notin\pexcl{F}\stforall i\in[k_2]\\&\quad\text{and } (f_{c_i'}(v_i'),x)\in\pexcl{F}\stforall i\in[k_3]  \end{array}}}.
    \end{equation*}
    Then, if~$f_{c_i'}(v_i')\notin \set{v_1,\ldots,v_{k_1}}$ holds for all~$i\in[k_3]$ and~$f_{c_i'}(v_i')\neq f_{c_j'}(v_j')$ for all distinct~$i,j\in[k_3]$, we have
    \begin{equation*}
      m=(1\pm\eps)\eul^{-2k_3}(1-\eul^{-2})^{k_1+k_2}n.
    \end{equation*}
    \item\label{item: triangle pseudorandomness color vertex} Consider distinct~$c_1,\ldots,c_{k_1}\in[n-1]$, distinct~$x_1,\ldots,x_{k_2}\in V$ with~$k_1+k_2\leq \khat$ and distinct pairs~$(c'_1,x'_1),\ldots,(c'_{k_3},x'_{k_3})\in\set{c_1,\ldots,c_{k_1}}\times \set{x_1,\ldots,x_{k_2}}$.
    Define~$V':=V\setminus\set{r_{c_1},\ldots,r_{c_{k_1}},x_1,\ldots,x_{k_2}}$ and
    \begin{equation*}
      m:=\abs*{\set*{\setlength{\arraycolsep}{0pt}\begin{array}{ll} v\in V' \mathrel{}\colonDelimiter\mathrel{}& (v,c_i)\notin\pexcl{F}\stforall i\in[k_1]\stand (v,x_i)\notin\pexcl{F}\stforall i\in[k_2]\\&\quad\text{and } (f_{c'_i}(v),x'_i)\in\pexcl{F}\stforall i\in[k_3]  \end{array}}}.
    \end{equation*}
    Then,
    \begin{equation*}
      m=(1\pm\eps)\eul^{-2k_3}(1-\eul^{-2})^{k_1+k_2}n.
    \end{equation*}
    \item\label{item: triangle pseudorandomness vertex vertex} Consider distinct~$v_1,\ldots,v_{k_1}\in V$, distinct~$x_1,\ldots,x_{k_2}\in V$ with~$k_1+k_2\leq \khat$ and distinct~$(v'_1,x'_1),\ldots,(v'_{k_3},x'_{k_3})\in\set{v_1,\ldots,v_{k_1}}\times\set{x_1,\ldots,x_{k_2}}$.
    Let~$C:=\cset{ c\in[n-1] }{ r_c\notin\set{v_1,\ldots,v_{k_1}} }$ and
    \begin{equation*}
      m:=\abs*{\set*{\setlength{\arraycolsep}{0pt}\begin{array}{ll}c\in C \mathrel{}\colonDelimiter\mathrel{}& (v_i,c)\notin\pexcl{F}\stforall i\in[k_1]\stand (c,x_i)\notin\pexcl{F}\stforall i\in[k_2]\\&\quad\text{and } (f_{c}(v'_i),x'_i)\in\pexcl{F}\stforall i\in[k_3] \end{array}}}.
    \end{equation*}
    Then,
    \begin{equation*}
      m=(1\pm\eps)\eul^{-2k_3}(1-\eul^{-2})^{k_1+k_2}n.
    \end{equation*}
  \end{renumerate}
\end{lemma}

\begin{proof}
  Assuming~$\eps$ is small in terms of~$\khat$ and that~$n$ is large in terms of~$\eps$, we show that each individual statement holds with probability at least~$1-\exp(-\log^{8/7} n)$, then a union bound yields the desired bound for the probability that all statements hold simultaneously.

  \begin{prenumerate}
    \item Let~$F_0:=f_{c_1},\ldots,f_{c_{k_2}}$ and let~$F_1$ denote the subsequence of~$F$ of length~$n-k_2-1$ that skips the entries at the indices~$c_1,\ldots,c_{k_2}$.
    Let
    \begin{equation*}
      U:=\set*{\setlength{\arraycolsep}{0pt}\begin{array}{ll} x\in V' \mathrel{}\colonDelimiter\mathrel{}& (v_i,x)\notin\pexcl{F_1}\stforall i\in[k_1]\stand (c_i,x)\notin\pexcl{F}\stforall i\in[k_2]\\&\quad\text{and } (f_{c_i'}(v_i'),x)\in\pexcl{F_1}\stforall i\in[k_3]  \end{array}}.
    \end{equation*}
    First, we observe that instead of~$m$, we may consider~$\abs{U}$ as they are essentially the same.
    This has the advantage that working with the definition of~$U$, we may more easily split our analysis into two parts where in the first part, we focus on the behavior of~$F_0$ by considering the sets
    \begin{equation*}
      X_\ell:=\cset{ x\in V' }{ \abs{\cset{ c\in[k_2] }{ (c,x)\in\pexcl{F_0} }}=\ell }
    \end{equation*}
    with~$\ell\in[0;k_2]$ and where in the second part, we analyze the subsequent interaction of~$F_1$ with those sets by estimating the sizes of the intersections~$U\cap X_\ell$ with~$\ell\in[0;k_2]$.
    As~$U$ is the disjoint union of these intersections, this ultimately yields the desired estimate for~$\abs{U}$ and thereby for~$m$.
    The insights we require for the first part follow from \cref{lemma: exclusivity block}, and for the second part, we rely on \cref{lemma: tree block probability,lemma: tree avoiding} to apply \cref{lemma: mcdiarmid}.
    
    In detail, we argue as follows.
    Let
    \begin{equation*}
      \cA:=\bigcap_{i\in[k_3]}\set{f_{c_i'}(v_i')\notin\set{v_1,\ldots,v_{k_1}}}\cap \bigcap_{i,j\in[k_3]\colon i\neq j}\set{f_{c_{i}'}(v_{i}')\neq f_{c_{j}'}(v_{j}')}.
    \end{equation*}
    First, observe that since
    \begin{equation*}
      m
      =\abs{U}\pm \sum_{i\in[k_1]}\abs{\cset{ x\in V }{ (v_i,x)\in F_0 }}\pm\sum_{i\in[k_3]}\abs{\cset{ x\in V }{ (f_{c_i'}(v_i'),x)\in F_0 }}
      =\abs{U}\pm k_1k_2\pm k_2k_3,
    \end{equation*}
    it suffices to show that we have
    \begin{equation*}
      \cpr{\abs{U}\neq (1\pm\eps^2)\eul^{-2k_3}(1-\eul^{-2})^{k_1+k_2}n}{\cA}\leq \exp(-\log^{7/6}n).
    \end{equation*}
    To this end, it suffices to show that for all~$\ell\in[0;k_2]$ we have
    \begin{equation*}
      \cpr[\bigg]{\abs{U\cap X_\ell}\neq (1\pm \eps^2)\eul^{-2k_3}\binom{k_2}{\ell}(1-\eul^{-2})^{k_1}(1-\eul^{-1})^{k_2-\ell}(\eul^{-1}-\eul^{-2})^{\ell}n}{\cA}\leq \exp(-\log^{6/5} n)
    \end{equation*}
    since then, we obtain
    \begin{equation*}
      \begin{aligned}
        \cpr{\abs{U}\neq (1\pm\eps^2)\eul^{-2k_3}(1-\eul^{-2})^{k_1+k_2}n}{\cA}\hspace{-6.75cm}\\
        &=\cpr[\bigg]{\sum_{\ell\in[0;k_2]}\abs{U\cap X_\ell}\neq (1\pm \eps^2)\eul^{-2k_3}(1-\eul^{-2})^{k_1}\sum_{\ell\in[0;k_2]}\binom{k_2}{\ell}(1-\eul^{-1})^{k_2-\ell}(\eul^{-1}-\eul^{-2})^{\ell}n}{\cA}\\
        &\leq\sum_{\ell\in[0;k_2]}\cpr[\bigg]{\abs{U\cap X_\ell}\neq (1\pm \eps^2)\eul^{-2k_3}\binom{k_2}{\ell}(1-\eul^{-2})^{k_1}(1-\eul^{-1})^{k_2-\ell}(\eul^{-1}-\eul^{-2})^{\ell}n}{\cA}\\
        &\leq \exp(-\log^{7/6}n).
      \end{aligned}
    \end{equation*}
    Hence, we fix~$\ell\in[0;k_2]$ and turn to estimating~$\abs{U\cap X_\ell}$.

    Consider the events
    \begin{equation*}
      \begin{gathered}
        \cU:=\set[\bigg]{\abs{U\cap X_\ell}=(1\pm \eps^2)\eul^{-2k_3}\binom{k_2}{\ell}(1-\eul^{-2})^{k_1}(1-\eul^{-1})^{k_2-\ell}(\eul^{-1}-\eul^{-2})^{\ell}n}\\
        \text{and }\cX:=\set[\bigg]{ \abs{X_\ell}=(1\pm \eps^3)\binom{k_2}{\ell}\eul^{-\ell}(1-\eul^{-1})^{k_2-\ell}n }.
      \end{gathered}
    \end{equation*}
    By \cref{lemma: exclusivity block}, we have~$\pr{\cX^\comp}\leq \exp(-\log^{5/4} n)$ and by \cref{lemma: tree probability}~\cref{item: tree probability subtree} together with a union bound, we have~$\pr{\cA^\comp}\leq n^{-1/2}$, which yields~$\cpr{\cX^\comp}{\cA}\leq 2\exp(-\log^{5/4}n)$. 
    Therefore, since
    \begin{equation*}
      \cpr{\cU^\comp}{\cA}
      =\cpr{\cU^\comp\cap \cX}{\cA}+\cpr{\cU^\comp\cap \cX^\comp}{\cA}
      \leq \cpr{\cU^\comp}{\cA\cap\cX}+\cpr{\cX^\comp}{\cA},
    \end{equation*}
    it suffices to show that~$\cpr{\cU^\comp}{\cA\cap \cX}\leq \exp(-\log^{5/4}n)$.
    To this end, fix outcomes~$f_{c_1}^*,\ldots,f_{c_{k_2}}^*$ of~$f_{c_1},\ldots,f_{c_{k_2}}$ such that when they occur, the event~$\cA\cap \cX$ occurs and let~$\cX^*:=\bigcap_{i\in[k_2]}\set{f_{c_i}=f_{c_i}^*}$.
    Let~$X_\ell^*$ denote the unique set that satisfies~$X_\ell=X_\ell^*$ whenever~$\cX^*$ occurs.
    Changing a single element in~$F_1$ can greatly impact~$\abs{U\cap X_\ell}$ if distinct trees are allowed to share many edges, where we say that two rooted trees~$f$ and~$g$ on~$V$ share an edge~$(u,v)\in V^2$ if~$f(u)=v=g(u)$, which prevents a direct application of \cref{lemma: mcdiarmid}.
    To circumvent this, we consider a sequence~$\Ftilde$ of~$n-1$ rooted trees where for all~$c\in\set{c_1,\ldots,c_{k_2}}$, the~$c$-th element of~$\Ftilde$ is~$f_{c}^*$ and where for all~$c\in[n-1]\setminus\set{c_1,\ldots,c_{k_2}}$, the~$c$-th element of~$\Ftilde$ is chosen independently uniformly at random among all trees~$f$ on~$V$ with root~$r_c$ that satisfy~$\abs{\cset{ (u,v)\in f_{c_1}^*,\ldots,f_{c_{k_2}}^* }{ f(u)=v }}\leq \log^3 n$.
    Similarly as above, we also consider the subsequence~$\Ftilde_1$ of~$\Ftilde$ of length~$n-k_2-1$ that skips the entries at the indices~$c_1,\ldots,c_{k_2}$.
    We then exploit the fact that by \cref{lemma: tree avoiding}, the sequences~$F_1$ and~$\Ftilde_1$ are very closely related.

    To this end, let
    \begin{equation*}
      \Utilde:=\set*{\setlength{\arraycolsep}{0pt}\begin{array}{ll} x\in V' \mathrel{}\colonDelimiter\mathrel{}& (v_i,x)\notin\pexcl{\Ftilde_1}\stforall i\in[k_1]\stand (c_i,x)\notin\pexcl{\Ftilde}\stforall i\in[k_2]\\&\quad\text{and } (f_{c_i'}^*(v_i'),x)\in\pexcl{\Ftilde_1}\stforall i\in[k_3]  \end{array}}
    \end{equation*}
    and consider the events
    \begin{equation*}
      \begin{gathered}
        \cUtilde:=\set[\bigg]{\abs{\Utilde\cap X_\ell^*}=(1\pm \eps^2)\eul^{-2k_3}\binom{k_2}{\ell}(1-\eul^{-2})^{k_1}(1-\eul^{-1})^{k_2-\ell}(\eul^{-1}-\eul^{-2})^{\ell}n},\\
        \cG:=\set{ \abs{\cset{ (u,v)\in f_{c_1}^*,\ldots,f_{c_{k_2}}^* }{ f_c(u)=v }}\leq\log^3 n\stforall c\in[n-1]\setminus\set{c_1,\ldots,c_{k_2}} }.
      \end{gathered}
    \end{equation*}
    We have
    \begin{equation}\label{equation: U to Utilde}
      \begin{aligned}
        \cpr{\cU^\comp}{\cX^*}
        &\leq \frac{\cpr{\cU^\comp}{\cG\cap\cX^*}\pr{\cG\cap\cX^*}+\pr{\cG^\comp\cap\cX^*}}{\pr{\cX^*}}
        =\cpr{\cU^\comp}{\cG\cap\cX^*}\pr{\cG}+\pr{\cG^\comp}\\
        &\leq \cpr{\cU^\comp}{\cG\cap \cX^*}+\pr{\cG^\comp}
        =\pr{\cUtilde^\comp}+\pr{\cG^\comp},
      \end{aligned}
    \end{equation}
    so since \cref{lemma: tree avoiding} together with a union bound implies~$\pr{\cG^\comp}\leq \exp(-\log^{4/3} n)$, it suffices to obtain~$\pr{\cUtilde^\comp}\leq\exp(-n^{1/2})$.
    Let
    \begin{equation*}
      Y:=\bigcup_{i\in[k_2]}f_{c_{i}}^*(\set{v_1,\ldots,v_{k_1}}\setminus \set{r_{c_i}})\cup \bigcup_{i,j\in[k_2]}f_{c_i}^*(f_{c_{j}}^*(\set{v_1,\ldots,v_{k_1}}\setminus \set{r_{c_j}})\setminus\set{r_{c_i}}).
    \end{equation*}
    For all~$x\in X_\ell^*\setminus Y$, again using~$\pr{\cG^\comp}\leq \exp(-\log^{4/3} n)$, by \cref{lemma: tree block probability}, we have
    \begin{equation}\label{equation: Utilde to U}
      \begin{aligned}
        \pr{x\in\Utilde}
        &=\cpr{x\in U}{\cG\cap\cX^*}
        =\frac{\pr{\set{x\in U}\cap \cX^*}\pm\pr{\cG^\comp\cap\cX^*}}{\pr{\cG\cap\cX^*}}\\
        &=\frac{\cpr{x\in U}{\cX^*}\pm\pr{\cG^\comp}}{\pr{\cG}}
        =(1\pm\eps^3)\eul^{-2k_3}(1-\eul^{-2})^{k_1}(1-\eul^{-1})^{\ell}
      \end{aligned}
    \end{equation}
    and thus
    \begin{equation*}
      \ex{\abs{\Utilde\cap X_\ell^*}}
      =(1\pm 3\eps^3)\eul^{-2k_3}\binom{k_2}{\ell}(1-\eul^{-2})^{k_1}(1-\eul^{-1})^{k_2-\ell}(\eul^{-1}-\eul^{-2})^{\ell}n.
    \end{equation*}
    Given an outcome of~$\Ftilde_1$, changing one of its elements to obtain a different possible outcome changes~$\abs{\Utilde\cap X_\ell^*}$ by at most~$\log^4 n$, so from \cref{lemma: mcdiarmid}, we obtain
    \begin{equation*}
        \pr{\cUtilde^\comp}
        \leq \pr{\abs{\Utilde\cap X_\ell^*}\neq (1\pm \eps^3)\ex{\abs{\Utilde\cap X_\ell^*}}}
        \leq \exp\paren[\bigg]{ -\frac{\eps^7 n^2}{n\log^8 n} }
        \leq \exp(-n^{1/2}),
    \end{equation*}
    which completes the proof.

    \item We argue similarly as above.
    Again, let~$F_0:=f_{c_1},\ldots,f_{c_{k_1}}$ and let~$F_1$ denote the subsequence of~$F$ of length~$n-k_1-1$ that skips the entries at the indices~$c_1,\ldots,c_{k_1}$.
    Let
    \begin{equation*}
      U:=\set*{\setlength{\arraycolsep}{0pt}\begin{array}{ll}v\in V' \mathrel{}\colonDelimiter\mathrel{}& (v,c_i)\notin\pexcl{F}\stforall i\in[k_1]\stand (v,x_i)\notin\pexcl{F_1}\stforall i\in[k_2]\\&\quad\text{and } (f_{c'_i}(v),x'_i)\in\pexcl{F_1} \stforall i\in[k_3]\\&\quad\text{and } f_{c'}(v)\neq f_{c''}(v)\text{ for all distinct } c',c''\in\set{c'_1,\ldots,c'_{k_3}} \end{array}}.
    \end{equation*}
    First, we again observe that instead of~$m$, we may consider~$\abs{U}$ as they are essentially the same, however, here we rely on \cref{lemma: tree avoiding,lemma: tree degree bounds} for this observation.
    Similarly as above, considering~$\abs{U}$ instead of~$m$ has the main advantage that working with the definition of~$U$, we may more easily split our analysis into two parts.
    Observe that in addition to this, for~$U$ we only consider vertices~$v\in V'$ that are well-behaved in the sense that~$f_{c'}(v)\neq f_{c''}(v)$ holds for all distinct~$c',c''\in\set{c'_1,\ldots,c'_{k_3}}$ which will be convenient for our analysis.
    In the first part, we again focus on the behavior of~$F_0$ by considering the sets
    \begin{equation*}
      X_\ell:=\set*{\setlength{\arraycolsep}{0pt}\begin{array}{ll}v\in V' \mathrel{}\colonDelimiter\mathrel{}& \abs{\cset{ c\in[k_1] }{ (v,c)\in\pexcl{F_0} }}=\ell\\&\quad\text{and } f_{c'}(v)\neq f_{c''}(v)\text{ for all distinct } c',c''\in\set{c'_1,\ldots,c'_{k_3}} \end{array}}
    \end{equation*}
    with~$\ell\in[0;k_1]$, and in the second part, we again analyze the subsequent interaction of~$F_1$ with those sets by estimating the sizes of the intersections~$U\cap X_\ell$ with~$\ell\in[0;k_1]$.
    As~$U$ is the disjoint union of these intersections, this again ultimately yields the desired estimate for~$\abs{U}$ and thereby for~$m$.
    Here, the insights we require for the first part again follow from \cref{lemma: exclusivity block}, and for the second part, we rely on \cref{lemma: tree block probability,lemma: tree degree bounds,lemma: tree avoiding} to apply \cref{lemma: mcdiarmid}.
    In detail, we argue as follows.

    First, note that as a consequence of \cref{lemma: tree avoiding}, with probability at least~$1-\exp(-\log^{4/3} n)$, we have
    \begin{equation*}
      \abs{\cset{ (u,v)\in V^2 }{ f_{c}(u)=f_d(u)=v\text{ for some distinct }c,d\in\set{c_1,\ldots,c_{k_1}}}}\leq k_1\log^2 n
    \end{equation*}
    and thus
    \begin{equation}\label{equation: same successor bound}
      \ntilde:=\abs{\cset{ v\in V }{ f_{c}(v)=f_d(v)\text{ for some distinct }c,d\in\set{c_1,\ldots,c_{k_1}}}}\leq k_1\log^2 n.
    \end{equation}
    Hence, additionally relying on \cref{lemma: tree degree bounds} and a union bound, with probability at least~$1-\exp(-\log^{5/4} n)$ we have
    \begin{equation*}
      \begin{aligned}
        m&=\abs{U}\pm \sum_{i\in[k_2]}\abs{\cset{ v\in V }{ (v,x_i)\in F_0 }}\pm\sum_{i\in[k_3]}\abs{\cset{ v\in V\setminus\set{r_{c_i'}} }{ (f_{c'_i}(v),x'_i)\in F_0 }}\pm \ntilde\\
        &=\abs{U}\pm k_1k_2\log^2 n\pm k_1k_3\log^4 n\pm k_1\log^2 n.
      \end{aligned}
    \end{equation*}
    Thus, relying on a union bound, it suffices to show that with probability at least~$1-\exp(-\log^{7/6} n)$, we have
    \begin{equation*}
      \abs{U}=(1\pm\eps^2)\eul^{-2k_3}(1-\eul^{-2})^{k_1+k_2}n.
    \end{equation*}
    To this end, it suffices to show that for all~$\ell\in[0;k_1]$, with probability at least~$1-\exp(-\log^{6/5} n)$, we have
    \begin{equation*}
      \abs{U\cap X_\ell}=(1\pm\eps^2)\binom{k_1}{\ell}\eul^{-2k_3}(1-\eul^{-2})^{k_2}(1-\eul^{-1})^{k_1-\ell}(\eul^{-1}-\eul^{-2})^\ell n
    \end{equation*}
    since then, using a union bound, we obtain that with probability at least~$1-\exp(-\log^{7/6} n)$, we have
    \begin{equation*}
      \begin{aligned}
        \abs{U}
        &=\sum_{\ell\in[0;k_1]}\abs{U\cap X_\ell}
        =(1\pm\eps^2)\eul^{-2k_3}(1-\eul^{-2})^{k_2}\paren[\Big]{\sum_{\ell\in[0;k_1]} \binom{k_1}{\ell}(1-\eul^{-1})^{k_1-\ell}(\eul^{-1}-\eul^{-2})^\ell}n\\
        &=(1\pm\eps^2)\eul^{-2k_3}(1-\eul^{-2})^{k_1+k_2}n.
      \end{aligned}
    \end{equation*}
    Hence, we fix~$\ell\in[0;k_1]$ and turn to estimating~$\abs{U\cap X_\ell}$.
    Consider the events
    \begin{equation*}
      \begin{gathered}
        \cU:=\set[\bigg]{\abs{U\cap X_\ell}=(1\pm\eps^2)\eul^{-2k_3}\binom{k_1}{\ell}(1-\eul^{-2})^{k_2}(1-\eul^{-1})^{k_1-\ell}(\eul^{-1}-\eul^{-2})^\ell n},\\
        \cX:=\set[\bigg]{\abs{X_\ell}=(1\pm\eps^3)\binom{k_1}{\ell}\eul^{-\ell}(1-\eul^{-1})^{k_1-\ell}n}\\
        \text{and}\quad
        \cG_0:=\set{ \abs{f_c^{-1}(v)}\leq\log^2 n\stforall c\in \set{c_1,\ldots,c_{k_1}}, v\in V }.
      \end{gathered}
    \end{equation*}
    Combining the fact that~\cref{equation: same successor bound} holds with probability at least~$1-\exp(-\log^{4/3} n)$ with \cref{lemma: exclusivity block}, by a union bound, we obtain that with probability at least~$1-2\exp(-\log^{5/4} n)$, we have
    \begin{equation*}
      \abs{X_\ell}=(1\pm \eps^4)\binom{k_1}{\ell}\eul^{-\ell}(1-\eul^{-1})^{k_1-\ell}n\pm \ntilde\pm \khat
      =(1\pm \eps^3)\binom{k_1}{\ell}\eul^{-\ell}(1-\eul^{-1})^{k_1-\ell}n.
    \end{equation*}
    Hence, we have~$\pr{\cX^\comp}\leq 2\exp(-\log^{5/4} n)$.
    Furthermore, by \cref{lemma: tree degree bounds} and a union bound, we have~$\pr{\cG_0^\comp}\leq \exp(-\log^{5/4}n)$.
    Thus, since~$\pr{\cU^\comp}\leq\cpr{\cU^\comp}{\cG_0\cap\cX}+\pr{\cG_0^\comp}+\pr{\cX^\comp}$, it suffices to show that~$\cpr{\cU^\comp}{\cG_0\cap \cX}\leq\exp(-\log^{5/4} n)$.
    To this end, fix outcomes~$f_{c_1}^*,\ldots,f_{c_{k_1}}^*$ of~$f_{c_1},\ldots,f_{c_{k_1}}$ such that when they occur, the event~$\cG_0\cap\cX$ occurs and let~$\cX^*:=\bigcap_{i\in[k_1]}\set{f_{c_i}=f_{c_i}^*}$.
    Let~$X_\ell^*$ denote the unique set that satisfies~$X_\ell=X_\ell^*$ whenever~$\cX^*$ occurs.
    For reasons similar to those given above, we consider a sequence~$\Ftilde$ of~$n-1$ rooted trees where for all~$c\in\set{c_1,\ldots,c_{k_1}}$, the~$c$-th element of~$\Ftilde$ is~$f_c^*$ and where for all~$c\in[n-1]\setminus\set{c_1,\ldots,c_{k_1}}$, the~$c$-th element of~$\Ftilde$ is chosen independently uniformly at random among all trees~$f$ on~$V$ with root~$r_c$ that satisfy~$\abs{f^{-1}(v)}\leq\log^2 n$ for all~$v\in V$ and~$\abs{\cset{ (u,v)\in f_{c_1}^*,\ldots,f_{c_{k_1}}^* }{f(u)=v}}\leq\log^3 n$.
    Again, we also consider the subsequence~$\Ftilde_1$ of~$\Ftilde$ of length~$n-k_1-1$ that skips the entries at the indices~$c_1,\ldots,c_{k_1}$ and then exploit the fact that by \cref{lemma: tree degree bounds,lemma: tree avoiding}, the sequences~$F_1$ and~$\Ftilde_1$ are very closely related.
    
    To this end, let
    \begin{equation*}
      \Utilde:=\set*{\setlength{\arraycolsep}{0pt}\begin{array}{ll}v\in V' \mathrel{}\colonDelimiter\mathrel{}& (v,c_i)\notin\pexcl{\Ftilde}\stforall i\in[k_1]\stand (v,x_i)\notin\pexcl{\Ftilde_1}\stforall i\in[k_2]\\&\quad\text{and } (f_{c'_i}^*(v),x'_i)\in\pexcl{\Ftilde_1} \stforall i\in[k_3]\\&\quad\text{and } f_{c'}^*(v)\neq f_{c''}^*(v)\text{ for all distinct } c',c''\in\set{c'_1,\ldots,c'_{k_3}} \end{array}}
    \end{equation*}
    and consider the events
    \begin{equation*}
      \begin{gathered}
        \cUtilde:=\set[\bigg]{\abs{\Utilde\cap X_\ell^*}=(1\pm\eps^2)\eul^{-2k_3}\binom{k_1}{\ell}(1-\eul^{-2})^{k_2}(1-\eul^{-1})^{k_1-\ell}(\eul^{-1}-\eul^{-2})^\ell n},\\
        \text{and}\quad
        \cG_1:=\set*{\setlength{\arraycolsep}{0pt}\begin{array}{ll}\abs{f_c^{-1}(w)}\leq\log^2 n\stand \abs{\cset{ (u,v)\in f_{c_1}^*,\ldots,f_{c_{k_1}}^* }{f_c(u)=v}}\leq\log^3 n\\\quad\text{for all } c\in[n-1]\setminus\set{c_1,\ldots,c_{k_1}},w\in V  \end{array}}.
      \end{gathered}
    \end{equation*}
    As in~\cref{equation: U to Utilde} however with~$\cG_1$ in place of~$\cG$, we have~$\cpr{\cU^\comp}{\cX^*}\leq \pr{\cUtilde^\comp}+\pr{\cG_1^\comp}$, so since \cref{lemma: tree degree bounds,lemma: tree avoiding} together with a union bound imply~$\pr{\cG_1^\comp}\leq \exp(-\log^{5/4} n)/2$, it suffices to obtain~$\pr{\cUtilde^\comp}\leq\exp(-n^{1/2})$.
    Let
    \begin{equation*}
      Y:=\bigcup_{i\in[k_1]}(f_{c_i}^*)^{-1}(\set{x_1,\ldots,x_{k_2}}).
    \end{equation*}
    For all~$x\in X_\ell^*\setminus Y$, again using~$\pr{\cG_1^\comp}\leq \exp(-\log^{5/4} n)$, by \cref{lemma: tree block probability}, similarly as in~\cref{equation: Utilde to U}, we have
    \begin{equation*}
        \pr{x\in \Utilde}
        =\frac{\cpr{x\in U}{\cX^*}\pm\pr{\cG_1^\comp}}{\pr{\cG_1}}
        =(1\pm\eps^3)\eul^{-2k_3}(1-\eul^{-2})^{k_2}(1-\eul^{-1})^\ell
    \end{equation*}
    and thus
    \begin{equation*}
      \ex{\abs{\Utilde\cap X_\ell^*}}
      =(1\pm 3\eps^3)\eul^{-2k_3}\binom{k_1}{\ell}(1-\eul^{-2})^{k_2}(1-\eul^{-1})^{k_1-\ell}(\eul^{-1}-\eul^{-2})^\ell n.
    \end{equation*}
    Given an outcome of~$\Ftilde_1$, changing one of its elements to obtain a different possible outcome changes~$\abs{\Utilde\cap X_\ell^*}$ by at most~$\log^5 n$, so from \cref{lemma: mcdiarmid}, we obtain
    \begin{equation*}
      \pr{\cUtilde^\comp}
      \leq \pr{\abs{\Utilde\cap X_\ell^*}\neq (1\pm\eps^3)\ex{\abs{\Utilde\cap X_\ell^*}}}
      \leq \exp\paren[\bigg]{-\frac{\eps^7 n^2}{n\log^{10} n}}
      \leq \exp(-n^{1/2}),
    \end{equation*}
    which completes the proof.

    \item Similarly as above, changing a single element in~$F$ can greatly impact~$m$.
    To circumvent this here, for a sequence~$F'=f_1',\ldots,f_{n-1}'$ of rooted trees on~$V$, we set
    \begin{equation*}
      Z_{F'}:=\cset{v\in V}{ \abs{\cset{c\in [n-1]}{v\in f_c'(\set{v_1,\ldots,v_{k_1}}\cap\dom(f_c'))}}> \log^2 n }
    \end{equation*}
    and we set
    \begin{equation*}
      \begin{gathered}
        U':=\set*{\setlength{\arraycolsep}{0pt}\begin{array}{ll}c\in C \mathrel{}\colonDelimiter\mathrel{}& (v_i,c)\notin\pexcl{F}\stforall i\in[k_1]\stand (c,x_i)\notin\pexcl{F}\stforall i\in[k_2]\\&\quad\text{and } (f_{c}(v_i'),x_i')\in\pexcl{F}\stforall i\in[k_3]\end{array}}\\
        \text{and}\quad U:=\cset{c\in U'}{f_c(v_i')\notin Z_F\stforall i\in[k_3]}
      \end{gathered}
    \end{equation*}
    and consider the event~$\cU:=\set{ \abs{U}= (1\pm\eps)\eul^{-2k_3}(1-\eul^{-2})^{k_1+k_2} n}$.
    Additionally, similarly as above, we consider a sequence~$\Ftilde=\ftilde_1,\ldots,\ftilde_{n-1}$ of rooted trees where for all~$c\in[n-1]$, the rooted tree~$\ftilde_c$ is chosen independently uniformly at random among all trees~$f$ on~$V$ with root~$r_c$ that satisfy~$\abs{f^{-1}(v)}\leq\log^2 n$ for all~$v\in V$ and we set
    \begin{equation*}
        \Utilde:=\set*{\setlength{\arraycolsep}{0pt}\begin{array}{ll}c\in C \mathrel{}\colonDelimiter\mathrel{}& (v_i,c)\notin\pexcl{\Ftilde}\stforall i\in[k_1]\stand (c,x_i)\notin\pexcl{\Ftilde}\stforall i\in[k_2]\\&\quad\text{and } (\ftilde_{c}(v_i'),x_i')\in\pexcl{\Ftilde}\stand \ftilde_c(v_i')\notin Z_{\Ftilde}\stforall i\in[k_3] \end{array}}
    \end{equation*}
    and define the events
    \begin{equation*}
      \begin{gathered}
        \cUtilde:=\set{ \abs{\Utilde}= (1\pm\eps)\eul^{-2k_3}(1-\eul^{-2})^{k_1+k_2}n },\\
        \cG:=\set{ \abs{f_c^{-1}(v)}\leq\log^2 n\stforall c\in[n-1],v\in V }.
      \end{gathered}
    \end{equation*}
    We have~$m=\abs{U'}$ and from \cref{lemma: colors avoiding}~\cref{item: colors avoiding hitting vertex}, we obtain~$\pr{m\neq \abs{U}}\leq \pr{Z_F\neq\emptyset}\leq \exp(-\log^{4/3}n)$, so it suffices to show that~$\pr{\cU^\comp}\leq \exp(-\log^{7/6}n)$.
    We have~$\pr{\cU^\comp}\leq\cpr{\cU^\comp}{\cG}+\pr{\cG^\comp}=\pr{\cUtilde^\comp}+\pr{\cG^\comp}$, so since \cref{lemma: tree degree bounds} together with a union bound implies~$\pr{\cG^\comp}\leq\exp(-\log^{5/4}n)$, it suffices to obtain~$\pr{\cUtilde^\comp}\leq\exp(-n^{1/2})$.
    
    To this end, for~$c\in C$, we first consider~$\pr{c\in U}$ to obtain an estimate for~$\pr{c\in\Utilde}$.
    Fix~$c\in C$, let
    \begin{equation*}
      \begin{aligned}
        \cG_c&:=\set{ \abs{f_c(\set{v_1,\ldots,v_{k_1}})}=k_1}\cap \set{f_c(\set{v_1,\ldots,v_{k_1}}\setminus\set{r_c})\cap \set{x_1,\ldots,x_{k_2}}=\emptyset}\\&\qquad\qquad\cap \set{f_c(f_c(\set{v_1,\ldots,v_{k_1}}\setminus\set{r_c})\setminus\set{r_c})\cap \set{x_1,\ldots,x_{k_2}}=\emptyset}
      \end{aligned}
    \end{equation*}
    and for~$\ell\in [0;k_1+k_2]$, let
    \begin{equation*}
      \cX_\ell:=\set{ \abs{ \cset{ i\in[k_1] }{ (v_i,1)\in\pexcl{f_c} } }+\abs{\cset{ i\in[k_2] }{ (1,x_i)\in\pexcl{f_c} }}=\ell}.
    \end{equation*}
    Note that due to~\cref{lemma: tree probability}~\cref{item: tree probability subtree} together with a union bound, we have
    \begin{equation}\label{equation: probability of G_c}
      \pr{\cG_c^\comp}
      \leq \frac{3k_1^2}{n}+\frac{2k_1k_2}{n}+\frac{3k_1k_2}{n}
      \leq \frac{8\khat^2}{n}
    \end{equation}
    and therefore, \cref{lemma: tree probability vertices} yields
    \begin{equation*}
      \begin{aligned}
        \pr{\cG_c\cap \cX_\ell}
        &=\pr{\cX_\ell}\pm\pr{\cG_c^\comp}
        =(1\pm \eps^7)\binom{k_1+k_2}{\ell}\eul^{-\ell}(1-\eul^{-1})^{k_1+k_2-\ell}\pm \frac{8\khat^2}{n}\\
        &=(1\pm \eps^6)\binom{k_1+k_2}{\ell}\eul^{-\ell}(1-\eul^{-1})^{k_1+k_2-\ell}.
      \end{aligned}
    \end{equation*}
    Thus, using \cref{lemma: tree block probability,equation: probability of G_c}, we obtain
    \begin{equation*}
      \begin{aligned}
        \pr{c\in U}
        &=\pr{c\in U'}-\pr{c\in U'\setminus U}
        =\pr{c\in U'}\pm \pr{Z_F\neq\emptyset}
        =\pr{\set{c\in U'}\cap\cG_c}\pm\pr{\cG_c^\comp}\pm \frac{1}{n}\\
        &=\sum_{\ell\in[0;k_1+k_2]}\cpr{c\in U'}{\cG_c\cap \cX_\ell}\pr{\cG_c\cap \cX_\ell}\pm \frac{9\khat^2}{n}\\
        &=(1\pm\eps^6)\eul^{-2k_3}\sum_{\ell\in[0;k_1+k_2]}(1-\eul^{-1})^\ell\pr{\cG_c\cap \cX_\ell}\pm \frac{9\khat^2}{n}\\
        &=(1\pm \eps^5)\eul^{-2k_3}\sum_{\ell\in[0;k_1+k_2]}(1-\eul^{-1})^\ell\binom{k_1+k_2}{\ell}\eul^{-\ell}(1-\eul^{-1})^{k_1+k_2-\ell}\pm \frac{9\khat^2}{n}\\
        &=(1\pm\eps^4)\eul^{-2k_3}(1-\eul^{-2})^{k_1+k_2}.
      \end{aligned}
    \end{equation*}
    Using~$\pr{\cG^\comp}\leq \exp(-\log^{5/4}n)$, this entails
    \begin{equation*}
      \pr{c\in\Utilde}
      =\cpr{c\in U}{\cG}
      =\frac{\pr{c\in U}\pm\pr{\cG^\comp}}{\pr{\cG}}
      =(1\pm\eps^3)\eul^{-2k_3}(1-\eul^{-2})^{k_1+k_2}
    \end{equation*}
    and hence~$\ex{\abs{\Utilde}}=(1\pm\eps^2)\eul^{-2k_3}(1-\eul^{-2})^{k_1+k_2}n$.
    Given an outcome of~$\Ftilde$, changing one of its elements changes~$\abs{\Utilde}$ by at most~$\log^5 n$, so from \cref{lemma: mcdiarmid}, we obtain
    \begin{equation*}
      \pr{\cUtilde^\comp}
      \leq\pr{\abs{\Utilde}\neq (1\pm \eps^2)\ex{\abs{\Utilde}}}
      \leq\exp\paren[\bigg]{-\frac{\eps^5n^2}{n\log^{10} n}}
      \leq\exp(-n^{1/2}),
    \end{equation*}
    which completes the proof.\qedhere
  \end{prenumerate}
\end{proof}

\begin{lemma}\label{lemma: pseudorandom exceptions}
  For all~$\eps>0$, there exists~$n_0$ such that for all~$n\geq n_0$, the following holds.
  Let~$V$ denote an~$n$-set disjoint from~$[n]$ and choose distinct~$r_1,\ldots,r_{n-1}\in V$.
  Suppose that~$F=f_1,\ldots,f_{n-1}$ is a sequence of rooted trees where for all~$c\in[n-1]$, the rooted tree~$f_c$ is chosen independently uniformly at random among all rooted trees on~$V$ with root~$r_c$.
  Then, with probability at least~$1-\exp(-\log^{11/10}n)$, for all~$v\in V$ and~$c\in[n-1]$ with~$r_c\neq v$, the following statements hold simultaneously.
  \begin{renumerate}
    \item For all~$d\in[n-1]$ with~$r_d\neq v$, let
    \begin{equation*}
      N_{d}:=\cset{ x\in V\setminus\set{v} }{ (v,x),(c,x),(d,x)\notin\pexcl{F}\stand (f_{c}(v),x),(f_{d}(v),x)\in\pexcl{F}}.
    \end{equation*}
    Then, we have
    \begin{equation*}
      \abs{\cset{ d\in[n-1]\setminus\set{c} }{ r_d\neq v\stand \abs{N_d}\neq (1\pm\eps)\eul^{-4}(1-\eul^{-2})^3n }}\leq \log^2 n.
    \end{equation*}
    \item For all~$w\in V\setminus\set{r_c}$, let
    \begin{equation*}
      N_{w}:=\cset{ x\in V\setminus\set{v,w} }{ (v,x),(w,x),(c,x)\notin\pexcl{F}\stand (f_{c}(v),x),(f_{c}(w),x)\in\pexcl{F}}.
    \end{equation*}
    Then, we have
    \begin{equation*}
      \abs{\cset{ w\in V\setminus\set{r_c,v} }{ \abs{N_w}\neq (1\pm\eps)\eul^{-4}(1-\eul^{-2})^3n }}\leq \log^3 n.
    \end{equation*}
  \end{renumerate}
\end{lemma}

\begin{proof}
  Assuming that~$\eps$ is sufficiently small and~$n$ sufficiently large in terms of~$\eps$, we show that as a consequence of \cref{lemma: triangle pseudorandomness}~\cref{item: triangle pseudorandomness vertex color}, both parts hold with probability at least~$1-\exp(-\log^{10/9}n)$.
  Then, a union bound completes the proof.
  \begin{prenumerate}
    \item Let
    \begin{equation*}
      \begin{gathered}
        C:=\cset{ d\in[n-1]\setminus\set{c} }{ r_d\neq v\stand \abs{N_d}\neq (1\pm\eps)\eul^{-4}(1-\eul^{-2})^3n }\\
        \text{and}\quad D:=\cset{ d\in[n-1]\setminus\set{c} }{ v\neq r_d\stand f_c(v)=f_d(v) }
      \end{gathered}
    \end{equation*}
    and consider the events
    \begin{equation*}
      \cA:=\set{\abs{C}\leq \log^2 n},\quad
      \cB:=\set{\abs{D}\leq \log^2 n},\quad
      \cC:=\set{C\subseteq D}.
    \end{equation*}
    We wish to show that~$\pr{\cA}\geq 1-\exp(-\log^{10/9}n)$.
    Note that
    \begin{equation*}
      \pr{\cA^\comp}
      \leq \pr{\cA^\comp\cap\cC}+\pr{\cC^\comp}
      \leq \pr{\cB^\comp}+\pr{\cC^\comp}.
    \end{equation*}
    By \cref{lemma: triangle pseudorandomness}~\cref{item: triangle pseudorandomness vertex color}, we have~$\pr{\cC^\comp}\leq \exp(-\log^{9/8} n)$, so using a union bound, it suffices to obtain~$\pr{\cB^\comp}\leq \exp(-\log^{3/2} n)$.
    For every possible outcome~$f_c^*$ of~$f_c$ and all~$d\in[n-1]\setminus\set{c}$ with~$r_d\neq v$, by \cref{lemma: tree probability}, we have~$\cpr{f_d(v)=f_c(v)}{f_c=f_c^*}\leq 3/n$, so we obtain
    \begin{equation*}
      \cex{\abs{D}}{f_c=f_c^*}\leq \sum_{\substack{d\in [n-1]\setminus\set{c}\colon r_d\neq v}}\cpr{f_d(v)=f_c(v)}{f_c=f_c^*}\leq 3.
    \end{equation*}
    Thus,~$\pr{\cB^\comp}\leq\exp(-\log^{3/2}n)$ is a consequence of \cref{lemma: chernoff}.
    \item Let
    \begin{equation*}
        W:=\cset{ w\in V\setminus\set{r_c,v} }{ \abs{N_w}\neq (1\pm\eps)\eul^{-4}(1-\eul^{-2})^3n }
        \qtand X:=f_c^{-1}(\set{v,f_c(v)})\cup\set{f_c(v)}
    \end{equation*}
    and consider the events
    \begin{equation*}
      \cA:=\set{\abs{W}\leq \log^3 n},\quad
      \cB:=\set{\abs{X}\leq \log^3 n},\quad
      \cC:=\set{W\subseteq X}.
    \end{equation*}
    We wish to show that~$\pr{\cA}\geq 1-\exp(-\log^{10/9}n)$.
    Note that
    \begin{equation*}
      \pr{\cA^\comp}
      \leq \pr{\cA^\comp\cap\cC}+\pr{\cC^\comp}
      \leq \pr{\cB^\comp}+\pr{\cC^\comp}.
    \end{equation*}
    By \cref{lemma: tree degree bounds}, we have~$\pr{\cB^\comp}\leq\exp(-\log^{4/3} n)$, and by \cref{lemma: triangle pseudorandomness}~\cref{item: triangle pseudorandomness vertex color}, we have~$\pr{\cC^\comp}\leq \exp(-\log^{9/8} n)$.\qedhere
  \end{prenumerate}
\end{proof}

\section{Growing trees}\label{section: growing}
We are now ready to prove \cref{theorem: random trees}.
In view of \cref{theorem: pseudorandom transversal trees}, it suffices to show that with high probability, rooted trees chosen uniformly at random exhibit the pseudorandomness properties required in \cref{theorem: pseudorandom transversal trees}.
We prove this in \cref{lemma: random trees are pseudorandom} below, which follows from \cref{lemma: triangle pseudorandomness,lemma: pseudorandom exceptions,lemma: colors avoiding,lemma: tree degree bounds,lemma: two avoiding}.

\begin{lemma}\label{lemma: random trees are pseudorandom}
  For all~$\eps\in(0,1]$, there exists~$n_0$ such that for all~$n\geq n_0$, the following holds.
  Let~$V$ denote an~$n$-set and consider distinct~$r_1,\ldots,r_{n-1}\in V$.
  Suppose that~$F=f_1,\ldots,f_{n-1}$ is a sequence of rooted trees such that for all~$i\in[n-1]$, the rooted tree~$f_i$ is chosen independently uniformly at random among all rooted trees on~$V$ with root~$r_i$.
  Then, with probability at least~$1-\exp(-\log^{12/11} n)$, the sequence~$F$ is~$(1-\eul^{-2},\eul^{-2},\eps,\eul^{-16}(1-\eul^{-2})^{8}/2)$-pseudorandom.
\end{lemma}

\begin{proof}
  We may assume~$V\cap [n]=\emptyset$.
  Let the transversal seed for~$F$ be given by the sequences~$G=g_1,\ldots,g_{n-1}$ and~$\Gamma=\gamma_1,\ldots,\gamma_{n-1}$ and, assuming that for all~$i\in[n-1]$, the function~$\gamma_i$ has nonempty domain, let~$\cG$ with tripartition~$V,[n-1],I_{n-1}$ denote the tripartite graph and let~$\cH$ denote the triangle graph for~$\cG$ associated  with~$F$,~$G$, and~$\Gamma$.
  For~$F\subseteq V\cup[n-1]$, we say that~$F$ is \emph{good} if for all~$c\in F\cap [n-1]$ and~$v\in F\cap V$ with~$v\in\dom(f_c)$, we have~$f_c(v)\notin F$ while for all distinct pairs~$(c,v),(d,w)\in (F\cap [n-1])\times(F\cap V)$ with~$v\in\dom(f_c)$ and~$w\in\dom(f_d)$, we have~$f_c(v)\neq f_d(w)$, and we set
  \begin{equation*}
    \cF:=\cset{F\subseteq V\cup [n-1]}{\abs{F}\leq 8\text{ and~$F$ is not good}}.
  \end{equation*}
  Then, by \cref{lemma: tree degree bounds,lemma: colors avoiding,lemma: two avoiding} and a union bound, with probability at least~$1-\exp(-\log^{5/4}n)$, the set~$\cF$ is~$n^{-3/4}$-thin in~$V\cup[n-1]$.
  Therefore, by \cref{lemma: triangle pseudorandomness,lemma: pseudorandom exceptions} and a union bound, with probability at least~$1-\exp(-\log^{12/11} n)$, the pair~$(\cG,\cH)$ is~$(1-\eul^{-2},\eul^{-2},\eps,\eul^{-16}(1-\eul^{-2})^{8}/2)$-pseudorandom.
\end{proof}

\begin{proof}[Proof of Theorem~\ref{theorem: random trees}]
  By \cref{lemma: random trees are pseudorandom}, this is an immediate consequence of \cref{theorem: pseudorandom transversal trees}.
\end{proof}

\section{Triangle decompositions}\label{section: triangle decompositions}

In this section, it is our goal to prove \cref{theorem: pseudorandom triangle decomposition}.
We therefore need to show that, assuming the given pseudorandomness, there exists a triangle decomposition of the tripartite host graph~$\cG$ that only uses triangles that are admissible in the sense that their edge sets are edges of the triangle graph~$\cH$.
For our proof, we use the framework of \emph{iterative absorption} which was first introduced in~\cite{kuehn_osthus:2013,knox_kuehn_osthus:2015} and has since found numerous applications, see for example~\cite{glock_kuehn_lo_osthus:2023,barber_glock_kuehn_lo_montgomery_osthus:2020,barber_kuehn_lo_osthus:2016,barber_kuehn_lo_osthus_taylor:2017,bowtell_keevash:2021,glock_kuehn_lo_montgomery_osthus:2019,joos_kim_kuehn_osthus:2019,piga_sanhueza-matamala:2023,kwan_sah_sawhney_simkin:2023,kwan_sah_sawhney_simkin:2024}.
We more specifically borrow some ideas in particular from~\cite{kwan_sah_sawhney_simkin:2023,kwan_sah_sawhney_simkin:2024}.
Notably however, our pseudorandomness is weaker than the structural guarantees one can rely on when following such an iterative absorption approach starting from a complete (tripartite) graph as in~\cite{kwan_sah_sawhney_simkin:2023,kwan_sah_sawhney_simkin:2024} and we need to overcome several obstacles related to this.
Relying only on this weaker pseudorandomness setup is crucial to allow an application in our auxiliary setting obtained from translating the problem of finding suitable trees into a decomposition question and hence for our proof of \cref{theorem: random trees}.

The overall structure of the argument is as follows.
First, we find a with respect to inclusion descending chain of vertex sets~$V_\cG=U_0\supsetneq U_1\supsetneq\ldots\supsetneq U_\ell$ that inherit the pseudorandom properties through a random construction.
The role of this structure, which in the setting of iterative absorption is referred to as the \emph{vortex}, is to guide our iterative construction of a decomposition where, after possibly setting aside a small set~$A$ of edges, for~$i\in[\ell]$, we iteratively augment a collection of admissible edge-disjoint triangles that covers all edges outside of~$E_{\cG[U_{i-1}]}\cup A$ to one that covers all edges outside of~$E_{\cG[U_i]}\cup A$.
These repeated augmentations constitute the \emph{cover down} step of the approach.
The crucial advantage of the guidance during the cover down construction of such a specific approximate triangle decomposition is that before carrying out the construction, we know that all edges outside~$A$ that in the end remain uncovered are edges of the graph~$\cG[U_\ell]$.

This is leveraged as follows.
Before entering the iterative construction, we set aside a special subgraph~$\cA\subseteq\cG$, usually referred to as the \emph{absorber}, such that for all triangle-divisible subgraphs~$\cR\subseteq\cG[U_\ell]$, the graph~$\cA\cup\cR$ admits a decomposition into admissible triangles.
In the end, this ultimately allows us to amend our collection of edge-disjoint admissible triangles to obtain a full decomposition as desired.
The flexibility to deal with any graph~$\cR\subseteq\cG[U_\ell]$ here however comes at a cost.
The absorber will be required to be significantly larger than~$U_\ell$ and a suitable combination of an efficient absorber that does not grow too large in terms of~$\abs{U_\ell}$ and an efficient cover down procedure that can achieve sufficiently small~$\abs{U_\ell}$ is crucial.

After discussing the construction of a suitable vortex in \cref{section: vortex}, we provide the details of our absorber construction in \cref{section: absorber} and subsequently present the cover down construction in \cref{section: cover down}.
Ultimately, in \cref{section: proof pseudorandom triangle decomposition}, we assemble the three parts and then rely on the absorber to cover the final uncovered edges.

\subsection{Vortex}\label{section: vortex}
Here, we show the existence of a suitable vortex for guiding our cover down construction.
For~$\rho\in (0,1)$ and~$\ell\geq 0$, a~\emph{$(\rho,\ell)$-vortex} in an equitable tripartite graph~$\cG$ with tripartition~$V_1,V_2,V_3$ is a sequence~$V_\cG=U_0\supseteq \ldots\supseteq U_\ell$ with~$\abs{U_k\cap V_1}=\abs{U_k\cap V_2}=\abs{U_k\cap V_3}=n_k$ for all~$k\in[\ell]$ where~$n_0:=\floor{\abs{V_\cG}/3}$ and where for~$k\in[\ell]$, we inductively set~$n_k:=\floor{n_{k-1}^{1-\rho}}$.

\begin{lemma}\label{lemma: vortex size}
  For all~$\lambda,\rho\in (0,1)$, there exists~$n_0$ such that for all~$n\geq n_0$ and~$\ell\geq 0$ with~$(1-\rho)^\ell\geq\lambda$ the following holds. 
  Let~$m_0:=n$ and for all~$k\in[\ell]$, inductively set~$m_k:=\floor{m_{k-1}^{1-\rho}}$.
  Then, for all~$k\in[\ell]$, we have~$m_k= n^{(1-\rho)^k}\pm 2$.
\end{lemma}
\begin{proof}
  Assuming that~$n$ is sufficiently large in terms of~$\lambda,\rho$, we use induction on~$k$ to show that~$m_k=n^{(1-\rho)^k}\pm 2$ holds for all~$k\in[0;\ell]$.
  If~$k=0$, this is immediate, so let~$k'\geq 1$ such that the statement holds whenever~$k<k'$ and suppose that~$k=k'$.
  Then we obtain
  \begin{equation*}
    \begin{aligned}
      m_k
      &\geq m_{k-1}^{1-\rho}-1
      \geq n^{(1-\rho)^{k}}\paren[\bigg]{1-\frac{2}{n^{(1-\rho)^{k-1}}}}^{1-\rho}-1
      \geq n^{(1-\rho)^{k}}\paren[\bigg]{1-\frac{3-3\rho}{n^{(1-\rho)^{k-1}}}}-1\\
      &= n^{(1-\rho)^{k}}-\frac{3-3\rho}{n^{\rho(1-\rho)^{k-1}}}-1
      \geq n^{(1-\rho)^{k}}-2
    \end{aligned}
  \end{equation*}
  and
  \begin{equation*}
    \begin{aligned}
      m_k
      &\leq m_{k-1}^{1-\rho}
      \leq n^{(1-\rho)^{k}}\paren[\bigg]{1+\frac{2}{n^{(1-\rho)^{k-1}}}}^{1-\rho}
      \leq n^{(1-\rho)^{k}}\paren[\bigg]{1+\frac{2-2\rho}{n^{(1-\rho)^{k-1}}}}
      = n^{(1-\rho)^{k}}+\frac{2-2\rho}{n^{\rho(1-\rho)^{k-1}}}\\
      &\leq n^{(1-\rho)^{k}}+2
    \end{aligned}
  \end{equation*}
  as desired.
\end{proof}

For our construction, it is crucial that the host graph and the associated triangle graph have a pseudorandom edge distribution relative to the vortex.
Specifically, for an equitable tripartite graph~$\cG$ with tripartition~$V_1,V_2,V_3$, a triangle graph~$\cH$ for~$\cG$, a~$(\rho,\ell)$-vortex~$U_0,\ldots,U_\ell$ where~$\rho\in(0,1)$ and~$\ell\geq 0$, and~$p,q,\eps,\delta\in[0,1]$, we say that~$(\cG,\cH)$ is~\emph{$(p,q,\eps,\delta)$-typical} for~$U_0,\ldots,U_\ell$ if for all~$k\in[\ell]$,~$j\in[3]$ and~$n:=\floor{\abs{V_\cG}/3}$, the following hold.
\newCustomList{Tlist}{label=\textup{(T\arabic*)}}
\begin{Tlist}
  \item\label{item: typicality edges} For all~$W\subseteq U_{k-1}\setminus V_j$ with~$\abs{W}\in[2]$ and~$k'\in\set{k-1,k}$, we have
  \begin{equation*}
    \abs{N_\cG(W)\cap U_{k'}\cap V_j}=(1\pm\eps)p^{\abs{W}}n^{(1-\rho)^{k'}}.
  \end{equation*}
  \item\label{item: typicality regular} For all~$e\in E_{\cG[U_{k-1}]-V_j}$ and~$k'\in\set{k-1,k}$, we have
  \begin{equation*}
    \abs{N_{\cH^*}(e)\cap U_{k'}\cap V_j}=(1\pm\eps)p^{2}qn^{(1-\rho)^{k'}}.
  \end{equation*}
  \item\label{item: typicality extendable} There exists a collection~$\cF_{k-1,j}$ of subsets of~$V_{\cG[U_{k-1}]-V_j}$ with~$\abs{F}\geq 3$ for all~$F\in\cF_{k-1,j}$ that is~$n^{-3(1-\rho)^{k-1}/4}$-thin in~$V_{\cG[U_{k-1}]-V_j}$ such that for all nonempty~$E\subseteq E_{\cG[U_{k-1}-V_j]}$ with~$\abs{E},\abs{V_E}\leq 6$ and~$V_E\notin\cF_{k-1,j}$ and~$k'\in\set{k-1,k}$, we have~$\abs{N_{\cH^*}(E)\cap U_{k'}}\geq \delta n^{(1-\rho)^{k'}}$.
  \item\label{item: strong typicality of triangles} For all~$uv\in E_{\cG[U_{k-1}]}$, we have
  \begin{equation*}
    \abs{\cset{ w\in U_{k}\setminus \set{u,v} }{ \abs{N_{\cH^*}(uv,uw)\cap U_{k}}>(1+\eps)p^{3}q^{2}n^{(1-\rho)^{k}} }}\leq \eps n^{(1-\rho)^{k}}.
  \end{equation*}
  \item\label{item: typicality almost same degrees} For all~$v\in U_{k}\cap V_j$ and distinct~$j_1,j_2\in [3]\setminus\set{j}$, we have
  \begin{equation*}
    \abs{\abs{N_\cG(v)\cap U_{k}\cap V_{j_1}}-\abs{N_\cG(v)\cap U_{k}\cap V_{j_2}}}\leq n^{3(1-\rho)^{k}/5+\eps}.
  \end{equation*}
\end{Tlist}

With this terminology, we are now ready to formulate the following statement which guarantees the existence of a suitable vortex in pseudorandom settings.

\begin{lemma}\label{lemma: vortex existence}
  For all~$p,q,\delta\in(0,1]$,~$\eps\in(0,1/3)$,~$\lambda\in (0,10^{-5}]$,~$\rho\in(0,1)$ and~$\ell\geq 0$ with~$(1-\rho)^\ell\geq \lambda$, there exists~$n_0$ such that for all~$n\geq n_0$, the following holds.
  Let~$\cG$ denote a triangle-divisible equitable tripartite graph with~$\floor{\abs{V_\cG}/3}=n$
  and let~$\cH$ denote a triangle graph for~$\cG$ such that~$(\cG,\cH)$ is~$(p,q,\eps,\delta)$-pseudorandom.
  Then, there exists a~$(\rho,\ell)$-vortex~$U_0,\ldots,U_\ell$ in~$\cG$ such that~$(\cG,\cH)$ is~$(p,q,3\eps,\delta/2)$-typical for~$U_0,\ldots,U_\ell$. %
\end{lemma}

\begin{proof}
  Let~$V_1,V_2,V_3$ denote the tripartition of~$\cG$.
  Similarly as in the definition of a vortex, set~$m_0:=\floor{\abs{V_\cG}/3}$ and for~$k\in[\ell]$, inductively choose~$m_k:=\floor{m_{k-1}^{(1-\rho)}}$.
  For all~$j\in[3]$ and~$u\in V_j$, assign a random integer~$k_u\in[0;\ell]$ independently such that for all~$k\in[\ell]$, we have~$\pr{k_u\geq k}=m_k/\abs{V_j}$.
  For all~$k\in[0;\ell]$, let~$U_k:=\cset{u\in V_\cG}{k_u\geq k}$.
  We show that with probability at least~$n^{-3\ell}$, for all~$k\in[\ell]$ and~$j\in[3]$, we have~$\abs{U_k\cap V_j}=m_k$ and that with probability at least~$1-\exp(-n^{\lambda/25})$, for all~$k\in[\ell]$ and~$j\in[3]$, we have~\cref{item: typicality edges,item: typicality regular,item: typicality extendable,item: strong typicality of triangles,item: typicality almost same degrees} with~$3\eps,\delta/2$ playing the roles of~$\eps,\delta$.
  Then, a union bound completes the proof.
  We remark that instead of relying on correct sizes being attained in this construction as above, a suitable reassignment of vertices to calibrate the sizes of the constructed sets yields a construction of a vortex that succeeds with high probability.
  For convenience however, we argue as outlined above.

  Let us turn to the details.
  We may assume~$\ell\geq 1$.
  For a binomial random variable~$X$ with parameters~$n'\geq n^\lambda$ and~$p'>0$ such that~$\ex{X}$ is an integer with~$\ex{X}\geq 3$, Stirling's approximation yields~~$\pr{X=\ex{X}}\geq (\ex{X})^{-1/2}/3$ and hence, for all~$j\in[3]$, using \cref{lemma: vortex size}, we obtain
  \begin{equation*}
    \begin{aligned}
      \pr{\abs{U_k\cap V_j}=m_k\stforall k\in[\ell]}\hspace{-2.5cm}\\
      &=\pr{\abs{U_1\cap V_j}=m_1}\cdot\prod_{k\in[2;\ell]}\cpr[\Big]{\abs{U_k\cap V_j}=m_k}{\bigcap_{k'\in[k-1]}\set{\abs{U_{k'}\cap V_j}=m_{k'}}}\\
      &\geq \prod_{k\in[\ell]}\frac{1}{m_k}
      \geq n^{-\ell}.
    \end{aligned}
  \end{equation*}
  Consequently, with probability at least~$n^{-3\ell}$, for all~$j\in[3]$ and~$k\in[\ell]$, we have~$\abs{U_k\cap V_j}=m_k$ as desired.

  Next, in preparation for our argument concerning~\cref{item: typicality edges,item: typicality regular,item: typicality extendable,item: strong typicality of triangles,item: typicality almost same degrees}, we consider the following statement.

  \begin{claim}\label{claim: vortex auxiliary}
    Let~$j\in[3]$,~$k\in[\ell]$, and~$X\subseteq V_j$ with~$\abs{X}\geq n^{1-2\lambda/3}$.
    Then,
    \begin{equation*}
      \pr{\abs{X\cap U_k}\neq n^{(1-\rho)^k-1}\abs{X}\pm (n^{(1-\rho)^k-1}\abs{X})^{7/12}}\leq \exp(-n^{\lambda/21}).
    \end{equation*}
  \end{claim}

  \begin{proof}
    By \cref{lemma: vortex size}, we have~$\ex{\abs{X\cap U_k}}=m_k\abs{X}/\abs{V_j}=n^{(1-\rho)^{k}-1}\abs{X}\pm 3$, so from \cref{lemma: chernoff}, we obtain
    \begin{equation*}
        \pr{\abs{X\cap U_k}
        \neq n^{(1-\rho)^{k}-1}\abs{X}\pm (n^{(1-\rho)^{k}-1}\abs{X})^{7/12}}
        \leq \exp\paren{-(n^{(1-\rho)^{k}-1}\abs{X})^{1/7}}
        \leq\exp(-n^{\lambda/21})
    \end{equation*}
    as desired.
  \end{proof}

  For all~$k\in[\ell]$,~$j\in[3]$, and~$W\subseteq V_\cG\setminus V_j$ with~$\abs{W}\in[2]$, using \cref{claim: vortex auxiliary,item: pseudorandom vertices}, we deduce that with probability at least~$1-\exp(-n^{\lambda/21})$, we have
  \begin{equation*}
    \abs{N_\cG(W)\cap U_{k}\cap V_j}
    =n^{(1-\rho)^{k}-1}\abs{N_\cG(W)\cap V_j}\pm (n^{(1-\rho)^{k}-1}\abs{N_\cG(W)\cap V_j})^{7/12}.
  \end{equation*}
  Relying on~\cref{item: pseudorandom vertices}, the triangle-divisibility of~$\cG$, and a union bound, this shows that with probability at least~$1-\exp(-n^{\lambda/22})$, for all~$k\in[\ell]$ and~$j\in[3]$, we have~\cref{item: typicality edges} and~\cref{item: typicality almost same degrees}.
  
  Similarly, for all~$k\in[\ell]$,~$j\in[3]$,~$\cF_j$ as in~\cref{item: pseudorandom extendable} and nonempty~$E\subseteq E_{\cG-V_j}$ with~$\abs{E},\abs{V_E}\leq 6$ and~$V_E\notin \cF_j$, using \cref{claim: vortex auxiliary,item: pseudorandom extendable}, we deduce that with probability at least~$1-\exp(-n^{\lambda/21})$, we have
  \begin{equation}\label{equation: common triangle neighborhood}
    \begin{aligned}
      \abs{N_{\cH^*}(E)\cap U_{k}\cap V_j}
      &=n^{(1-\rho)^{k}-1}\abs{N_{\cH^*}(E)\cap V_j}\pm (n^{(1-\rho)^{k}-1}\abs{N_{\cH^*}(E)\cap V_j})^{7/12}\\
      &=(1\pm\eps^2)n^{(1-\rho)^{k}-1}\abs{N_{\cH^*}(E)\cap V_j}.
    \end{aligned}
  \end{equation}
  Relying on~\cref{item: pseudorandom regular} and a union bound, this shows that with probability at least~$1-\exp(-n^{\lambda/22})$, for all~$k\in[\ell]$ and~$j\in[3]$, we have~\cref{item: typicality regular}.
  Furthermore, relying on~\cref{item: pseudorandom extendable} and another union bound, it shows that to establish~\cref{item: typicality extendable}, it suffices to prove that for~$\cF_{k,j}:=\cset{F\in\cF_j}{\abs{F}\leq 6\stand F\subseteq U_{k}}$, with probability at least~$1-\exp(-n^{\lambda/23})$, for all~$W\subseteq V_{\cG-V_j}$ with~$W\notin \cF_{j}$,~$\cF_{k,j}^W:=\cset{F\in\cF_j}{\abs{F}\leq 6\stand F\subseteq U_{k}\cup W}$, and all~$s\in[6]$, we have
  \begin{equation*}
    \abs{\cset{X\in \cF_{k,j}^W}{W\subseteq X\stand \abs{X}=\abs{W}+s}}\leq n^{-3(1-\rho)^{k}/4}\abs{V_{\cG[U_k]-V_j}}^s.
  \end{equation*}
  Assuming that in the~$s=1$ special case~$n^{(1-\rho)^k-3(1-\rho)^{k}/4}/6$ is a valid replacement for the upper bound in the above inequality with probability at least~$1-\exp(-n^{\lambda/5})$ and using that by \cref{claim: vortex auxiliary}, with probability at least~$1-\exp(-n^{\lambda/22})$ we have~$\abs{V_{\cG[U_k]-V_j}}\geq n^{(1-\rho)^k}$, we obtain that with probability at least~$1-\exp(-n^{\lambda/23})$, we have
  \begin{equation*}
    \begin{aligned}
      \abs{\cset{X\in \cF_{k,j}^W}{W\subseteq X\stand \abs{X}=\abs{W}+s}}\hspace{-6cm}\\
      &\leq\sum_{\substack{W'\subseteq V_{\cG[U_k]-V_j}\cup W\colon\\W'\notin \cF_{k,j}^W\stand W\subseteq W'}}\;\sum_{\substack{X'\in\cF_{k,j}^W\colon\\ W'\subseteq X'\\\stand \abs{X'}=\abs{W'}+1}}\abs{\cset{X\subseteq V_{\cG[U_k]-V_j}\cup W}{X'\subseteq X\stand \abs{X}=\abs{W}+s}}\\
      &\leq \sum_{t\in[s]}\abs{V_{\cG[U_k]-V_j}}^{t-1}\cdot \frac{n^{(1-\rho)^k-3(1-\rho)^k/4}}{6}\cdot \abs{V_{\cG[U_k]-V_j}}^{s-t}
      \leq n^{-3(1-\rho)^{k}/4}\abs{V_{\cG[U_k]-V_j}}^s,
    \end{aligned}
  \end{equation*}
  so it suffices to focus on the~$s=1$ case.
  To this end, note that by \cref{lemma: vortex size}, we have
  \begin{equation*}
    \ex{\abs{\cset{X\in \cF_{k,j}^W}{W\subseteq X\stand \abs{X}=\abs{W}+1}}}
    \leq 3n^{(1-\rho)^k-3/4}.
  \end{equation*}
  Thus, \cref{lemma: chernoff} entails
  \begin{equation*}
    \pr[\bigg]{\abs{\cset{X\in \cF_{k,j}^W}{W\subseteq X\stand \abs{X}=\abs{W}+1}}>\frac{n^{(1-\rho)^k-3(1-\rho)^{k}/4}}{6}}
    \leq \exp(-n^{\lambda/5}).
  \end{equation*}

  By a further union bound, it now suffices to show that for all~$k\in[\ell]$, with probability at least~$1-\exp(-n^{\lambda/24})$, we have~\cref{item: strong typicality of triangles}.
  To this end, it suffices to show that for all~$k\in[\ell]$ and~$uv\in E_{\cG}$, with probability at least~$1-\exp(-n^{\lambda/23})$, we have
  \begin{equation*}
    \abs{\cset{w\in U_{k}\setminus\set{u,v}}{\abs{N_{\cH^*}(uv,uw)\cap U_k}>(1+2\eps)p^3q^2 n^{(1-\rho)^k}}}\leq 3\eps n^{(1-\rho)^k}.
  \end{equation*}
  Observe that for all~$uv\in E_\cG$ and~$w\in V_\cG\setminus\set{u,v}$ with~$\abs{N_{\cH^*}(uv,uw)}\leq (1+\eps)p^3q^2n$, we may choose~$N_{u,v,w}\subseteq V_j$ for some~$j\in[3]$ such that~$N_{\cH^*}(uv,uw)\subseteq N_{u,v,w}$ and~$\abs{N_{u,v,w}}=\min\set{\floor{(1+\eps)p^3q^2n},\abs{V_j}}$ hold and then we may employ \cref{claim: vortex auxiliary} to see that with probability at least~$1-\exp(-n^{\lambda/21})$, we have~$\abs{N_{\cH^*}(uv,uw)\cap U_k}\leq (1+2\eps)p^3q^2n^{(1-\rho)^k}$.
  Relying on~\cref{item: pseudorandom exceptions}, for all~$u,v\in V_\cG$ with~$uv\in E_\cG$, we may choose~$W_{u,v}\subseteq V_j$ for some~$j\in[3]$ such that~$\abs{W_{u,v}}=\floor{\eps n}$ and~$\cset{w\in V_\cG\setminus\set{u,v}}{\abs{N_{\cH^*}(uv,uw)}>(1+\eps)p^3q^2 n}\subseteq W_{u,v}$ hold.
  Then, by our observation above, a union bound, and \cref{claim: vortex auxiliary}, for all~$k\in[\ell]$ and~$uv\in E_\cG$, we have
  \begin{equation*}
    \begin{aligned}
      \pr{\abs{\cset{w\in U_k\setminus\set{u,v}}{\abs{N_{\cH^*}(uv,uw)\cap U_k}>(1+2\eps)p^3q^2 n^{(1-\rho)^k}}}\geq 2\eps n^{(1-\rho)^k}}\hspace{-11.25cm}\\
      &\leq \pr{\abs{\cset{w\in U_{k}\setminus\set{u,v}}{\abs{N_{\cH^*}(uv,uw)}>(1+\eps)p^3q^2 n}}\geq 2\eps n^{(1-\rho)^k}}+\exp(-n^{\lambda/22})\\
      &\leq \pr{\abs{W_{u,v}\cap U_k}\geq 2\eps n^{(1-\rho)^k}}+\exp(-n^{\lambda/22})
      \leq \exp(-n^{\lambda/23}),
    \end{aligned}
  \end{equation*}
  which completes the proof.
\end{proof}

\subsection{Absorber}\label{section: absorber}

In this section, we construct the special subgraph that we set aside after choosing a vortex but before entering the cover down part of the construction and that we use after the cover down part to obtain a triangle decomposition by extending the approximate triangle decomposition built up to this point.
We use the efficient tripartite absorber construction from~\cite{kwan_sah_sawhney_simkin:2023}.

Recall that in our intended construction, the absorbing structure needs to be a subgraph~$\cA\subseteq \cG$ such that, using~$U$ to denote the final set in the vortex, for every triangle-divisible subgraph~$\cR\subseteq\cG[U]$, the graph~$\cA\cup\cR$ admits a triangle decomposition consisting only of admissible triangles, that is, triangles whose edge sets are edges of the given triangle graph.
Furthermore, the removal of the edges of~$\cA$ from~$\cG$ must largely preserve vortex typicality.
One of the key challenges is to ensure that~$\cA$ is sufficiently efficient in the sense that~$\cA$ is not too large when measured in terms of~$\abs{U}$. 

The key idea from~\cite{kwan_sah_sawhney_simkin:2023} that we also rely on to obtain a sufficiently efficient construction is as follows.
The first step is to find an intermediate structure~$\cA$ as above that, however instead of guaranteeing a triangle decomposition of~$\cA\cup \cR$, only guarantees that~$\cA\cup\cR$ is the edge-disjoint union of suitable cycles of length three, six, or nine and that has~$U$ as an independent set.
Formally, for this step we rely on \cref{lemma: path cover exists}, which is an adaptation of~\cite[Lemma~8.7]{kwan_sah_sawhney_simkin:2023} and thereby~\cite[Lemma~4.3]{kwan_sah_sawhney_simkin:2024}.
Then, for the second step, a graph~$\cA'$ is found such that for every edge-disjoint union~$\cS\subseteq \cA\cup\cG[U]$ of cycles as encountered in the first step, the graph~$\cA'\cup\cS$ admits a triangle decomposition as desired.
We state the relevant insight here in \cref{lemma: union absorber exists}, which is an adaptation of~\cite[Lemma~8.9]{kwan_sah_sawhney_simkin:2023} and thereby~\cite[Lemma~4.5]{kwan_sah_sawhney_simkin:2024}.
The graph~$\cA'$ is obtained by simply constructing an individual absorber~$\cA_\cC$ for every cycle~$\cC\subseteq \cA\cup\cG[U]$ of length three, six, or nine and then considering the union of these absorbers.
The crucial property of each~$\cA_\cC$ here is that~$V_\cC$ is an independent set and that both~$\cA_\cC$ and~$\cA_\cC\cup\cC$ admit decompositions into admissible triangles, see \cref{lemma: cycle absorbers exist}.
Such individual absorbers for cycles can simply be explicitly constructed.

We phrase our statements in this section that we eventually combine to construct a suitable absorbing structure as follows.
We formulate existence statements about graphs that have the vertex set of a given graph as an independent set and that have the property that for all relevant subgraphs~$\cR$ of that given graph, the union with~$\cR$ admits a decomposition as desired.
The absorbing structure in~$\cG$ is then constructed by suitably embedding such graphs into~$\cG$.

We formally introduce the following definitions.
A \emph{vertex sequence} of a cycle~$\cC$ is an \emph{ordering}~$v_1,\ldots,v_\ell$ of~$V_\cC$, that is, an enumeration of~$V_\cC$ without repetitions, such that~$E_\cC=\cset{ v_kv_{k+1} }{k\in[\ell]}$, where the indices~$k+1$ are modulo~$\ell$.
We say that~$\cC$ \emph{alternates} between sets~$U_1,U_2,U_3$ if for one of its vertex sequences~$v_1,\ldots,v_\ell$, we have~$\cset{ v_{3k+j} }{ k\in[\ell] }\subseteq U_j$ for all~$j\in[3]$, where the indices~$3k+j$ are modulo~$\ell$.

\begin{lemma}\label{lemma: path cover exists}
  Let~$\cG$ denote a tripartite graph with tripartition~$U_1,U_2,U_3$.
  Then, there exists a tripartite graph~$\cA$ with tripartition~$V_1,V_2,V_3$ such that the following hold.
  \begin{renumerate}
    \item\label{item: path cover partition subset} $U_j\subseteq V_j$ for all~$j\in[3]$.
    \item\label{item: path cover independent set} $V_\cG$ is an independent set in~$\cA$.
    \item\label{item: path cover size} $\abs{V_\cA\setminus V_\cG}\leq 4\abs{V_\cG}^{4}$.
    \item\label{item: path cover degree} For all~$v\in V_\cA\setminus V_\cG$, we have~$d_\cA(v)\leq 2$.
    \item\label{item: path cover decomposition} For every triangle-divisible tripartite subgraph~$\cH\subseteq\cG$ with tripartition~$U_1\cap V_\cH,U_2\cap V_\cH, U_3\cap V_\cH$, the graph~$\cH\cup \cA$ is the edge-disjoint union of~$\cA\setminus E_\cA$ and cycles~$\cC_1,\ldots,\cC_\ell$ such that for all~$k\in[\ell]$, the cycle~$\cC_k$ alternates between~$V_1,V_2,V_3$ and has length three, six, or nine.
  \end{renumerate}
\end{lemma}

\begin{proof}
  We follow the argument provided in~\cite[Section~8.2]{kwan_sah_sawhney_simkin:2023}.
  Observe that already by triangle divisibility alone, a graph~$\cH$ as in~\cref{item: path cover decomposition} admits a decomposition into alternating cycles.
  The idea is now to construct~$\cA$ such that for all pairs of vertices in~$U_1$, sufficiently many short paths connecting the two vertices are available such that whenever we encounter an alternating cycle of length at least twelve, we can, by incorporating two such short paths, split it into two shorter cycles.

  In detail, we argue as follows.
  For all distinct~$u,v\in U_1$, we choose a set~$\ccC_{u,v}$ of~$\abs{V_\cG}^2$ cycles such that for all distinct~$u,v\in U_1$ and~$\cC\in\ccC_{u,v}$, there exist~$x,y,x',y'\in V_\cC\setminus V_\cG$ such that~$u,x,y,v,x',y'$ is a vertex sequence of~$\cC$ and such that for all~$u,v,u',v'\in U_{1}$ with~$u\neq v$ and~$u'\neq v'$ and distinct cycles~$\cC\in\ccC_{u,v}$ and~$\cC'\in\ccC_{u',v'}$, we have~$V_\cC\cap V_{\cC'}=\set{u,v}\cap\set{u',v'}$.
  Let
  \begin{equation*}
    \cA:=(\cG\setminus E_\cG)\cup\bigcup_{u,v\in U_1\colon u\neq v}\;\bigcup_{\cC\in\ccC_{u,v}}\cC
  \end{equation*}
  and for~$j\in[3]$, choose~$V_j$ with~$U_j\subseteq V_j\subseteq V_{\cA}$ such that for all distinct~$u,v\in U_{1}$ and~$\cC\in\ccC_{u,v}$, the cycle~$\cC$ alternates between~$V_1,V_2,V_3$.
  Then,~$\cA$ is tripartite with tripartition~$V_1,V_2,V_3$ and~\cref{item: path cover partition subset,item: path cover independent set,item: path cover size,item: path cover degree} are satisfied, so it remains to verify~\cref{item: path cover decomposition}.
  To this end, consider a triangle-divisible tripartite subgraph~$\cH\subseteq\cG$ with tripartition~$U_1\cap V_\cH,U_2\cap V_\cH,U_3\cap V_\cH$.

  Since~$\cH$ is triangle-divisible,~$\cH$ is the edge-disjoint union of~$\cH\setminus E_\cH$ and cycles~$\cC_1,\ldots,\cC_\ell$ alternating between~$V_1,V_2,V_3$.
  For all~$k\in[\ell]$, fix a vertex sequence~$v^k_1,\ldots,v^k_{3m_k}$ of~$\cC_k$ with~$v^k_1\in U_1$ and~$v^k_2\in U_2$ and for~$i\in[m_k-1]$, choose~$\cC^k_i\in\ccC_{v_1^k,v_{3i+1}^k}$ such that for all~$k,k'\in[\ell]$,~$i\in[m_k-1]$, and~$i'\in[m_{k'}-1]$ with~$(k,i)\neq (k',i')$, we have~$\cC^k_i\neq\cC^{k'}_{i'}$.
  Note that this is possible since for all distinct~$u,v\in U_1$, we have~$\abs{\ccC_{u,v}}\geq \abs{V_\cG}^2\geq \abs{E_\cG}\geq \ell$.
  It suffices to show that for all~$k\in[\ell]$ the union~$\cC_k\cup \cC^k_1\cup\ldots \cC^k_{m_k-1}$ is the edge-disjoint union of cycles~$\cD^k_1,\ldots,\cD^k_{m_k}$ such that for all~$i\in[m_k]$, the cycle~$\cD^k_{i}$ alternates between~$V_1,V_2,V_3$ and has length three, six, or nine.
  To this end, fix~$k\in[\ell]$.

  We may assume that~$m_k\geq 2$.
  For~$i\in[m_k-1]$, let~$v_1^k,x_i,y_i,v_{3i+1}^k,x_i',y_i'$ denote a vertex sequence of~$\cC^k_i$ with~$x_i\in V_2$.
  Then, to obtain cycles~$\cD^k_1,\ldots,\cD^k_{m_k}$ as desired, we may choose~$\cD^k_1$ to be the cycle with vertex sequence~$v_1^k,v_2^k,v_3^k,v_4^k,x_1',y_1'$, for~$i\in[2;m_k-1]$, we may choose~$\cD^k_i$ to be the cycle with vertex sequence~$v_{1}^k,x_{i-1},y_{i-1},v_{3i-2}^k,v_{3i-1}^k,v_{3i}^k,v_{3i+1}^k,x_i',y_i'$ and we may choose~$\cD^k_{m_k}$ to be the cycle with vertex sequence~$v_1^k,x_{m_k-1},y_{m_k-1},v_{3m_k-2}^k,v_{3m_k-1}^k,v_{3m_k}^k$.
\end{proof}

\begin{lemma}\label{lemma: cycle absorbers exist}
  Let~$\cC$ denote a cycle of length three, six, or nine that alternates between disjoint sets~$U_1,U_2,U_3$ where~$U_1\cup U_2\cup U_3=V_\cC$.
  Then, there exists a tripartite graph~$\cA$ with tripartition~$V_1,V_2,V_3$ and a triangle graph~$\cB$ for~$\cA\cup \cC$ such that the following hold.
  \begin{renumerate}
    \item $U_j\subseteq V_j$ for all~$j\in[3]$.
    \item $V_\cC$ is an independent set in~$\cA$ and~$E_\cC$ is an independent set in~$\cB$.
    \item $\abs{V_\cA\setminus V_\cC}\leq 9$.
    \item\label{item: cycle absorbers ordering} There exists an ordering~$v_1,\ldots,v_\ell$ of~$V_\cA\setminus V_\cC$ such that for all~$k\in[\ell]$,~$V:=\set{v_1,\ldots,v_k}$,~$\cA':=\cA[V_\cC\cup V]\cup \cC$,~$\cB':=\cB[E_{\cA'}]$,~$E:=\cset{e\in E_{\cA'}}{v_k\in e}$ and~$T:=\cset{e\in E_{\cB'}}{ v_k\in V_e }$, we have~$E\subseteq \bigcup_{e\in T}e$,~$\abs{T}\leq 8$,~$\abs{ \bigcup_{e\in T}V_e\setminus\set{v_k} }\leq 8$ and~$\abs{\bigcup_{e\in T} V_e\cap V_\cC}\leq 2$.
    \item $\cB$ and~$\cB[E_\cA]$ admit perfect matchings.
  \end{renumerate}
\end{lemma}

\begin{figure}[ht]
    \includegraphics{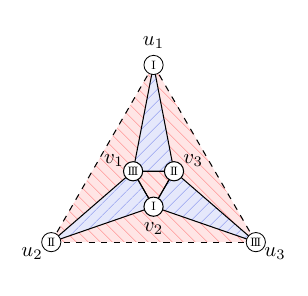}
    \hspace{-0.5cm}
    \includegraphics{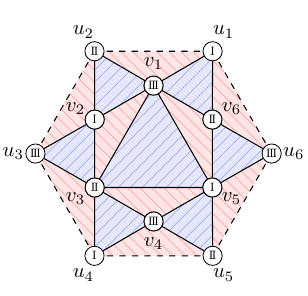}
    \hspace{0.1cm}
    \includegraphics{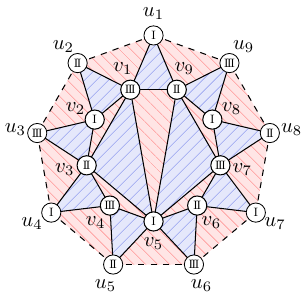}

    \caption{Graphs with triangle graphs as constructed in the proof of \cref{lemma: cycle absorbers exist}. Dashed lines represent edges of the given cycle. Hatched triangles represent edges of the triangle graph, and their color indicates membership in one of the two relevant matchings in the triangle graph. Roman numerals indicate membership in the corresponding partition class.}\label{figure: cycle absorbers}
\end{figure}

\begin{proof}
  Let~$u_1,\ldots,u_n$ denote a vertex sequence of~$\cC$ with~$u_j\in U_j$ for all~$j\in[3]$.
  Consider distinct vertices~$v_1,\ldots,v_n\notin V_\cC$ and let~$V:=V_\cC\cup\set{v_1,\ldots,v_n}$.
  For~$j\in[3]$, let~$V_j:=U_j\cup\cset{ v_{3i+j+1} }{ i\in [n] }$, where the index~$3i+j+1$ is modulo~$n$ and furthermore, let
  \begin{equation*}
    \begin{gathered}
      E:=\cset{ u_iv_{i} }{i\in[n]}
      \cup\cset{ u_{i+1}v_{i} }{i\in[n]}
      \cup\cset{ v_iv_{i+1} }{i\in [n]},\\
      \text{and}\quad T:=\cset{ u_{i+1}v_iv_{i+1} }{ i\in[n] }
      \cup \cset{ u_{i}u_{i+1}v_i }{ i\in[n] }
    \end{gathered}
  \end{equation*}
  where all indices are modulo~$n$.
  If~$n=3$, choose the graph~$\cA$ and the triangle graph~$\cB$ for~$\cA\cup\cC$ such that
  \begin{equation*}
    V_\cA=V,\quad 
    E_\cA=E\cup\set{v_1v_2,v_2v_3,v_1v_3},\quad
    E_{\cB^*}=T\cup\set{v_1v_2v_3}.
  \end{equation*}
  If~$n=6$, choose the graph~$\cA$ and the triangle graph~$\cB$ for~$\cA\cup\cC$ such that
  \begin{equation*}
    \begin{gathered}
      V_\cA=V,\quad
      E_\cA=E\cup \set{v_1v_3,v_3v_5,v_5v_1},\quad
      E_{\cB^*}=T\cup\set{v_1v_2v_3,v_3v_4v_5,v_5v_6v_1,v_1v_3v_5}.
    \end{gathered}
  \end{equation*}
  If~$n=9$, choose a graph~$\cA$ and a triangle graph~$\cB$ for~$\cA\cup\cC$ such that
  \begin{equation*}
    \begin{gathered}
      V_\cA=V,\quad
      E_\cA=E\cup\set{v_1v_3,v_3v_5,v_5v_1,v_5v_7,v_7v_9,v_9v_5},\\
      E_{\cB^*}=T\cup\set{v_1v_2v_3,v_3v_4v_5,v_5v_6v_7,v_7v_8v_9,v_1v_3v_5,v_5v_7v_9,v_1v_5v_9}.
    \end{gathered}
  \end{equation*}
  It is easy to see that in all three cases, this construction yields objects as desired, see also \cref{figure: cycle absorbers}.
\end{proof}

\begin{lemma}\label{lemma: union absorber exists}
  Let~$\cG$ denote a tripartite graph with tripartition~$U_1,U_2,U_3$.
  Then, there exists a tripartite graph~$\cA$ with tripartition~$V_1,V_2,V_3$ and a triangle graph~$\cB$ for~$\cA\cup \cG$ such that the following hold.
  \begin{renumerate}
    \item\label{item: union absorber partition subset} $U_j\subseteq V_j$ for all~$j\in[3]$.
    \item\label{item: union absorber independent set} $V_\cG$ is an independent set in~$\cA$ and~$E_\cG$ is an independent set in~$\cB$.
    \item\label{item: union absorber size} $\abs{V_\cA\setminus V_\cG}\leq 18\abs{V_\cG}^{9}$.
    \item\label{item: union absorber ordering} There exists an ordering~$v_1,\ldots,v_\ell$ of~$V_\cA\setminus V_\cG$ such that for all~$k\in[\ell]$,~$V:=\set{v_1,\ldots,v_{k}}$,~$\cA':=\cA[V_\cG\cup V]\cup\cG$,~$\cB':=\cB[E_{\cA'}]$,~$E:=\cset{e\in E_{\cA'}}{v_k\in e}$ and~$T:=\cset{e\in E_{\cB'}}{v_k\in V_e}$, we have~$E\subseteq \bigcup_{e\in T}e$,~$\abs{T}\leq 8$,~$\abs{ \bigcup_{e\in T} V_e\setminus\set{v_k} }\leq 8$ and~$\abs{\bigcup_{e\in T} V_e\cap V_\cG}\leq 2$.
    \item\label{item: union absorber decomposition} For all edge-disjoint unions~$\cH$ of cycles~$\cC_1,\ldots,\cC_r\subseteq\cG$ where for all~$s\in[r]$, the cycle~$\cC_s$ alternates between~$U_1,U_2,U_3$ and has length three, six, or nine,~$\cB[E_{\cA\cup \cH}]$ admits a perfect matching.
  \end{renumerate}
\end{lemma}

\begin{proof}
  Let~$\ccC$ denote the set of all cycles~$\cC\subseteq\cG$ that alternate between~$U_1,U_2,U_3$ and have length three, six, or nine.
  For all~$\cC\in\ccC$, choose~$\cA_\cC$ with tripartition~$V^\cC_1,V^\cC_2,V^\cC_3$ and a triangle graph~$\cB_\cC$ for~$\cA_\cC\cup\cC$ as in \cref{lemma: cycle absorbers exist} with~$U_1\cap V_\cC,U_2\cap V_\cC,U_3\cap V_\cC$ playing the role of~$U_1,U_2,U_3$ such that~$V_{\cA_\cC}\cap V_\cG=V_{\cC}$ and such that for all distinct cycles~$\cC,\cC'\in\ccC$, we have~$V_{\cA_\cC}\cap V_{\cA_{\cC'}}=V_\cC\cap V_{\cC'}$.
  Let~$v_1^\cC,\ldots,v^\cC_{\ell_\cC}$ denote a corresponding ordering as in \cref{lemma: cycle absorbers exist}~\cref{item: cycle absorbers ordering}.
  Let~$\cA:=(\cG\setminus E_\cG)\cup\bigcup_{\cC\in\ccC}\cA_\cC$, for~$j\in[3]$, let~$V_j:=U_j\cup \bigcup_{\cC\in\ccC} V^\cC_j$ and let~$\cB$ denote the hypergraph with vertex set~$E_{\cA\cup\cG}$ and edge set~$\bigcup_{\cC\in\ccC}E_{\cB_\cC}$.

  Then, the tripartite graph~$\cA$ with tripartition~$V_1,V_2,V_3$ satisfies~\cref{item: union absorber partition subset,item: union absorber independent set,item: union absorber size} and to see that it also satisfies~\cref{item: union absorber ordering}, it suffices to consider an ordering~$v_1,\ldots,v_\ell$ of~$V_\cA\setminus V_\cG$ that for all~$\cC\in\ccC$ has~$v_1^\cC,\ldots,v^\cC_{\ell_\cC}$ as a subsequence, so it remains to verify~\cref{item: union absorber decomposition}.

  To this end, let~$\cH$ denote an edge-disjoint union of cycles~$\cC_1,\ldots,\cC_r\in\ccC$.
  For all~$\cC\in\ccC\setminus\set{\cC_1,\ldots,\cC_r}$, let~$M_\cC$ denote a perfect matching in~$\cB_\cC[E_{\cA_\cC}]$ and for all~$\cC\in\set{\cC_1,\ldots,\cC_r}$, let~$M_\cC$ denote a perfect matching in~$\cB_\cC$.
  Then,~$\bigcup_{\cC\in\ccC} M_\cC$ is a perfect matching as desired.
\end{proof}

\subsection{Cover down}\label{section: cover down}

Recall that, after choosing a suitable vortex~$U_0\supseteq \ldots \supseteq U_\ell$ and setting aside some edges, using~$\cG$ to denote the resulting graph, for~$i\in[\ell]$, we wish to iteratively augment a collection of admissible edge-disjoint triangles that covers all edges outside~$E_{\cG[U_{i-1}]}$ to one that covers all edges outside of~$E_{\cG[U_i]}$.
Formally, in this section, it is our goal to prove the following statement.

\begin{lemma}\label{lemma: cover down}
  For all~$\delta,p,q\in(0,1]$, there exists~$\eps_0\in(0,1)$ such that for all~$\eps\in(0,\eps_0)$ and~$\lambda,\rho\in (0,10^{-5})$ with~$\lambda\leq\rho$, there exists~$n_0\geq 1$ such that for all~$n\geq n_0$, the following holds.
  Suppose that~$\cG$ is a triangle-divisible equitable tripartite graph with~$\floor{\abs{V_\cG}/3}=n$, that~$U_0,\ldots,U_\ell$, where~$\ell\geq 1$, is a~$(\rho,\ell)$-vortex with~$(1-\rho)^\ell\geq\lambda$ and that~$\cH$ is a triangle graph for~$\cG$ such that~$(\cG,\cH)$ is~$(p,q,\eps,\delta)$-typical for~$U_0,\ldots,U_\ell$.
  Then, there exists a matching~$M\subseteq E_\cH$ such that~$E_{\cG\setminus\cG[U_1]}\subseteq V_M$ and such that for~$\cG':=\cG[U_1]\setminus V_M$ and~$\cH':=\cH[E_{\cG'}]$, the pair~$(\cG',\cH')$ is~$(p,q,3\eps,\delta/3)$-typical for~$U_1,\ldots,U_\ell$.
\end{lemma}

To prove \cref{lemma: cover down}, we follow the typical framework of iterative absorption and our approach is in particular similar to the outline given in~\cite[Section~8]{kwan_sah_sawhney_simkin:2023} and thereby to the proof in~\cite{kwan_sah_sawhney_simkin:2024}, albeit with key differences mostly related to the fact that our pseudorandomness guarantees are notably weaker than those one can rely on when starting at a complete tripartite graph.
For example, we rely on a construction with regularizing properties for the choice of a suitable edge reserve as outlined below.
Further, the weaker pseudorandomness needs to be accounted for also during the further steps of the construction making it necessary to also use a weaker notion of pseudorandomness when considering auxiliary statements concerning perfect matchings in pseudorandom bipartite graphs, see \cref{section: bipartite matchings}.

In more detail, to prove \cref{lemma: cover down}, assuming the setup of \cref{lemma: cover down}, we construct a matching~$M$ as desired in three steps, where we provide the details in \cref{section: cover down step}.
First, we set aside a well-distributed reserve set~$R\subseteq \cset{uv\in E_\cG}{u\in U_0, v\in U_1\setminus U_2}$, where~$U_2:=\emptyset$ if~$\ell\leq 1$, that we subsequently rely on during the second and third step.
It is convenient to construct the reserve set by including edges independently at random.
We essentially choose the same inclusion probability for every admissible edge, however, to achieve improved regularity guarantees for the remainder after the removal of the reserve set, we slightly adjust these inclusion probabilities using \cref{lemma: fractional matching} below.

A \emph{bipartite graph} is a graph~$\cG$ together with a partition~$V_1,V_2$ of~$V_\cG$ into independent sets. 
We call this partition the \emph{bipartition} of~$\cG$.
Similarly as for tripartite graphs, we extend notions and notations introduced for graphs to bipartite graphs in the natural way.

\begin{lemma}\label{lemma: fractional matching}
  Suppose that~$\cG$ is a bipartite graph with bipartition~$V_1,V_2$.
  For~$j\in[2]$, consider~$\delta_j,\Delta_j,d_j,c_j,n_j>0$ such that~$\abs{V_j}=n_j$, such that for all~~$v\in V_j$, we have~$d_\cG(v)=d_j\pm \delta_j\leq\Delta_j$ and such that for all distinct~$v,w\in V_j$, we have~$d_\cG(vw)\geq c_j$.
  Then there exists a family~$(\alpha_e)_{e\in E_\cG}$ such that for all~$e\in E_\cG$, we have~$\alpha_e=1\pm\paren[\big]{\frac{2\delta_1\Delta_2}{c_1n_1}+\frac{2\delta_2\Delta_1}{c_2n_2}}$ while for all~$j\in[2]$ and~$v\in V_j$, we have~$\sum_{e\in E_\cG\colon v\in e} \alpha_e=\abs{E_\cG}/\abs{V_j}$.
\end{lemma}

\begin{proof}
  For~$j\in[2]$, let~$d_j':=\abs{E_\cG}/\abs{V_j}$.
  We employ a weight shifting approach where for all~$e\in E_\cG$, we assume an initial weight of~$1$ at~$e$ and where for all~$j\in[2]$ and~$v,w\in V_j$, we intend to shift weight~$(d_j'-d_\cG(w))/\abs{V_j}$ from~$v$ to~$w$. Note that for all~$j\in[2]$, this realizes the desired target weight~$d_j'$ at all vertices~$v\in V_j$ since the total weight shifted to~$v$ is~$d_j'-d_\cG(v)$ while the total weight shifted away from~$v$ is zero due to~$\sum_{w\in V_j} (d_j'-d_\cG(w))=0$.
  Given a path of length two from~$v$ to~$w$, a shift of weight~$\gamma$ from~$v$ to~$w$ that does not affect the weight on any other vertices may be realized by decreasing the weight on the first edge and increasing the weight on the second by~$\gamma$.
  To minimize the necessary changes of weights on edges, we use all such paths from~$v$ to~$w$ equally for our intended weight shift.
  The resulting weight on an edge~$e\in E_\cG$ is the sum of the initial weight and all adjustments to the weight on this edge required by these weight shifts, so for~$e=vw\in E_\cG$ with~$v\in V_1$ and~$w\in V_2$, we set
  \begin{equation*}
    \alpha_e:=1+\sum_{x\in N_\cG(v)\setminus\set{w}} \frac{(d_2'-d_\cG(w))-(d_2'-d_\cG(x))}{\abs{V_2}d_{\cG}(wx)}+\sum_{x\in N_\cG(w)\setminus\set{v}} \frac{(d_1'-d_\cG(v))-(d_1'-d_\cG(x))}{\abs{V_1}d_{\cG}(vx)}.
  \end{equation*}
  By the triangle inequality, we have~$\abs{\alpha_e-1}\leq \frac{2\delta_1\Delta_2}{c_1n_1}+\frac{2\delta_2\Delta_1}{c_2n_2}$ and for all distinct~$j,k\in[2]$ and~$v\in V_j$, we obtain
  \begin{equation*}
    \begin{aligned}
      \sum_{\substack{e\in E_\cG\colon\\ v\in e}}\alpha_e
      &=d_\cG(v)+\sum_{w\in N_\cG(v)}\sum_{x\in N_\cG(v)\setminus\set{w}} \frac{d_\cG(x)-d_\cG(w)}{\abs{V_{k}}d_{\cG}(wx)}+\sum_{w\in N_\cG(v)}\sum_{x\in N_\cG(w)\setminus\set{v}}\frac{d_\cG(x)-d_\cG(v)}{\abs{V_j}d_{\cG}(vx)}\\
      &=d_\cG(v)+\sum_{x\in V_j\setminus\set{v}}\sum_{w\in N_\cG(vx)}\frac{d_\cG(x)-d_\cG(v)}{\abs{V_j}d_{\cG}(vx)}
      =d_\cG(v)+\sum_{x\in V_j}\frac{d_\cG(x)-d_\cG(v)}{\abs{V_j}}
      =d_j'
    \end{aligned}
  \end{equation*}
  as desired.
\end{proof}

With such a construction of the reserve set, many crucial properties are satisfied with high probability as a consequence of \cref{lemma: chernoff}.
We are also interested in attaining certain numbers of edges in the reserve set precisely.
A subsequent deletion of a suitably chosen random subset of fixed size from the reserve to calibrate those numbers precisely is a viable way to achieve the desired precision while ensuring crucial spreadness of the deletions with high probability.
However, we instead exploit that even without such a deletion the desired numbers are attained with small, albeit sufficiently high, probability as can be deduced from a suitable local limit theorem such as~\cite[Theorem~6.3]{fountoulakis_kang_makai:2020}, see \cref{lemma: local limit}.

\begin{lemma}[{\cite[Theorem~6.3]{fountoulakis_kang_makai:2020}}]\label{lemma: local limit}
  There exists~$c\geq 0$ such that the following holds.
  Suppose that~$X$ is a sum of~$n$ independent Bernoulli random variables such that~$X$ has positive variance~$\sigma^2$.
  Then, for all~$i\in[0;n]$,
  \begin{equation*}
    \pr{X=i}=\frac{1}{\sigma\sqrt{2\pi}}\exp\paren[\bigg]{-\frac{(i-\ex{X})^2}{2\sigma^2}}\pm\frac{c}{\sigma^2}
  \end{equation*}
\end{lemma}

After removing the reserve set, as our first step, we find a well-distributed almost-perfect matching~$M_1$ in~$\cH[E_\cG\setminus (E_{\cG[U_1]}\cup R)]$.
Our key ingredients here are a regularity boosting step facilitated by \cref{lemma: boosting}, which we prove in \cref{section: boosting} below, where we pass to a significantly more regular subgraph and a subsequent application of~\cite[Theorem~1.2]{ehard_glock_joos:2020}, see \cref{lemma: pseudorandom}, which finds a pseudorandom almost-perfect matching in this subgraph.
That we can achieve a very small fraction of uncovered vertices here relies on the previous regularity boosting which in turn uses the improved regularity guarantees established during the construction of the reserve set.
Achieving such a small fraction here as facilitated by the regularity boosting is crucial for ensuring that typicality is essentially preserved when passing from~$\cG$ and~$\cH$ to~$\cG'$ and~$\cH'$ in \cref{lemma: cover down} and such regularity boosting approaches often also play a key role in similar arguments, see for example~\cite{barber_glock_kuehn_lo_montgomery_osthus:2020,kwan_sah_sawhney_simkin:2023,kwan_sah_sawhney_simkin:2024}.

\begin{lemma}[{\cite[Theorem~1.2]{ehard_glock_joos:2020}}]\label{lemma: pseudorandom}
  For all~$\delta>0$ and~$r\geq 2$, there exists~$\Delta_0$ such that for all~$\Delta\geq\Delta_0$ and~$\eps:=\delta/(50r^2)$, the following holds.
  Suppose that~$\cH$ is an~$r$-uniform hypergraph with~$\Delta(\cH)\leq \Delta$,~$\Delta_2(\cH)\leq \Delta^{1-\delta}$ and~$1\leq \abs{E_\cH}\leq \exp(\Delta^{\eps^2})$.
  Suppose that~$W$ is a set of at most~$\exp(\Delta^{\eps^2})$ functions~$w\colon E_\cH\to [0,\infty)$ with~$\sum_{e\in E_\cH}w(e)\geq \max_{e\in E_\cH} \Delta^{1+\delta}w(e)$.
  Then, there exists a matching~$M\subseteq E_\cH$ such that~$\sum_{e\in M} w(e)=(1\pm \Delta^{-\eps})\paren{\sum_{e\in E_\cH} w(e)}/\Delta$ for all~$w\in W$.
\end{lemma}

For our second step, we use~$R$ and follow a simple greedy approach to find a matching~$M_2$ in~$\cH[E_\cG\setminus(E_{\cG[U_1]}\cup V_{M_1})]$ with~$E_{\cG[U_0\setminus U_1]}\subseteq V_{M_1\cup M_2}$.

Finally, for our third step, we construct a suitable matching~$M_3$ in~$\cH[E_\cG\setminus (V_{M_1\cup M_2})]$ with~$E_{\cG\setminus\cG[U_1]}\subseteq V_{M_1\cup M_2\cup M_3}$ as follows.
For all~$u\in U_0\setminus U_1$, we consider the graph whose vertices are the other end-points of those edges incident to~$u$ that are not covered by~$M_1\cup M_2$ and whose edges are the edges of~$\cG$ that together with~$u$ form triangles whose edge sets are edges of~$\cH$.
Crucially, in such a situation the edges incident to~$u$ that are not covered by~$M_1\cup M_2$ are essentially the edges in~$R$ that are incident to~$u$.
Relying on this and insights concerning the existence of perfect matchings in bipartite graphs that we present in \cref{section: bipartite matchings}, for all~$u\in U_0\setminus U_1$, we find corresponding perfect matchings in these graphs that are mutually disjoint.
Then, as edges in~$M_3$, we choose the edge sets of triangles that a vertex~$u\in U_0\setminus U_1$ forms together with the edges in the corresponding perfect matching.
Ultimately,~$M_1\cup M_2\cup M_3$ then is a matching as desired.

\subsubsection{Regularity boosting}\label{section: boosting}
Here, our goal is to prove \cref{lemma: boosting}, which guarantees the existence of sparser but significantly more regular subgraphs in certain already approximately regular hypergraphs.
Our approach is similar to that in~\cite[Proof of Lemma~8.11]{kwan_sah_sawhney_simkin:2023}, which borrows ideas from~\cite{montgomery:2017} and~\cite{bowditch_dukes:2019}.
We also obtain our more regular subgraph by including edges independently at random with probabilities obtained from an almost-perfect fractional matching, which in turn is obtained through weight shifting arguments that rely on the initial regularity guarantee, see \cref{lemma: fractional weight assignment} below.
More specifically, for the proof of \cref{lemma: fractional weight assignment}, we also crucially rely on local weight equalization using cycles of length six, see~\cref{lemma: discrepancy reduction} below, which yields an almost-perfect fractional matching as desired provided that a suitable initial weight assignment can be found.
Such an initial weight assignment is, similarly as in~\cite[Proof of Lemma~8.11]{kwan_sah_sawhney_simkin:2023}, also obtained through an initial weight shifting, see \cref{lemma: vertex balancing} below.
In contrast to the situation in~\cite{kwan_sah_sawhney_simkin:2023} however, the pseudorandomness guarantees in our setting are weaker, so adaptations in the argumentation to show that these limitations can be overcome are crucial.

For our weight assignment and shifting arguments, we introduce the following notation and definitions.
For a set~$A$ and functions~$\omega,\omega'\colon A\to \bR$, we set~$\omega+\omega'\colon A\to\bR,a\mapsto\omega(a)+\omega'(a)$ and we similarly define further sum and difference notation for such functions.
For~$\omega\colon A\to\bR$ where~$A$ is nonempty and finite, we set~$\infnorm{\omega}:=\max_{a\in A}\abs{\omega(a)}$ and for~$B\subseteq A$, we set~$\omega(B):=\sum_{b\in B}\omega(b)$.
As this is often convenient in combination with our~$\omega(B)$ notation, for a set~$A$ of subsets of a set~$X$ and~$x_1,\ldots,x_k\in X$, we set~$A_{x_1,\ldots,x_k}:=\cset{A'\in A}{x_1,\ldots,x_k\in A'}$.
For a bipartite graph~$\cG$ with~$E_\cG\neq\emptyset$ and~$\eps\geq 0$, we say that a function~$\omega\colon E_\cG\to\bR$ is \emph{$\eps$-vertex-balanced} if for all~$v\in V_\cG$, we have~$\omega(E_{\cG,v})=(1\pm\eps)d_\cG(v)\omega(E_\cG)/\abs{E_\cG}$, and we say that~$\omega$ is \emph{normalized} if~$\omega(E_\cG)=\abs{E_\cG}$.

\begin{lemma}\label{lemma: vertex balancing}
  Suppose that~$\cG$ is a bipartite graph with bipartition~$V_1,V_2$ where~$n:=\abs{V_1}\geq 2$.
  Let~$m\geq 1$ and let~$\cC$ denote a set of edge sets of cycles of length four in~$\cG$ such that for all distinct~$u,v\in V_1$, we have~$\abs{\cset{C\in\cC}{u,v\in V_C}}\geq m$.
  Consider~$\tau\colon V_1\to \bR$ with~$\tau(V_1)=0$.
  Then, there exists a family~$(\alpha_C)_{C\in \cC}$ of functions from~$E_\cG$ to~$\bR$ such that for all~$C\in\cC$ and~$e\in E_\cG\setminus C$, we have~$\alpha_C(e)=0$, for all~$C\in\cC$, we have~$\infnorm{\alpha_C}\leq\infnorm{\tau}/(mn)$, for all~$v\in V_1$, we have~$\sum_{C\in\cC}\alpha_C(E_{\cG,v})=\tau(v)$, and for all~$C\in\cC$ and~$v\in V_2$, we have~$\alpha_C(E_{\cG,v})=0$.
\end{lemma}

\begin{proof}
  We obtain the desired total weight~$\tau(v)$ at all vertices~$v\in V_1$ through a weight shifting approach initially assuming weight zero on all edges.
  More specifically, inspired by~\cite[Proof of Lemma~8.11]{kwan_sah_sawhney_simkin:2023}, relying on~$\tau(V_1)=0$, for all~$u,v\in V_1$, we shift weight~$\tau(v)/n$ from~$u$ to~$v$ using all cycles containing~$u$ and~$v$ equally in the sense that we assign edge weights to those cycles that realize those weight shifts.

  In detail, for all distinct~$u,v\in V_1$, set~$m_{uv}:=\abs{\cset{C\in\cC}{u,v\in V_C}}$.
  Consider~$C\in\cC$ and a vertex sequence~$v_1,v_2,v_3,v_4$ of the cycle with edge set~$C$ such that~$v_1\in V_1$, and, with the aforementioned weight shifting from~$v_1$ to~$v_3$ but also from~$v_3$ to~$v_1$ in mind, choose~$\alpha_C$ such that
  \begin{equation*}
    \alpha_C(v_1v_2)=\alpha_C(v_1v_4)=-\alpha_C(v_2v_3)=-\alpha_C(v_3v_4)=\frac{\tau(v_1)-\tau(v_3)}{2m_{v_1v_3}n}
  \end{equation*}
  and such that for all~$e\in E_\cG\setminus C$, we have~$\alpha_C(e)=0$.
  Then,~$\infnorm{\alpha_C}\leq \infnorm{\tau}/(mn)$, for all~$v\in V_1$, we have
  \begin{equation*}
    \sum_{C\in\cC}\alpha_C(E_{\cG,v})
    =\sum_{w\in V_1\setminus\set{v}}\sum_{C\in\cC\colon v,w\in V_C}\frac{\tau(v)-\tau(w)}{m_{vw}n}
    =\sum_{w\in V_1}\frac{\tau(v)-\tau(w)}{n}
    =\tau(v)-\frac{\tau(V_1)}{n}
    =\tau(v),
  \end{equation*}
  and for all~$v\in V_2$, we have~$\alpha_C(E_{\cG,v})=0$.
\end{proof}

\begin{lemma}\label{lemma: discrepancy reduction}
  There exists~$\eps_0>0$ such that for all~$\eps\in(0,\eps_0]$ and~$p\in(0,1]$, there exists~$n_0$ such that for all~$n\geq n_0$, the following holds.
  Suppose that~$\cG$ is an equitable bipartite graph with~$\floor{\abs{V_\cG}/2}=n$ and~$d_\cG(v)=(1\pm\eps)pn$ for all~$v\in V_\cG$.
  Let~$\cC$ denote a set of edge sets of cycles of length six in~$\cG$ such that for all~$uv\in E_\cG$, the following hold.
  \begin{enumerate}[label=\textup{(\roman*)}]
    \item $\abs{\cC_{uv}}=(1\pm\eps)p^5n^4$.
    \item There exists~$X\subseteq V_\cG$ with~$\abs{X}\leq n^{1/2}$ such that for all~$w\in N_\cG(v)\setminus (X\cup\set{u})$, we have~$\abs{\cC_{uv,vw}}=(1\pm\eps)p^4n^3$.
    \item There exists~$X\subseteq V_\cG^2$ with~$\abs{X}\leq n^{3/2}$ such that for all~$(w,x)\in V_\cG^2\setminus X$ with~$w\in N_\cG(v)\setminus\set{u}$ and~$x\in N_\cG(w)\setminus\set{u,v}$, we have~$\abs{\cC_{uv,vw,wx}}=(1\pm\eps)p^3n^2$.
    \item There exists~$X\subseteq V_\cG^2$ with~$\abs{X}\leq n^{3/2}$ such that for all~$(w,x)\in V_\cG^2\setminus X$ with~$wx\in E_{\cG-uv}$ and
    \begin{equation*}
        \cC_{uv,wx}':=\cset{C\in \cC_{uv,wx}}{uw,ux,vw,vx\notin C},
    \end{equation*}
    we have~$\abs{\cC_{uv,wx}'}=(1\pm\eps)p^4n^2$.
  \end{enumerate}
  Suppose that~$\omega\colon E_\cG\to\bR$ is~$n^{-1/4}$-vertex-balanced and normalized.
  Then, there exists a family~$(\alpha_C)_{C\in\cC}$ of functions from~$E_\cG$ to~$\bR$ such that for all~$C\in\cC$ and~$e\in E_\cG\setminus C$, we have~$\alpha_C(e)=0$, for all~$C\in\cC$, we have~$\infnorm{\alpha_C}\leq 8\infnorm{\omega-\ind_{E_\cG}}/(p^5n^4)$, for all~$C\in\cC$ and~$v\in V_\cG$, we have~$\alpha_C(E_{\cG,v})=0$, and for~$\omega':=\omega+\sum_{C\in\cC}\alpha_C$, we have~$\norm{\omega'-\ind_{E_\cG}}_\infty\leq 16n^{-1/4}$.
\end{lemma}

\begin{proof}
  Inspired by~\cite[Proof of Lemma~8.11]{kwan_sah_sawhney_simkin:2023}, we take the following approach assuming that~$\eps$ is sufficiently small and that~$n$ is sufficiently large in terms of~$\eps,p$.
  First, in \cref{claim: discrepancy reduction one step} below, we show that given a function~$\omega$ as in the statement, we may find suitable functions~$\alpha_C$ where~$C\in\cC$ such that when adjusting~$\omega$ in the sense of replacing it with~$\omega+\sum_{C\in\cC}\alpha_C$, the quantity~$\infnorm{\omega-\ind_{E_\cG}}$ experiences a sufficiently large decrease.
  Then, we simply repeat this adjustment until we arrive at a function as desired.

  \begin{claim}\label{claim: discrepancy reduction one step}
    Suppose that~$\omega_0\colon E_\cG\to\bR$ is~$n^{-1/4}$-vertex-balanced and normalized.
    Then, there exists a family~$(\alpha_C)_{C\in\cC}$ of functions from~$E_\cG$ to~$\bR$ such that for all~$C\in\cC$ and~$e\in E_\cG\setminus C$, we have~$\alpha_C(e)=0$, for all~$C\in\cC$, we have~$\infnorm{\alpha_C}\leq 7\infnorm{\omega_0-\ind_{E_\cG}}/(p^5n^4)$, for all~$C\in\cC$ and~$v\in V_\cG$, we have~$\alpha_C(E_{\cG,v})=0$, and for~$\omega_1:=\omega_0+\sum_{C\in\cC}\alpha_C$, the function~$\omega_1$ is~$n^{-1/4}$-vertex-balanced and normalized and satisfies~$\norm{\omega_1-\ind_{E_\cG}}_\infty\leq 27\eps\infnorm{\omega_0-\ind_{E_\cG}}+15n^{-1/4}$.
  \end{claim}

  \begin{proof}
    Our weight assignment follows the plan to, for all~$e\in E_\cG$, spread weight~$\omega_0(e)-1$ across the edges of~$\cG$ using the given cycles as weight transportation gadgets.
    Here, to spread weight~$w$ using a cycle~$C$ containing~$e$ as an edge, we assign weight~$-w$ to all edges of the perfect matching~$M$ in~$C$ containing~$e$ and weight~$w$ to all other edges.
    Adding these weights on the edges of the cycle to the initial weight distribution has the effect of moving weight~$w$ away from~$e$ and simultaneously away from the other edges of~$M$ and placing it on the remaining edges of~$C$.
    Doing this simultaneously for all cycles containing~$e$ with weight~$w/\abs{\cC_{e}}$ for each cycle achieves the desired spreading of weight~$w$ away from~$e$ while crucially not changing the total weight and the weight at each vertex. 

    In detail, this idea leads to the following choices. 
    Consider~$C\in\cC$ and a vertex sequence~$v_1,\ldots, v_6$ of the cycle with edge set~$C$ and choose~$\alpha_C$ such that for all~$i\in[6]$, taking indices modulo~$6$, we have
    \begin{equation*}
      \alpha_C(v_iv_{i+1})=\sum_{j\in[6]}(-1)^{j}\frac{1-\omega_0(v_{i+j}v_{i+j+1})}{\abs{\cC_{v_{i+j}v_{i+j+1}}}}
    \end{equation*}
    and such that for all~$e\in E_\cG\setminus C$, we have~$\alpha_C(e)=0$.
    Then,~$\infnorm{\alpha_C}\leq 7\infnorm{\omega_0-\ind_{E_\cG}}/(p^5n^4)$ and for all~$v\in V_\cG$, we have~$\alpha_C(E_{\cG,v})=0$.
    Furthermore, for~$\omega_1:=\omega_0+\sum_{C\in\cC}\alpha_C$ and all~$v\in V_\cG$ we have~$\omega_1(E_{\cG,v})=\omega_0(E_{\cG,v})+\sum_{C\in\cC}\alpha_C(E_{\cG,v})=(1\pm n^{-1/4})d_\cG(v)$ and we have~$\omega_1(E_\cG)=\omega_0(E_\cG)+\sum_{C\in\cC}\alpha_C(C)=\abs{E_\cG}$.
    Thus, it only remains to show that~$\infnorm{\omega_1-\ind_{E_\cG}}\leq 27\eps\what+15n^{-1/4}$ where~$\what:=\infnorm{\omega_0-\ind_{E_\cG}}$.

    To this end, note that for all~$e=uv\in E_\cG$ and~$w\in e$, setting
    \begin{equation*}
      \begin{gathered}
        a_{e,w}:=-\sum_{f\in E_{\cG,w}\setminus\set{e}}\frac{(1-\omega_0(f))\abs{\cC_{e,f}}}{\abs{\cC_{f}}},
        \quad b_{e,w}:=\sum_{f=wx\in E_{\cG,w}\setminus\set{e}}\sum_{g\in E_{\cG,x}\setminus\set{f}}\frac{(1-\omega_0(g))\abs{\cC_{e,f,g}}}{\abs{\cC_{g}}},\\
        c_e:=-\sum_{f\in E_{\cG-e}}\frac{(1-\omega_0(f))\abs{\cC_{e,f}'}}{\abs{\cC_{f}}},
      \end{gathered}
    \end{equation*}
    we have~$d_e:=\omega_0(e)+\sum_{C\in\cC}\alpha_C(e)-1=a_{e,u}+a_{e,v}+b_{e,u}+b_{e,v}+c_e$.
    Furthermore, observe that for all~$x\in V_\cG$, we have~$\sum_{f\in E_{\cG,x}}(1-\omega_0(f))=d_\cG(x)-(1\pm n^{-1/4})d_\cG(x)=\pm 2pn^{3/4}$.
    Since for all~$\alpha,a,a_1,\ldots,a_k,b,b_1,\ldots,b_k\in\bR$ with~$a_i=(1\pm\alpha)a$ and~$\abs{b_i}\leq b$ for all~$i\in[k]$, we have
    \begin{equation*}
      \sum_{i\in[k]}a_ib_i
      =a\sum_{i\in[k]}b_i+\sum_{i\in[k]}\pm\alpha ab_i
      =a\sum_{i\in[k]}b_i\pm \alpha a b k,
    \end{equation*}
    this yields
    \begin{equation*}
      \begin{aligned}
        \abs{a_{e,w}}
        &= \abs[\bigg]{\sum_{f\in E_{\cG,w}\setminus\set{e}}\frac{(1\pm 4\eps)(1-\omega_0(f))}{pn}\pm n^{1/2}\cdot\frac{2\what n^3}{p^5n^4}}\\
        &\leq \abs[\bigg]{\frac{\sum_{f\in E_{\cG,w}}(1-\omega_0(f))}{pn}}+\frac{\what}{pn}+\frac{4\eps\what d_\cG(w)}{pn}+\frac{2\what}{n^{1/3}}
        \leq 5\eps\what+2n^{-1/4}
      \end{aligned}
    \end{equation*}
    as well as
    \begin{equation*}
      \begin{aligned}
        \abs{b_{e,w}}
        &=\abs[\bigg]{\sum_{f=wx\in E_{\cG,w}\setminus\set{e}}\sum_{g\in E_{\cG,x}\setminus\set{f}}\frac{(1\pm 4\eps)(1-\omega_0(g))}{p^2n^2}\pm n^{3/2}\cdot \frac{2\what n^2}{p^5n^4}}\\
        &\leq \sum_{f=wx\in E_{\cG,w}\setminus\set{e}}\paren[\bigg]{\abs[\bigg]{\frac{\sum_{g\in E_{\cG,x}}(1-\omega_0(g))}{p^2n^2}}+\frac{\what}{p^2n^2}+\frac{4\eps\what d_\cG(x)}{p^2n^2}}+\frac{2\what}{n^{1/3}}\\
        &\leq \sum_{f\in E_{\cG,w}}\paren[\bigg]{\frac{2n^{-1/4}}{pn}+\frac{5\eps\what}{pn}}+\frac{2\what}{n^{1/3}}
        \leq 6\eps\what + 4n^{-1/4}
      \end{aligned}
    \end{equation*}
    and
    \begin{equation*}
      \begin{aligned}
        \abs{c_{e}}
        &= \abs[\bigg]{\sum_{f\in E_{\cG-e}}\frac{(1\pm 4\eps)(1-\omega_0(f))}{pn^2}\pm n^{3/2}\cdot\frac{2\what n^2}{p^5n^4}}
        \leq \abs[\bigg]{\frac{\sum_{f\in E_{\cG-e}}(1-\omega_0(f))}{pn^2}}+\frac{4\eps\what \abs{E_\cG}}{pn^2}+\frac{2\what}{n^{1/3}}\\
        &\leq\sum_{x\in V_\cG\setminus e}\paren[\bigg]{\abs[\bigg]{\frac{\sum_{f\in E_{\cG,x}}(1-\omega_0(f))}{pn^2}}+\frac{2\what}{pn^2}}+\frac{4\eps\what \abs{E_\cG}}{pn^2}+\frac{2\what}{n^{1/3}}
        \leq 5\eps\what+3n^{-1/4}
      \end{aligned}
    \end{equation*}
    This implies~$\abs{d_e}\leq 27\eps\what+15n^{-1/4}$ as desired.
  \end{proof}

  Let~$\omega_0:=\omega$ and~$\omegahat:=\omegahat_0:=\infnorm{\omega-\ind_{E_\cG}}$ and for~$i\geq 1$ and~$C\in\cC$, choose~$\alpha^{i-1}_C$ as in \cref{claim: discrepancy reduction one step} with~$\omega_{i-1}$ playing the role of~$\omega_0$ and let~$\omega_i:=\omega_{i-1}+\sum_{C\in\cC}\alpha^{i-1}_C$.
  
  For~$i\geq 0$, let~$\omegahat_i:=\infnorm{\omega_i-\ind_{E_\cG}}$.
  If for some~$i\geq 1$, we have~$\omegahat_{i-1}\leq \max\set{\eps^{(i-1)/2}\omegahat,16n^{-1/4}}$, then, if~$\omegahat_{i-1}\geq n^{-1/4}/(27\eps)$, we have~$\omegahat_i\leq 27\eps\omegahat_{i-1}+15\cdot27\eps\omegahat_{i-1}\leq \eps^{i/2}\omegahat$ and if~$\omegahat_{i-1}\leq n^{-1/4}/(27\eps)$, we have~$\omegahat_i\leq n^{-1/4}+15n^{-1/4}\leq 16n^{-1/4}$.
  Thus, induction shows that for all~$i\geq 0$, we have~$\omegahat_i\leq \max\set{\eps^{i/2}\omegahat,16n^{-1/4}}$.

  Choose~$\ell\geq 0$ minimal such that~$\eps^{\ell/2}\omegahat\leq 16n^{-1/4}$.
  Then, for~$\omega':=\omega_\ell$, we have~$\infnorm{\omega'-\ind_{E_\cG}}\leq 16n^{-1/4}$.
  For~$C\in\cC$, let~$\alpha_C:=\sum_{i\in[\ell]}\alpha^{i-1}_C$ and note that~$\omega'=\omega+\sum_{C\in\cC}\alpha_C$.
  For all~$C\in\cC$, we have
  \begin{equation*}
    \infnorm{\alpha_C}
    \leq \sum_{i\in[\ell]}\infnorm{\alpha^{i-1}_C}
    \leq \frac{7}{p^5n^4}\sum_{i\in[\ell]}\omegahat_{i-1}
    \leq \frac{7\omegahat}{p^5n^4}\sum_{i\in[\ell]}\eps^{(i-1)/2}
    \leq \frac{7\omegahat}{p^5n^4}\cdot\frac{1}{1-\eps^{1/2}}
    \leq \frac{8\omegahat}{p^5n^4}.
  \end{equation*}
  Since for all~$C\in\cC$, we have~$\alpha_C(e)=\sum_{i\in[\ell]}\alpha^{i-1}_C(e)=0$ for all~$e\in E_\cG\setminus C$ and~$\alpha_C(E_{\cG,v})=\sum_{i\in[\ell]}\alpha^{i-1}_C(E_{\cG,v})=0$ for all~$v\in V_\cG$, this completes the proof.
\end{proof}

\begin{lemma}\label{lemma: fractional weight assignment}
  For all~$\delta,p,q\in(0,1]$, there exists~$\eps_0>0$ such that for all~$\eps\in(0,\eps_0)$, there exists~$n_0$ such that for all~$n\geq n_0$, the following holds.
  Let~$\cG$ denote an equitable tripartite graph with tripartition~$V_1,V_2,V_3$ and~$\floor{\abs{V_\cG}/3}=n$ and let~$\cH$ denote a triangle graph for~$\cG$ such that the following hold.
  \begin{enumerate}[label=\textup{(\roman*)}]
    \item\label{item: boosting edge extension} For all~$j\in[3]$ and~$W\subseteq V_\cG\setminus V_j$ with~$\abs{W}\in [2]$, we have~$\abs{N_\cG(W)\cap V_j}=(1\pm\eps)p^{\abs{W}}n$.
    \item\label{item: boosting regular} For all~$e\in E_\cG$, we have~$d_\cH(e)=(1\pm\eps)p^2qn$.
    \item\label{item: boosting triangle extension lower} For all~$j\in[3]$, there exists a collection~$\cF_j$ of subsets of~$V_{\cG-V_j}$ with~$\abs{F}\geq 3$ for all~$F\in\cF_j$ that is~$n^{-2/3}$-thin in~$V_{\cG-V_j}$ such that for all nonempty~$E\subseteq E_{\cG-V_j}$ with~$\abs{E},\abs{V_E}\leq 6$ and~$V_E\notin \cF_j$, we have~$\abs{N_{\cH^*}(E)}\geq \delta n$.
    \item\label{item: boosting equal sizes} We have~$\abs{E_{\cG-V_1}}=\abs{E_{\cG-V_2}}=\abs{E_{\cG-V_3}}$.
    \item\label{item: boosting same degrees} For all distinct~$j_1,j_2,j_3\in[3]$ and~$v\in V_{j_1}$, we have~$\abs{\abs{N_\cG(v)\cap V_{j_2}}-\abs{N_\cG(v)\cap V_{j_3}}}\leq n^{2/3}$.
  \end{enumerate}
  Then, there exists~$\omega\colon E_\cH\to[0,2/(p^2qn)]$ with~$\omega(E_{\cH,e})=1\pm 16n^{-1/4}$ for all~$e\in E_\cG$.
\end{lemma}

\begin{proof}
  Overall, our approach is, similarly as in~\cite[Proof of Lemma~8.11]{kwan_sah_sawhney_simkin:2023}, to combine the fact that due to the regularity of~$\cH$, a suitably scaled constant function is almost as desired with refinements relying on \cref{lemma: discrepancy reduction}.
  For these refinements to be successful, we require that~$\omega_0$ is suitably vertex-balanced, so before entering the refinement step, we first adjust our initial function using~\cref{lemma: vertex balancing}.

  In detail, assuming that~$\eps$ is sufficiently small in terms of~$\delta,p,q$ and that~$n$ is sufficiently large in terms of~$\eps$, we argue as follows.
  We initially consider the function~$\omega_0\colon E_\cH\to\bR$ with constant value
  \begin{equation}\label{equation: constant normalized weight}
    \frac{\abs{E_\cG}}{3\abs{E_\cH}}
    =\frac{\abs{E_\cG}}{\sum_{e\in E_\cG}d_\cH(e)}
    =\frac{1\pm 2\eps}{p^2qn}.
  \end{equation}
  First, in preparation for our application of~\cref{lemma: vertex balancing}, for~$j\in[3]$, let~$\cC_j$ denote the set of edge sets of cycles in~$\cG$ that have a vertex sequence~$v_1,v_2,v_3,v_4$ with~$v_1,v_3\in V_j$ and~$v_1v_2v_4,v_2v_3v_4\in E_{\cH^*}$ and consider~$\tau_j\colon V_j\to\bR$ with~$\tau_j(v)=d_\cG(v)-2\omega_0(\cset{e\in E_\cH}{v\in V_e})$.
  Then, for all distinct~$u,v\in V_j$, using~\cref{item: boosting edge extension,item: boosting regular,item: boosting triangle extension lower}, we have
  \begin{equation*}
    \begin{aligned}
      \abs{\cset{C\in\cC_j}{u,v\in V_C}}
      &\geq \frac{1}{2}\sum_{w\in N_\cG(uv)\colon \abs{N_{\cH^*}(uw,vw)}\geq \delta n}\abs{N_{\cH^*}(uw,vw)}\\
      &\geq ((1-\eps)p^2n-n^{1/2})\cdot \delta n\geq \eps^{1/6}n^2,
    \end{aligned}
  \end{equation*}
  from~\cref{item: boosting equal sizes}, we obtain
  \begin{equation*}
    \sum_{v\in V_j}\tau_j(v)
    =\abs{E_\cG\setminus E_{\cG-V_j}}-2\omega_0(E_\cH)
    =\frac{2\abs{E_\cG}}{3}-2\abs{E_\cH}\cdot\frac{\abs{E_\cG}}{3\abs{E_\cH}}
    =0
  \end{equation*}
  and furthermore, again using~\cref{item: boosting edge extension,item: boosting regular}, we have
  \begin{equation*}
    \begin{aligned}
      \infnorm{\tau_j}
      &=\max\cset[\Big]{\abs[\Big]{d_\cG(v)-\sum_{w\in N_\cG(v)}\sum_{x\in N_{\cH^*}(vw)}\omega_0(\set{vw,vx,wx})}}{v\in V_j}\\
      &=\max\cset{\abs{d_\cG(v)-(1\pm5\eps)d_\cG(v)}}{v\in V_j}
      \leq \eps^{5/6} n.
    \end{aligned}
  \end{equation*}
  Therefore, by~\cref{lemma: vertex balancing}, for all~$C\in\cC_j$, there exists~$\alpha_C\colon E_\cG\to\bR$ with~$\alpha_C(e)=0$ for all~$e\in E_\cG\setminus C$,~$\infnorm{\alpha_C}\leq \eps^{2/3}/n^2$,~$\sum_{C\in\cC_j}\alpha_C(E_{\cG,v})=\tau_j(v)$ for all~$v\in V_j$ and~$\alpha_C(E_{\cG,v})=0$ for all~$v\in V_\cG\setminus V_j$.
  For all~$C\in\cC_j$, using~$v_1,v_2,v_3,v_4$ to denote a vertex sequence of the cycle with edge set~$C$ and~$v_1\in V_j$, we choose~$\beta_C\colon E_\cH\to\bR$ such that for all~$e\in E_\cH$, we have~$\beta_C(e)=\alpha_C(E_{\cG,v_1})/2$ if~$V_e=v_1v_2v_4$,~$\beta_C(e)=\alpha_C(E_{\cG,v_3})/2$ if~$V_e=v_2v_3v_4$ and~$\beta_C(e)=0$ otherwise.
  Let~$\beta_j:=\sum_{C\in\cC_j}\beta_C$ and~$\omega_1:=\omega_0+\beta_1+\beta_2+\beta_3$.
  This concludes the aforementioned adjustment of~$\omega_0$.
  Before we enter the refinement step using \cref{lemma: discrepancy reduction}, we gather some insights concerning the functions~$\beta_j$ with~$j\in[3]$.

  For all~$j_1\in[3]\setminus\set{j}$, we have
  \begin{equation}\label{equation: vertex adjustment effect global adjacent}
    \sum_{e\in E_{\cG-V_{j_1}}}\beta_j(E_{\cH,e})
    =\sum_{C\in\cC_j}\frac{\alpha_C(C)}{2}=0
  \end{equation}
  and we have
  \begin{equation}\label{equation: vertex adjustment effect global opposite}
    \sum_{e\in E_{\cG-V_j}}\beta_j(E_{\cH,e})
    =\sum_{e\in E_{\cG-V_j}}\sum_{C\in\cC_j\colon e\subseteq V_C}\frac{\alpha_C(C)}{2}=0
  \end{equation}
  Furthermore, for all~$j_1\in[3]\setminus\set{j}$ and~$v\in V_j$, using~\cref{item: boosting same degrees}, we have
  \begin{equation}\label{equation: vertex adjustment effect target}
    \begin{aligned}
      \sum_{w\in N_\cG(v)\cap V_{j_1}}\beta_j(E_{\cH,vw})
      &=\sum_{C\in\cC_j\colon v\in V_C}\frac{\alpha_C(E_{\cG,v})}{2}
      =\sum_{C\in\cC_j}\frac{\alpha_C(E_{\cG,v})}{2}
      =\frac{\tau_j(v)}{2}\\
      &=\abs{N_\cG(v)\cap V_{j_1}}\pm n^{2/3}-\omega_0(\set{e\in E_\cH\colon v\in V_e})\\
      &=\abs{N_\cG(v)\cap V_{j_1}}-\sum_{w\in N_{\cG}(v)\cap V_{j_1}}\omega_0(E_{\cH,vw})\pm n^{2/3}
    \end{aligned}
  \end{equation}
  and for all distinct~$j_1,j_2\in[3]\setminus\set{j}$ and~$v\in V_{j_1}$, we have
  \begin{equation}\label{equation: vertex adjustment effect adjacent}
    \sum_{w\in N_\cG(v)\cap V_{j}}\beta_j(E_{\cH,vw})
    =\sum_{C\in\cC_j\colon v\in V_C}\frac{\alpha_C(C)}{2}
    =0
  \end{equation}
  and
  \begin{equation}\label{equation: vertex adjustment effect opposite}
    \sum_{w\in N_\cG(v)\cap V_{j_2}}\beta_j(E_{\cH,vw})
    =\sum_{w\in N_\cG(v)\cap V_{j_2}}\sum_{C\in\cC_j\colon v,w\in V_C}\frac{\alpha_C(C)}{2}
    =0.
  \end{equation}
  Additionally, for all~$e\in E_\cH$, using~\cref{item: boosting regular}, we have
  \begin{equation}\label{equation: vertex adjustment effect magnitude triangle}
    \abs{\beta_j(e)}
    = \abs[\Big]{\sum_{C\in\cC_j\colon V_e\subseteq V_C}\beta_C(e)}
    \leq \abs{\cset{C\in\cC_j}{V_e\subseteq V_C}}\cdot \frac{\eps^{2/3}}{n^2}
    \leq \frac{\eps^{1/2}}{n}
  \end{equation}
  and consequently, again using~\cref{item: boosting regular}, for all~$e\in E_\cG$, we have
  \begin{equation}\label{equation: vertex adjustment effect magnitude edge}
    \abs{\beta_j(E_{\cH,e})}
    \leq \abs{E_{\cH,e}}\cdot\frac{\eps^{1/2}}{n}
    \leq \eps^{1/3}.
  \end{equation}

  In our applications of \cref{lemma: discrepancy reduction}, we will target the functions~$\eta_j:=\eta\restr_{E_{\cG-V_j}}$ with~$j\in[3]$ where we choose~$\eta\colon E_\cG\to\bR$ such that for all~$e\in E_\cG$, we have~$\eta(e)=\omega_1(E_{\cH,e})$.
  First, observe that for all~$j\in[3]$, due to~\cref{equation: vertex adjustment effect global adjacent},~\cref{equation: vertex adjustment effect global opposite}, and~\cref{item: boosting equal sizes} we have~$\eta(E_{\cG-V_j})=\omega_0(E_\cH)=\abs{E_\cG}/3=\abs{E_{\cG-V_j}}$, so~$\eta_j:=\eta\restr_{E_{\cG-V_j}}$ is normalized.
  Furthermore, due to~\cref{equation: vertex adjustment effect adjacent,equation: vertex adjustment effect target,equation: vertex adjustment effect opposite}, for all distinct~$j_1,j_2\in[3]\setminus\set{j}$ and~$v\in V_{j_1}$, we have
  \begin{equation*}
    \eta_j(E_{\cG-V_j,v})
    =\sum_{w\in N_{\cG}(v)\cap V_{j_2}}\omega_0(E_{\cH,vw})+\sum_{w\in N_{\cG}(v)\cap V_{j_2}}\beta_{j_1}(E_{\cH,vw})
    =\abs{N_{\cG}(v)\cap V_{j_2}}\pm n^{2/3}.
  \end{equation*}
  Using~\cref{item: boosting edge extension}, this shows that~$\eta_j$ is~$n^{-3/10}$-vertex-balanced.

  As preparation for our applications of \cref{lemma: discrepancy reduction}, for~$j\in[3]$, let~$n_j:=\floor{\abs{V_{\cG-V_j}}/2}$, choose~$\cF_j$ as in~\cref{item: boosting triangle extension lower} and let~$\cD_j$ denote the set of those edge sets~$C$ of cycles in~$\cG-V_j$ of length six with~$V_C\notin \cF_j$.
  Let us verify that this collection of edge sets of cycles is suitable for an application of \cref{lemma: discrepancy reduction}.
  First, note that, for all~$uv\in E_{\cG-V_j}$, due to~\cref{item: boosting edge extension} and the fact that~$\cF_j$ is~$n^{-2/3}$-thin in~$V_{\cG-V_j}$, we have~$\abs{\cD_{j,uv}}=(1\pm\eps^{2/3})p^5n^4\pm n^{7/2}=(1\pm\eps^{1/2})p^5n_j^4$.
  Next, note that for~$X:=\cset{w\in V_{\cG-V_j}}{uvw\in \cF_j}$, since~$\cF_j$ is~$n^{-2/3}$-thin in~$V_{\cG-V_j}$, we have~$\abs{X}\leq n_j^{1/2}$ and for all~$w\in V_{\cG-V_j}\setminus (X\cup\set{u})$ with~$vw\in E_\cG$, using~\cref{item: boosting edge extension}, we have~$\abs{\cD_{j,uv,vw}}=(1\pm \eps^{2/3})p^4n^3\pm n^{5/2}=(1\pm\eps^{1/2})p^4n_j^3$.
  Similarly, for~$X:=\cset{(w,x)\in V_\cG^2}{uvwx\in \cF_j}$, we have~$\abs{X}\leq n_j^{3/2}$ and for all~$(w,x)\in V_{\cG-V_j}^2\setminus X$ with~$w\in N_\cG(v)\setminus\set{u}$ and~$x\in N_\cG(w)\setminus\set{u,v}$, we have~$\abs{\cD_{j,uv,vw,wx}}=(1\pm\eps^{1/2})p^3n_j^2$.
  Finally, again for a set of pairs~$X$ as above, all~$(w,x)\in V_{\cG-V_j}^2\setminus X$ with~$wx\in E_{\cG-uv}$, and~$\cD_{j,uv,wx}':=\cset{C\in\cD_{j,uv,wx}}{uw,ux,vw,vx\notin C}$, we have~$\abs{\cD_{j,uv,wx}'}=(1\pm\eps^{1/2})p^4n_j^2$.
  
  Thus, we may apply \cref{lemma: discrepancy reduction} to for all~$j\in[3]$ and~$C\in\cD_j$ obtain~$\alpha_C\colon E_{\cG-V_j}\to \bR$ with~$\alpha_C(e)=0$ for all~$e\in E_{\cG-V_j}\setminus C$,~$\infnorm{\alpha_C}\leq 8\infnorm{\eta_j-\ind_{E_{\cG-V_j}}}/(p^5n^4)$ and~$\alpha_C(E_{\cG-V_j,v})=0$ for all~$v\in V_\cG\setminus V_j$ such that for~$\eta_j':=\eta_j+\sum_{C\in\cD_j}\alpha_C$, we have~$\infnorm{\eta_j'-\ind_{E_{\cG-V_j}}}\leq 16n^{-1/4}$.
  
  From these functions, we derive our refinements as follows.
  For all~$j\in[3]$ and~$C\in\cD_j$, choose~$\gamma_C\colon E_\cH\to\bR$ such that for all~$uv\in C$ and~$w\in N_{\cH^*}(C)$, we have~$\gamma_C(\set{uv,uw,vw})=\alpha_C(uv)/\abs{N_{\cH^*}(C)}$ and such that for all~$e\in E_\cH$ with~$\abs{e\cap C}\neq 1$ or~$\abs{V_e\cap N_{\cH^*}(C)}\neq 1$, we have~$\gamma_C(e)=0$.
  Let~$\gamma_j:=\sum_{C\in\cD_j}\gamma_C$ and~$\omega_2:=\omega_1+\gamma_1+\gamma_2+\gamma_3$.
  This concludes the refinement construction and it only remains to show that~$\omega_2$ is as desired.

  To this end, first observe that for all~$j\in[3]$ and~$uv\in E_{\cG-V_j}$, we have
  \begin{equation*}
    \begin{aligned}
      \gamma_j(E_{\cH,uv})
      &=\sum_{C\in \cD_{j,uv}}\sum_{w\in N_{\cH^*}(C)}\gamma_C(\set{uv,uw,vw})
      =\sum_{C\in\cD_{j,uv}}\alpha_C(uv)
      =\eta_j'(uv)-\eta_j(uv)\\
      &=1\pm 16n^{-1/4}-\omega_1(E_{\cH,uv}).
    \end{aligned}
  \end{equation*}
  while for all distinct~$j,j_1\in[3]$ and~$uv\in E_{\cG-V_{j_1}}$ where~$u\in V_j$, we have
  \begin{equation*}
    \begin{aligned}
      \gamma_j(E_{\cH,uv})
      &=\sum_{\substack{C\in \cD_j\colon\\u\in N_{\cH^*}(C)\stand v\in V_C}}\sum_{w\in V_C\colon vw\in C}\gamma_C(\set{uv,uw,vw})
      =\sum_{\substack{C\in \cD_j\colon\\u\in N_{\cH^*}(C)\stand v\in V_C}}\frac{\alpha_C(E_{\cG-V_{j},v})}{\abs{N_{\cH^*}(C)}}\\
      &=0.
    \end{aligned}
  \end{equation*}
  Consequently, for all~$e\in E_\cG$, we obtain~$\omega_2(E_{\cH,e})=1\pm 16n^{-1/4}$.
  Furthermore, for all~$e\in E_\cH$, we have
  \begin{equation*}
    \abs[\bigg]{\omega_2(e)-\frac{1}{p^2qn}}
    \leq \abs[\bigg]{\omega_1(e)-\frac{1}{p^2qn}}+\sum_{j\in[3]}\sum_{C\in\cD_j}\abs{\gamma_C(e)}.
  \end{equation*}
  Using~\cref{item: boosting regular}, we obtain
  \begin{equation*}
    \begin{aligned}
      \sum_{j\in[3]}\sum_{C\in\cD_j}\abs{\gamma_C(e)}
      &\leq \sum_{j\in[3]}\sum_{\substack{C\in\cD_{j}\colon\\ V_e\setminus V_j\in C\stand V_e\cap V_j\subseteq N_{\cH^*}(C)}}\frac{\infnorm{\alpha_C}}{\abs{N_{\cH^*}(C)}}\\
      &\leq \sum_{j\in[3]}\abs{\cset{C\in\cD_j}{V_e\setminus V_j\in C\stand V_e\cap V_j\subseteq N_{\cH^*}(C)}}\cdot \frac{8\infnorm{\eta_j-\ind_{E_{\cG-V_j}}}}{p^5n^4\cdot \delta n}\\
      &\leq \frac{1}{\eps^{1/6} n}\sum_{j\in[3]}\infnorm{\eta_j-\ind_{E_{\cG-V_j}}}
    \end{aligned}
  \end{equation*}
  and therefore, we have
  \begin{equation*}
    \abs[\bigg]{\omega_2(e)-\frac{1}{p^2qn}}
    \leq \abs[\bigg]{\omega_1(e)-\frac{1}{p^2qn}}+\frac{1}{\eps^{1/6} n}\sum_{j\in[3]}\infnorm{\eta_j-\ind_{E_{\cG-V_j}}}.
  \end{equation*}
  Since for all~$e\in E_\cH$, using~\cref{equation: constant normalized weight,equation: vertex adjustment effect magnitude triangle}, we have
  \begin{equation*}
    \abs[\bigg]{\omega_1(e)-\frac{1}{p^2qn}}
    \leq \abs[\bigg]{\omega_0(e)-\frac{1}{p^2qn}}+\frac{3\eps^{1/2}}{n}
    \leq \frac{\eps^{1/3}}{p^2qn}
  \end{equation*}
  and since for all~$j\in[3]$ and~$e\in E_{\cG-V_j}$, using~\cref{equation: constant normalized weight,equation: vertex adjustment effect magnitude edge} as well as~\cref{item: boosting regular}, we have
  \begin{equation*}
    \abs{\eta_j(e)-1}
    \leq \abs{\omega_0(E_{\cH,e})-1}+3\eps^{1/3}
    =\abs[\bigg]{(1\pm \eps)p^2qn\cdot \frac{1\pm 2\eps}{p^2qn}-1}+3\eps^{1/3}\leq 4\eps^{1/3}
  \end{equation*}
  this completes the proof. 
\end{proof}

\begin{lemma}\label{lemma: boosting}
  Assume the setup of \cref{lemma: fractional weight assignment}.
  Then, there exists~$\cH_0\subseteq\cH$ with~$d_{\cH_0}(e)=(1\pm 17n^{-1/4})p^2qn/2$ for all~$e\in E_\cG$.
\end{lemma}

\begin{proof}
  Relying on \cref{lemma: fractional weight assignment}, we choose~$\omega\colon E_\cH\to[0,2/(p^2qn)]$ with~$\omega(E_{\cH,e})=1\pm 16n^{-1/4}$ and then consider a random subgraph~$\cH_0\subseteq\cH$ with~$V_{\cH_0}=V_\cH$ where we include every edge~$e\in E_\cH$ independently with probability~$p^2qn\omega(e)/2$.
  Then, as a consequence of \cref{lemma: chernoff}, the subgraph~$\cH_0$ is as desired with high probability.

  Indeed, for all~$e\in E_\cG$, we have~$\ex{d_{\cH_0}(e)}=(1\pm 16n^{-1/4})p^2qn/2$, so \cref{lemma: chernoff} entails
  \begin{equation*}
      \pr[\bigg]{d_{\cH_0}(e)\neq (1\pm 17n^{-1/4})\frac{p^2qn}{2}}
      \leq \exp(-n^{1/3}).
  \end{equation*}
  A union bound completes the proof.
\end{proof}

\subsubsection{Matchings in bipartite graphs}\label{section: bipartite matchings}

Here, we consider the result providing the perfect matchings we rely on for the third and final step outlined above, see \cref{lemma: robust perfect matching}.
Our approach is similar to that in~\cite[Section~6]{kwan_sah_sawhney_simkin:2024}.
In particular, we also employ an estimate for the number of edges between two sets in a pseudorandom bipartite graph, namely \cref{lemma: edges between sets}, and we also rely on~\cite[Lemma~6.3]{kwan_sah_sawhney_simkin:2024}, which is an immediate consequence of the main theorem in~\cite{shamir_sudakov:2017}, to guarantee the existence of a perfect matching under Hall-like conditions.
However, similarly as in \cref{section: boosting}, the pseudorandomness guarantees in our setting are weaker than those encountered in~\cite{kwan_sah_sawhney_simkin:2024}, so we again need to adapt the approach.

For~$p,\eps\in[0,1]$, we say that a balanced bipartite graph~$\cG$ on~$2n$ vertices is~\emph{$(p,\eps)$-pseudorandom} if for all~$v\in V_\cG$, we have~$d_\cG(v)=(1\pm\eps)pn$ and~$\abs{\cset{ u\in V_\cG\setminus\set{v} }{ d_\cG(uv)>(1+\eps)p^2 n }}\leq \eps n$.

\begin{lemma}\label{lemma: edges between sets}
  For all~$p\in(0,1]$, there exists~$\eps_0>0$ such that for all~$\eps\in(0,\eps_0)$, there exists~$n_0$ such that for all~$n\geq n_0$, the following holds.
  Suppose that~$\cG$ is a balanced bipartite~$(p,\eps)$-pseudorandom graph on~$2n$ vertices with bipartition~$V_1,V_2$ and let~$U_1\subseteq V_1$ and~$U_2\subseteq V_2$.
  Then,
  \begin{equation*}
    \abs{E_{\cG[U_1\cup U_2]}}=p\abs{U_1}\abs{U_2}\pm 3\eps^{1/2}n(\abs{U_1}\abs{U_2})^{1/2}.
  \end{equation*}
\end{lemma}

\begin{proof}
  We argue similarly as in the proof of~\cite[Lemma~6.2]{kwan_sah_sawhney_simkin:2024} and employ a convexity argument to bound~$\paren{\abs{E_{\cG[U_1\cup U_2]}}-p\abs{U_1}\abs{U_2}}^2$ relying on the estimates provided by the pseudorandomness assumption.
  Notably, here, we use the pair degree bounds to bound a sum over the squares of the degrees of the vertices in~$U_1$.

  In detail, assuming that~$\eps$ is sufficiently small in terms of~$p$ and~$n$ sufficiently large in terms of~$\eps,p$, by convexity, we have
  \begin{equation*}
    \begin{aligned}
      \paren{\abs{E_{\cG[U_1\cup U_2]}}-p\abs{U_1}\abs{U_2}}^2\hspace{-2.5cm}\\
      &=\paren[\Big]{\sum_{u\in U_1} (d_{\cG[U_1\cup U_2]}(u)-p\abs{U_2})}^2
      \leq \abs{U_1}\sum_{u\in U_1} (d_{\cG[U_1\cup U_2]}(u)-p\abs{U_2})^2\\
      &\leq \abs{U_1}\sum_{u\in V_1} (d_{\cG[V_1\cup U_2]}(u)-p\abs{U_2})^2\\
      &=\abs{U_1}\paren[\Big]{\sum_{u\in V_1} d_{\cG[V_1\cup U_2]}(u)^2-2p\abs{U_2}\sum_{u\in V_1}d_{\cG[V_1\cup U_2]}(u)+p^2n\abs{U_2}^2}\\
      &=\abs{U_1}\paren[\Big]{\sum_{u,v\in U_2} d_\cG(uv)-2p\abs{U_2}\sum_{u\in U_2}d_{\cG}(u)+p^2n\abs{U_2}^2}\\
      &\leq \abs{U_1}\paren[\Big]{\sum_{u\in U_2}((1+\eps)pn+\abs{U_2}\cdot (1+\eps)p^2 n+\eps n\cdot n)-2\abs{U_2}^2(1-\eps)p^2 n+p^2n\abs{U_2}^2}\\
      &\leq\paren{(1+\eps)pn+3\eps\abs{U_2}p^2 n+\eps n^2}\abs{U_1}\abs{U_2}
      \leq 5\eps n^2\abs{U_1}\abs{U_2}
    \end{aligned}
  \end{equation*}
  and thus~$\abs{\abs{E_{\cG[U_1\cup U_2]}}-p\abs{U_1}\abs{U_2}}
    \leq 3\eps^{1/2}n(\abs{U_1}\abs{U_2})^{1/2}$.
\end{proof}

\begin{lemma}[{\cite[Lemma~6.3]{kwan_sah_sawhney_simkin:2024}}]\label{lemma: hall like}
  Let~$\cG$ denote a balanced bipartite graph on~$2n$ vertices with bipartition~$V_1,V_2$ such that for all distinct~$j_1,j_2\in[2]$,~$U_1\subseteq V_{j_1}$ and~$U_2\subseteq V_{j_2}$ with~$\abs{U_1}<\abs{U_2}\leq \ceil{n/2}$, we have~$E_{\cG[(V_{j_1}\setminus U_1)\cup U_2]}\neq\emptyset$.
  Then, there exists a perfect matching in~$\cG$.
\end{lemma}

\begin{lemma}\label{lemma: robust perfect matching}
  For all~$p\in(0,1]$, there exists~$\eps_0>0$ such that for all~$\eps\in(0,\eps_0)$ and~$\delta\in(0,1/2)$, there exists~$n_0$ such that for all~$n\geq n_0$, the following holds.
  Suppose that~$\cG$ is a balanced bipartite~$(p,\eps)$-pseudorandom graph on~$2n$ vertices.
  Then, for the random subgraph~$\cH\subseteq\cG$ obtained by retaining each edge of~$\cG$ independently with probability~$n^\delta/(pn)$, with probability at least~$1-\exp(-n^{\delta/3})$, the following holds.
  If~$\cF\subseteq\cH$ is a subgraph with~$\Delta(\cF)\leq n^\delta/8$, then there exists a perfect matching in~$\cH\setminus \cF$.
\end{lemma}

\begin{proof}
  We argue similarly as in the proof of~\cite[Lemma~6.4]{kwan_sah_sawhney_simkin:2024}.
  Assuming that~$\eps$ is sufficiently small in terms of~$p$ and that~$n$ is sufficiently large in terms of~$\eps,\delta,p$, let~$\cH\subseteq\cG$ denote a random subgraph where we retain each edge of~$\cG$ independently with probability~$n^\delta/(pn)$.
  Let~$V_1,V_2$ denote the bipartition of~$\cG$.
  For distinct~$j_1,j_2\in[2]$,~$U_1\subseteq V_{j_1}$,~$U_2\subseteq V_{j_2}$ with~$\abs{U_1}<\abs{U_2}\leq \ceil{n/2}$ and~$\cH':=\cH[(V_{j_1}\setminus U_1)\cup U_2]$, we define the event~$\cE_{U_1,U_2}:=\set{d_{\cH'}(u)\leq n^\delta/8\stforall u\in U_2}$.
  By \cref{lemma: hall like} it suffices to show that with probability at least~$1-\exp(-n^{\delta/3})$ none of these events occurs, that is, that with probability at most~$\exp(-n^{\delta/3})$, the union~$\cE$ of these events occurs.
  To see that this is the case, we note that as a consequence of \cref{lemma: edges between sets}, in a situation as above,~$\cG[(V_{j_1}\setminus U_1)\cup U_2]$ contains sufficiently many edges such that with sufficiently high probability~$\cH[(V_{j_1}\setminus U_1)\cup U_2]$ in turn contains so many edges that a vertex of degree larger than~$n^\delta/8$ is unavoidable.
  Then, a union bound completes the proof.

  In more detail, we argue as follows.
  For distinct~$j_1,j_2\in[2]$,~$U_1\subseteq V_{j_1}$ and~$U_2\subseteq V_{j_2}$  with~$\abs{U_1}<\abs{U_2}\leq \ceil{n/2}$, \cref{lemma: edges between sets} implies
  \begin{equation*}
    \begin{aligned}
      \abs{E_{\cG[(V_{j_1}\setminus U_1)\cup U_2]}}
      &\geq \sum_{u\in U_2}d_\cG(u)-\abs{E_{\cG[U_1\cup U_2]}}
      \geq \frac{2pn\abs{U_2}}{3}-p\abs{U_1}\abs{U_2}-3\eps^{1/2}n(\abs{U_1}\abs{U_2})^{1/2}\\
      &\geq \frac{2pn\abs{U_2}}{3}-\frac{pn\abs{U_2}}{2}-3\eps^{1/2}n\abs{U_2}
      \geq \frac{pn\abs{U_2}}{7}
    \end{aligned}
  \end{equation*}
  and thus~$\ex{\abs{E_{\cH[(V_{j_1}\setminus U_1)\cup U_2]}}}\geq n^\delta\abs{U_2}/7$, so \cref{lemma: chernoff} yields
  \begin{equation*}
      \pr{\cE_{U_1,U_2}}
      \leq \pr{ \abs{E_{\cH[(V_{j_1}\setminus U_1)\cup U_2]}}\leq n^\delta\abs{U_2}/8 }
      \leq \exp\paren{ -n^{\delta/2}\abs{U_2} }.
  \end{equation*}
  Thus, we obtain
  \begin{equation*}
    \begin{aligned}
      \pr{\cE}
      &\leq \sum_{\substack{j_1,j_2\in[2]\colon\\ j_1\neq j_2}}\sum_{m\in[\ceil{n/2}]}\sum_{\substack{U_2\subseteq V_{j_2}\colon\\\abs{U_2}=m}}\sum_{\substack{U_1\subseteq V_{j_1}\colon\\ \abs{U_1}<m}}\pr{\cE_{U_1,U_2}}
      \leq 2\sum_{m\in[\ceil{n/2}]} n^{2m}\exp\paren{ -n^{\delta/2}m}\\
      &\leq \exp\paren{-n^{\delta/3}},
    \end{aligned}
  \end{equation*}
  which completes the proof.
\end{proof}

\subsubsection{A step in the cover down construction}\label{section: cover down step}

Here, we formulate several statements in the setting of \cref{lemma: cover down} that we ultimately combine to obtain a proof of \cref{lemma: cover down}.
More specifically, we carry out the construction of a reserve set, see \cref{lemma: reserve set}, and the three aforementioned steps for the construction of a matching as desired, see \cref{lemma: external matching,lemma: external edges,lemma: crossing edges}, and we verify that this yields a matching as desired, see \cref{lemma: is again typical}.

To this end, in this section, consider the setting of \cref{lemma: cover down}.
More specifically, fix~$\delta,p,q\in(0,1]$ and~$\lambda,\rho\in (0,10^{-5})$ with~$\lambda\leq\rho$.
Consider~$\eps\in(0,1)$ that is sufficiently small in terms of~$\delta,p,q$ and~$n\geq 1$ that is sufficiently large in terms of~$\eps,\lambda,\rho$. %
Suppose that~$\cG$ is a triangle-divisible equitable tripartite graph with tripartition~$V_1,V_2,V_3$ and~$\floor{\abs{V_\cG}/3}=n$, that~$U_0,\ldots,U_\ell$, where~$\ell\geq 1$, is a~$(\rho,\ell)$-vortex with~$(1-\rho)^\ell\geq\lambda$, and that~$\cH$ is a triangle graph for~$\cG$ such that~$(\cG,\cH)$ is~$(p,q,\eps,\delta)$-typical for~$U_0,\ldots,U_\ell$.

Recall that our ultimate goal now is to show that there exists a matching~$M\subseteq E_\cH$ such that~$E_{\cG\setminus\cG[U_1]}\subseteq V_M$ and such that the pair~$(\cG[U_1]\setminus V_M,\cH[E_{\cG[U_1]\setminus V_M}])$ is~$(p,q,3\eps,\delta/3)$-typical for~$U_1,\ldots,U_\ell$.

We find such a matching as follows proceeding as outlined in the beginning of \cref{section: cover down}.
In our construction, for convenience, if~$\ell\leq 1$, we set~$U_2:=\emptyset$.
For our reserve set~$R$, we choose a set of edges crossing from~$U_0\setminus U_1$ to~$U_1\setminus U_2$, that is, such that~$R\subseteq E_{\times}:=\cset{uv\in E_\cG}{ u\in U_0\setminus U_1, v\in U_1\setminus U_2 }$.
More specifically, relying on \cref{lemma: reserve set} below, we choose~$R\subseteq E_\times$ such that the following hold.
\newCustomList{Rlist}{label=\textup{(R\arabic*)}}%
\begin{Rlist}%
  \item\label{item: reserve typicality edges} For all~$j\in[3]$ and~$W\subseteq U_0\setminus V_j$ with~$\abs{W}\in[6]$, we have
  \begin{equation*}
    \abs{(N_\cG(W)\setminus N_{\cG\setminus R}(W))\cap V_j}\leq n^{1-2\rho}.
  \end{equation*}
  \item\label{item: reserve large enough} For all~$e\in E_{\cG-U_1}$, we have~$\abs{N_{\cH[R\cup\set{e}]^*}(e)}\geq n^{1-8\rho}$.
  \item\label{item: reserve spread} For all~$e\in E_{\cG[U_1]}$, we have~$\abs{N_{\cH[R\cup\set{e}]^*}(e)}\leq 2n^{1-6\rho}$.
  \item\label{item: reserve link size} For all distinct~$j_1,j_2\in[3]$ and~$u\in (U_0\setminus U_1)\cap V_{j_1}$, we have
  \begin{equation*}
    \abs{\cset{ v\in U_1\cap V_{j_2} }{ uv\in R }}=(1\pm \eps^{1/2})pn^{1-4\rho}.
  \end{equation*}
  \item\label{item: reserve link degrees} For all~$u\in U_0\setminus U_1$ and~$v\in N_\cG(u)\cap U_1$, we have
  \begin{equation*}
    \abs{\cset{ w\in N_{\cH^*}(uv) }{ uw\in R }}=(1\pm \eps^{1/2})p^2q n^{1-4\rho}.
  \end{equation*}
  \item\label{item: reserve link strong codegrees} For all~$u\in U_0\setminus U_1$ and~$v\in N_\cG(u)\cap U_1$, setting~$X_{w}:=\cset{ x\in N_{\cH^*}(uv,uw) }{ ux\in R }$ for all~$w\in V_\cG\setminus\set{u,v}$, we have
  \begin{equation*}
    \abs{\cset{ w\in V_\cG\setminus\set{u,v} }{ uw\in R\stand \abs{X_{w}}> (1+\eps^{1/2})p^3q^2 n^{1-4\rho} }}\leq 2\eps n^{1-4\rho}.
  \end{equation*}
  \item\label{item: reserve balanced} We have~$\abs{E_{(\cG\setminus (E_{\cG[U_1]}\cup R))-V_1}}=\abs{E_{(\cG\setminus (E_{\cG[U_1]}\cup R))-V_2}}=\abs{E_{(\cG\setminus (E_{\cG[U_1]}\cup R))-V_3}}$.
  \item\label{item: reserve almost same degrees} For all distinct~$j_1,j_2,j_3\in[3]$ and~$u\in V_{j_1}$, we have
  \begin{equation*}
    \abs{\abs{\cset{ v\in V_{j_2} }{ uv\in R }}-\abs{\cset{ v\in V_{j_3}}{ uv\in R }}}\leq n^{5/8}.
  \end{equation*}
\end{Rlist}

\begin{lemma}\label{lemma: reserve set}
  There exists~$R\subseteq E_\times$ such that~\cref{item: reserve typicality edges,item: reserve almost same degrees,item: reserve balanced,item: reserve large enough,item: reserve link size,item: reserve link degrees,item: reserve link strong codegrees,item: reserve spread} are satisfied.
\end{lemma}

\begin{proof}
  We consider an edge set constructed by including every edge~$e\in E_\times$ independently with a suitable edge inclusion probability~$p_e=(1\pm 19\eps)n^{-3\rho}$ and then show that with positive probability, this yields an edge set as desired.
  As discussed in the paragraph preceding \cref{lemma: local limit}, a construction involving a subsequent deletion step yields a suitable reserve set with high probability without relying on \cref{lemma: local limit} and instead employing for example~\cite[Section~5]{hoeffding:1963}.
  Relying on \cref{lemma: fractional matching}, we find precisely calibrated edge inclusion probabilities such that~\cref{item: reserve balanced,item: reserve almost same degrees} are satisfied with sufficiently high probability.
  Furthermore, merely relying on the above estimate for the edge inclusion probabilities suffices to obtain~\cref{item: reserve typicality edges,item: reserve large enough,item: reserve link size,item: reserve link degrees,item: reserve link strong codegrees,item: reserve spread}.

  In detail, we argue as follows.
  Due to the triangle divisibility of~$\cG$, we have~$\abs{E_{\cG-V_1}}=\abs{E_{\cG-V_2}}=\abs{E_{\cG-V_3}}$.
  Hence, considering~\cref{item: reserve balanced}, we aim to calibrate our edge inclusion probabilities such that for all~$j\in[3]$, setting~$\Delta_j:=\abs{E_{\cG[U_1]-V_1}}-\abs{E_{\cG[U_1]-V_j}}$, with sufficiently high probability, we have~$\abs{R\cap E_{\cG-V_j}}=2\floor{pn^{2-4\rho}}+\Delta_j$ as this ensures
  \begin{equation}\label{equation: Delta satisfaction suffices}
    \abs{E_{(\cG\setminus(E_{\cG[U_1]}\cup R))-V_j}}
    =\abs{E_{\cG-V_j}}-\abs{E_{\cG[U_1]-V_j}}-\abs{R\cap E_{\cG-V_j}}
    =\abs{E_{\cG-V_1}}-\abs{E_{\cG[U_1]-V_1}}-2\floor{pn^{2-4\rho}}
  \end{equation}
  and consequently that~\cref{item: reserve balanced} is satisfied.
  With this goal in mind, to determine the edge inclusion probabilities, consider distinct~$j_1,j_2,j_3\in[3]$ and then consider the vertex sets~$W_1:=(U_0\setminus U_1)\cap V_{j_1}$ and~$W_2:=(U_1\setminus U_2)\cap V_{j_2}$ and the graph~$\cF:=\cG[W_1\cup W_2]$.
  Due to~\cref{item: typicality edges,lemma: vortex size}, for all~$u\in W_1$, we have~$d_\cF(u)=(1\pm \eps)pn^{1-\rho}\pm 2n^{(1-\rho)^2}=(1\pm 2\eps)pn^{1-\rho}$ and for all distinct~$u,v\in W_1$, we have~$d_\cF(uv)\geq (1-\eps)p^2n^{1-\rho}-2n^{(1-\rho)^2}\geq (1-2\eps)p^2n^{1-\rho}$.
  Similarly, again relying on~\cref{item: typicality edges,lemma: vortex size}, for all~$u\in W_2$, we have~$d_\cF(u)=(1\pm\eps)pn\pm 2n^{1-\rho}=(1\pm 2\eps)pn$ and for all distinct~$u,v\in W_2$, we have~$d_\cF(uv)\geq (1-\eps)p^2n-2n^{1-\rho}\geq (1-2\eps)p^2n$.
  Hence, we may apply \cref{lemma: fractional matching} to, for all~$e\in E_\cF$, obtain~$\alpha_e=1\pm 9\eps$ such that for all~$j'\in [2]$ and~$u\in W_{j'}$, we have~$\sum_{e\in E_\cF\colon u\in e}\alpha_e=\abs{E_\cF}/\abs{W_{j'}}$.
  As our edge inclusion probability, we set
  \begin{equation*}
    p_e
    :=\frac{\alpha_e\floor{pn^{2-4\rho}}}{\abs{E_\cF}}+\frac{\Delta_{j_3}}{2\abs{E_\cF}}
  \end{equation*}
  To see that this choice indeed aligns with our goals, observe the following.
  If~$j_3=1$, then~$\Delta_{j_3}=0$ and if~$j_3\neq 1$, then, due to~\cref{item: typicality almost same degrees}, for~$j'\in\set{2,3}\setminus\set{j_3}$ we have
  \begin{equation*}
    \abs{\Delta_{j_3}}
    =\abs[\Big]{\sum_{u\in U_1\cap V_{j'}} (\abs{N_\cG(u)\cap U_1\cap V_{1}}-\abs{N_\cG(u)\cap U_1\cap V_{j_3}})}
    \leq n^{8(1-\rho)/5+\eps},
  \end{equation*}
  so in any case, we have~$\abs{\Delta_{j_3}}\leq n^{8(1-\rho)/5+\eps}$.
  Additionally, note that due to~\cref{item: typicality edges,lemma: vortex size}, we have
  \begin{equation}\label{equation: size of E_F}
    \abs{E_\cF}=\abs{W_1}\cdot ((1\pm \eps)pn^{1-\rho}\pm 2n^{(1-\rho)^2})=(1\pm 2\eps)pn^{2-\rho}
  \end{equation}
  and hence~$\abs{\Delta_{j_3}}/\abs{E_\cF}\leq n^{-7/18}$, so consequently, using~$\alpha_e=1\pm 9\eps$, we obtain
  \begin{equation}\label{equation: estimate for edge inclusion probability}
    p_e=\alpha_e\frac{\floor{pn^{2-4\rho}}}{\abs{E_\cF}}\pm n^{-7/18}
    =(1\pm 13\eps)n^{-3\rho}.
  \end{equation}
  Furthermore, consider the random edge set~$R_{j_1,j_2}$ constructed by including every edge~$e\in E_\cF$ independently with probability~$p_e$.
  Then, crucially, by choice of~$\alpha_e$ with~$e\in E_\cF$, for all distinct~$j_1',j_2'\in[2]$ and~$u\in W_{j_1'}$, we have
  \begin{equation}\label{equation: expected reserve degree}
      \ex{\abs{\cset{ v\in W_{j_2'} }{ uv\in R_{j_1,j_2} }}}
      =\frac{\floor{pn^{2-4\rho}}}{\abs{E_\cF}}\sum_{e\in E_\cF\colon u\in e}\alpha_e\pm \frac{n\Delta_{j_3}}{\abs{E_\cF}}
      =\frac{pn^{2-4\rho}}{\abs{W_{j_1'}}}\pm 2n^{11/18}
  \end{equation}
  and
  \begin{equation}\label{equation: expected reserve size}
    \ex{\abs{R_{j_1,j_2}}}
    =\frac{\floor{pn^{2-4\rho}}}{\abs{E_\cF}}\sum_{u\in W_1}\sum_{e\in E_\cF\colon u\in e}\alpha_e+\frac{\Delta_{j_3}}{2}
    =\floor{pn^{2-4\rho}}+\frac{\Delta_{j_3}}{2}.
  \end{equation}
  Thus, the random edge set~$R_{j_1,j_2}$ is, in expectation, as desired concerning~\cref{item: reserve almost same degrees,item: reserve balanced}.
  We set~$R:=\bigcup_{j_1,j_2\in[3]\colon j_1\neq j_2}R_{j_1,j_2}$.

  We now establish that~\cref{item: reserve typicality edges,item: reserve almost same degrees,item: reserve balanced,item: reserve large enough,item: reserve link size,item: reserve link degrees,item: reserve link strong codegrees,item: reserve spread} are satisfied with positive probability.
  To show that~\cref{item: reserve typicality edges,item: reserve large enough,item: reserve link size,item: reserve link degrees,item: reserve link strong codegrees,item: reserve spread} are satisfied with probability at least~$1-\exp(-n^{1/6})$, we rely on \cref{claim: reserve general claim} below, which is a consequence of \cref{lemma: chernoff} and~\cref{equation: estimate for edge inclusion probability}, we obtain~$n^{-4}$ as a small but sufficiently large lower bound for the probability that~\cref{item: reserve balanced} is satisfied using \cref{lemma: local limit,equation: expected reserve size} and we deduce that~\cref{item: reserve almost same degrees} holds with probability at least~$1-\exp(-n^{1/6})$ directly using \cref{lemma: chernoff} and~\cref{equation: expected reserve degree}.

  \begin{claim}\label{claim: reserve general claim}
    Consider~$j\in[3]$,~$X\subseteq V_{\cG-V_{j}}$ with~$\abs{X}\in[2]$, and~$Y\subseteq N_\cG(X)\cap V_{j}$ and set~$Z_{X,Y}:=\cset{ v\in Y }{ uv\in R\stforall u\in X }$.
    Then,
    \begin{equation*}
      \pr{\abs{Z_{X,Y}}\geq \max\set{n^{2/5},(1+30\eps)n^{-3\rho\abs{X}}\abs{Y}}}
      \leq \exp(-n^{1/3}).
    \end{equation*}
    Furthermore, if we have~$\abs{Y}\geq n^{1/2}$ and exactly one of the sets~$X$ and~$Y$ is a subset of~$U_0\setminus U_1$ while the other is a subset of~$U_1\setminus U_2$, then
    \begin{equation*}
      \pr{\abs{Z_{X,Y}}\neq (1\pm 30\eps)n^{-3\rho\abs{X}}\abs{Y}}
      \leq \exp(-n^{1/3}).
    \end{equation*}
  \end{claim}
  \begin{proof}
    Note that from~\cref{equation: estimate for edge inclusion probability}, we obtain~$\ex{\abs{Z_{X,Y}}}\leq (1+27\eps)n^{-3\rho\abs{X}}\abs{Y}$ and thus \cref{lemma: chernoff} yields
    \begin{equation*}
      \begin{aligned}
        \pr{\abs{Z_{X,Y}}\geq \max\set{n^{2/5},(1+30\eps)n^{-3\rho\abs{X}}\abs{Y}}}\hspace{-5cm}\\
        &\leq \pr{\abs{Z_{X,Y}}\geq (1+\eps)\max\set{n^{2/5}/2,(1+27\eps)n^{-3\rho\abs{X}}\abs{Y}}}\\
        &\leq \pr{\abs{Z_{X,Y}}\geq \ex{\abs{Z_{X,Y}}}+\eps^2\max\set{n^{2/5},\ex{\abs{Z_{X,Y}}}}}
        \leq \exp(-n^{3/8}).
      \end{aligned}
    \end{equation*}
    Now, assume that~$\abs{Y}\geq n^{1/2}$ and that exactly one of the sets~$X$ and~$Y$ is a subset of~$U_0\setminus U_1$ while the other is a subset of~$U_1\setminus U_2$.
    Then, again from~\cref{equation: estimate for edge inclusion probability}, we obtain~$\ex{\abs{Z_{X,Y}}}\geq (1-27\eps)n^{-3\rho\abs{X}}\abs{Y}$ and thus \cref{lemma: chernoff} yields
    \begin{equation*}
      \pr{\abs{Z_{X,Y}}\leq (1-30\eps)n^{-3\rho\abs{X}}\abs{Y}}
      \leq \pr{\abs{Z_{X,Y}}\leq (1-\eps)\ex{\abs{Z_{X,Y}}}}
      \leq \exp(-n^{3/8}).
    \end{equation*}
    Since the first part of the proof establishes~$\pr{\abs{Z_{X,Y}}\geq (1+30\eps)n^{-3\rho\abs{X}}\abs{Y}}\leq\exp(-n^{3/8})$, this completes the proof.
  \end{proof}

  \begin{claim}\label{claim: reserve typicality edges}
    Property~\cref{item: reserve typicality edges} holds with probability at least~$1-\exp(-n^{1/4})$.
  \end{claim}
  \begin{proof}
    Note that~\cref{item: reserve typicality edges} holds if for all~$j\in[3]$,~$W\subseteq U_0\setminus V_j$ with~$\abs{W}\in[6]$ and~$u\in W$, we have~$\abs{\cset{v\in N_\cG(W)\cap V_j}{uv\in R}}\leq 2n^{1-3\rho}$.
    For all such~$j$ and~$W$, by~\cref{item: typicality edges}, we have~$\abs{N_\cG(W)\cap V_j}\leq (1+\eps)pn$.
    Thus, employing \cref{claim: reserve general claim} with~$\set{u}$ and~$N_\cG(W)\cap V_j$ playing the roles of~$X$ and~$Y$ together with a union bound completes the proof.
  \end{proof}

  \begin{claim}\label{claim: reserve large enough}
    Property~\cref{item: reserve large enough} holds with probability at least~$1-\exp(-n^{1/4})$.
  \end{claim}
  \begin{proof}
    For all~$e\in E_{\cG-U_1}$, by~\cref{item: typicality regular,lemma: vortex size}, we have
    \begin{equation*}
      \abs{N_{\cH^*}(e)\cap (U_1\setminus U_2)}
      \geq (1- \eps)p^2qn^{1-\rho}- n^{(1-\rho)^2}
      \geq (1- 2\eps)p^2qn^{1-\rho}.
    \end{equation*}
    Thus, employing \cref{claim: reserve general claim} with~$e$ and~$N_{\cH^*}(e)\cap (U_1\setminus U_2)$ playing the roles of~$X$ and~$Y$ together with a union bound completes the proof.
  \end{proof}

  \begin{claim}\label{claim: reserve spread}
    Property~\cref{item: reserve spread} holds with probability at least~$1-\exp(-n^{1/4})$.
  \end{claim}
  \begin{proof}
    For all~$e\in E_{\cG[U_1]}$, by~\cref{item: typicality regular}, we have~$\abs{N_{\cH^*}(e)}\leq(1+\eps)p^2qn$.
    Thus, employing \cref{claim: reserve general claim} with~$e$ and~$N_{\cH^*}(e)$ playing the roles of~$X$ and~$Y$ together with a union bound completes the proof.
  \end{proof}

  \begin{claim}\label{claim: reserve link size}
    Property~\cref{item: reserve link size} holds with probability at least~$1-\exp(-n^{1/4})$.
  \end{claim}
  \begin{proof}
    For all distinct~$j_1,j_2\in[3]$ and~$u\in (U_0\setminus U_1)\cap V_{j_1}$, by~\cref{item: typicality edges,lemma: vortex size}, we have
    \begin{equation*}
      \abs{N_\cG(u)\cap (U_1\setminus U_2)\cap V_{j_2}}
      =(1\pm \eps)pn^{1-\rho}\pm n^{(1-\rho)^2}
      =(1\pm 2\eps)pn^{1-\rho}.
    \end{equation*}
    Thus, employing \cref{claim: reserve general claim} with~$\set{u}$ and~$N_{\cG}(u)\cap (U_1\setminus U_2)\cap V_{j_2}$ playing the roles of~$X$ and~$Y$ together with a union bound completes the proof.
  \end{proof}

  \begin{claim}\label{claim: reserve link degrees}
    Property~\cref{item: reserve link degrees} holds with probability at least~$1-\exp(-n^{1/4})$.
  \end{claim}
  \begin{proof}
    For all~$u\in U_0\setminus U_1$ and~$v\in N_\cG(u)\cap U_1$, by~\cref{item: typicality regular,lemma: vortex size}, we have
    \begin{equation*}
      \abs{N_{\cH^*}(uv)\cap (U_1\setminus U_2)}
      =(1\pm\eps)p^2qn^{1-\rho}\pm n^{(1-\rho)^2}
      =(1\pm2\eps)p^2qn^{1-\rho}.
    \end{equation*}
    Thus, employing \cref{claim: reserve general claim} with~$\set{u}$ and~$N_{\cH^*}(uv)\cap (U_1\setminus U_2)$ playing the roles of~$X$ and~$Y$ together with a union bound completes the proof.
  \end{proof}

  \begin{claim}\label{claim: reserve link strong codegrees}
    Property~\cref{item: reserve link strong codegrees} holds with probability at least~$1-\exp(-n^{1/6})$.
  \end{claim}
  \begin{proof}
    Fix~$u\in U_0\setminus U_1$ and~$v\in N_\cG(u)\cap U_1$ and choose~$j\in[3]$ such that~$v\in V_j$.
    For~$w\in (N_\cG(u)\cap U_1)\setminus\set{v}$, set~$X_w:=\cset{x\in N_{\cH^*}(uv,uw)}{ ux\in R }$.
    Let
    \begin{equation*}
      \begin{gathered}
        W:=\cset{ w\in (N_\cG(u)\cap U_1)\setminus\set{v} }{ \abs{N_{\cH^*}(uv,uw)\cap U_1}>(1+\eps)p^3q^2n^{1-\rho} },\\
        W':=\cset{w\in (N_\cG(u)\cap U_1)\setminus\set{v}}{ \abs{X_w}>(1+\eps^{1/2})p^3q^2n^{1-4\rho} },\\
        W_R:=\cset{w\in W}{uw\in R},\quad
        W_R':=\cset{w\in W'}{uw\in R}.
      \end{gathered}
    \end{equation*}
    By a union bound, it suffices to show that~$\pr{\abs{W_R'}>2\eps n^{1-4\rho}}\leq \exp(-n^{1/5})$.
    We have
    \begin{equation*}
      \pr{\abs{W_R'}>2\eps n^{1-4\rho}}
      \leq \pr{\abs{W_R}>2\eps n^{1-4\rho}}+\pr{W_R'\not\subseteq W_R},
    \end{equation*}
    so it suffices to show that the two probabilities on the right are at most~$\exp(-n^{1/4})$.
    For all~$w\in (N_\cG(u)\cap U_1\cap V_j)\setminus W$ with~$w\neq v$, employing \cref{claim: reserve general claim} with~$\set{u}$ and~$N_{\cH^*}(uv,uw)\cap U_1$ playing the roles of~$X$ and~$Y$ yields~$\pr{w\in W'}\leq \exp(-n^{1/3})$.
    Hence, using a union bound, we obtain~$\pr{W_R'\not\subseteq W_R}\leq \pr{W'\not\subseteq W}\leq\exp(-n^{1/4})$.
    Furthermore, by~\cref{item: strong typicality of triangles}, we have~$\abs{W}\leq \eps n^{1-\rho}$, so employing \cref{claim: reserve general claim} with~$\set{u}$ and~$W$ playing the roles of~$X$ and~$Y$, we obtain~$\pr{\abs{W_R}>2\eps n^{1-4\rho}}\leq \exp(-n^{1/3})$.
  \end{proof}

  \begin{claim}\label{claim: reserve balanced}
    Property~\cref{item: reserve balanced} holds with probability at least~$n^{-4}$.
  \end{claim}
  \begin{proof}
    Consider distinct~$j_1,j_2\in[3]$.
    From \cref{lemma: local limit}, setting~$R'_{j_1,j_2}:=R_{j_1,j_2}\cup R_{j_2,j_1}$, we deduce~$\pr{\abs{R_{j_1,j_2}'}=\ex{\abs{R_{j_1,j_2}'}}}\geq 1/(3n)$.
    Then, due to independence, with probability at least~$n^{-4}$, we have~$\abs{R_{j_1,j_2}'}=\ex{\abs{R_{j_1,j_2}'}}$ for all distinct~$j_1,j_2\in[3]$.
    If this occurs, then for all~$j\in[3]$, due to~\cref{equation: expected reserve size}, we have~$\abs{R\cap E_{\cG-V_j}}=2\floor{pn^{2-4\rho}}+\Delta_j$ and thus~\cref{equation: Delta satisfaction suffices} holds, so then~\cref{item: reserve balanced} is satisfied.

    In more detail, let~$E:=\cset{e\in E_\times\cap E_{\cG[V_{j_1}\cup V_{j_2}]}}{\abs{e\cap U_1}=1}$, for~$e\in E$, let~$X_e$ denote the indicator random variable of the event~$\set{e\in R_{j_1,j_2}'}$, and let~$X:=\sum_{e\in E}X_e$.
    For the variance~$\sigma^2$ of~$X$, using~\cref{equation: size of E_F,equation: estimate for edge inclusion probability}, we obtain~$\sigma^2=\sum_{e\in E}(p_e-p_e^2)=(1\pm 16\eps)2pn^{2-4\rho}$ and hence~$n^{1/2}\leq\sigma\leq n$.
    Thus, \cref{lemma: local limit} yields%
    \begin{equation*}
      \pr{\abs{R_{j_1,j_2}'}=\ex{\abs{R_{j_1,j_2}'}}}
      \geq \frac{1}{\sigma}\paren[\bigg]{\frac{1}{\sqrt{2\pi}}-n^{-1/3}}
      \geq \frac{1}{3n}
    \end{equation*}
    as desired.
  \end{proof}

  \begin{claim}\label{claim: reserve almost same degrees}
    Property~\cref{item: reserve almost same degrees} is satisfied with probability at least~$1-\exp(-n^{1/6})$.
  \end{claim}
  \begin{proof}
    Consider distinct~$j_1,j_2\in[3]$ and let~$u\in V_{j_1}$.
    If~$u\in U_2$, then~$\cset{v\in V_{j_2}}{uv\in R}=\emptyset$, so it suffices to establish~\cref{item: reserve almost same degrees} assuming~$u\notin U_2$.
    If~$u\in U_1$, set~$W_1:=(U_1\setminus U_2)\cap V_{j_1}$ and~$W_2:=(U_0\setminus U_1)\cap V_{j_2}$ and otherwise, set~$W_1:=(U_0\setminus U_1)\cap V_{j_1}$ and~$W_2:=(U_1\setminus U_2)\cap V_{j_2}$. 
    Note that using a union bound, it suffices to show that with probability at least~$1-\exp(-n^{1/5})$, we have
    \begin{equation*}
      \abs{\cset{v\in V_{j_2}}{uv\in R}}=\frac{pn^{2-4\rho}}{\abs{W_1}}\pm 3n^{11/18}.
    \end{equation*}
    Due to~\cref{equation: expected reserve degree}, \cref{lemma: chernoff} yields
    \begin{equation*}
      \begin{aligned}
        \pr[\bigg]{\abs{\cset{ v\in W_{2} }{ uv\in R }}\neq \frac{pn^{2-4\rho}}{\abs{W_{1}}}\pm 3n^{11/18}}\hspace{-5cm}\\
        &\leq \pr{\abs{\cset{ v\in W_{2} }{ uv\in R }}\neq \ex{\abs{\cset{ v\in W_{2} }{ uv\in R }}}\pm n^{11/18}}
        \leq \exp(-n^{1/5}).
      \end{aligned}
    \end{equation*}
    Since~$\abs{\cset{v\in V_{j_2}}{uv\in R}}=\abs{\cset{ v\in W_{2} }{ uv\in R}}$, this completes the proof.
  \end{proof}

  From \cref{claim: reserve typicality edges,claim: reserve almost same degrees,claim: reserve balanced,claim: reserve large enough,claim: reserve link size,claim: reserve link degrees,claim: reserve link strong codegrees,claim: reserve spread}, relying on a union bound, we conclude that with probability at least~$n^{-5}$ and thus with positive probability, the set~$R$ is as desired.
\end{proof}

Now, let~$\cG_1:=\cG\setminus(E_{\cG[U_1]}\cup R)$ and~$\cH_1:=\cH[E_{\cG_1}]$.
As our first step, relying on \cref{lemma: external matching} below, we choose a matching~$M_1\subseteq E_{\cH_1}$ such that the following holds.
\begin{enumerate}[label=\textup{(M$_1$)}]
  \item\label{item: property of M_1} For all~$v\in U_0$, we have~$\abs{\cset{ e\in E_{\cG_1}\setminus V_{M_1} }{ v\in e }}\leq n^{1-10^{-4}}$.
\end{enumerate}

\begin{lemma}\label{lemma: external matching}
  There exists a matching~$M_1\subseteq E_{\cH_1}$ such that~\cref{item: property of M_1} is satisfied.
\end{lemma}

\begin{proof}
  We intend to obtain a matching as desired from \cref{lemma: pseudorandom}.
  Note however, that then a small fraction of uncovered vertices requires a hypergraph that is very close to being vertex-regular.
  In fact,~$\cH_1$ is not sufficiently regular to directly obtain a matching that satisfies~\cref{item: property of M_1} by applying \cref{lemma: pseudorandom}.
  To remedy this, we prepare for our application of \cref{lemma: pseudorandom} by first relying on \cref{lemma: boosting} to choose a more regular subgraph.
  
  Achieving a sufficiently small fraction of uncovered vertices in this approach is the key to ultimately building a matching~$M$ as desired in \cref{lemma: cover down} with only minor disturbances to the much smaller resulting~$\cG'$ and~$\cH'$ there such that the typicality is essentially preserved.
  Relying on \cref{claim: more regular subgraph} below, which is  a consequence of \cref{lemma: boosting}, let~$\cH_1'\subseteq\cH_1$ such that for all~$e\in E_{\cG_1}$, we have~$d_{\cH_1'}(e)=(1\pm 17n^{-1/4})p^2qn/2$.

  \begin{claim}\label{claim: more regular subgraph}
    There exists~$\cH_1'\subseteq\cH_1$ with~$d_{\cH_1'}(e)=(1\pm 17n^{-1/4})p^2qn/2$ for all~$e\in E_{\cG_1}$.
  \end{claim}
  \begin{proof}
    We verify that the conditions necessary for an application of \cref{lemma: boosting} with~$\cG_1,\cH_1,2\eps,\delta/2$ playing the roles of~$\cG,\cH,\eps,\delta$ are satisfied.

    First, let~$j\in[3]$ and~$W\subseteq V_{\cG_1}\setminus V_j$ with~$\abs{W}\in[2]$.
    Since~$(\cG,\cH)$ is~$(p,q,\eps,\delta)$-typical for~$U_0,\ldots,U_\ell$, due to~\cref{item: typicality edges,item: reserve typicality edges}, we have
    \begin{equation*}
        \abs{N_{\cG_1}(W)\cap V_j}
        =\abs{N_{\cG}(W)\cap V_j}\pm \abs{U_1\cap V_j}\pm \abs{(N_{\cG}(W)\setminus N_{\cG\setminus R}(W))\cap V_j}
        =(1\pm 2\eps)p^{\abs{W}}n
    \end{equation*}
    as desired.

    Next, consider~$j\in[3]$ and~$e\in E_{\cG_1-V_j}$.
    Due to~\cref{item: typicality regular,item: reserve typicality edges}, we obtain
    \begin{equation*}
        d_{\cH_1}(e)
        =\abs{N_{(\cH_1)^*}(e)}
        =\abs{N_{\cH^*}(e)}\pm \abs{U_1\cap V_j}\pm \abs{(N_{\cG}(e)\setminus N_{\cG\setminus R}(e))\cap V_j}
        =(1\pm 2\eps)p^2qn.
    \end{equation*}

    Next, let~$j\in[3]$, choose~$\cF_{0,j}$ as in~\cref{item: typicality extendable} and set~$\cF_j:=\cset{F\in\cF_{0,j}}{\abs{F}\leq 6}$.
    Then,~$\cF_j$ is~$n^{-2/3}$-thin in~$V_{\cG_1}\setminus V_j$ and for all nonempty~$E\subseteq E_{\cG_1-V_j}$ with~$\abs{E},\abs{V_E}\leq 6$ and~$V_E\notin \cF_j$, we have
    \begin{equation*}
        \abs{N_{\cH_1^*}(E)}
        \geq \abs{N_{\cH^*}(E)}- \abs{U_1\cap V_j}- \abs{(N_{\cG}(V_E)\setminus N_{\cG\setminus R}(V_E))\cap V_j}
        \geq \frac{\delta n}{2}.
    \end{equation*}

    Finally, recall that by~\cref{item: reserve balanced}, we have~$\abs{E_{\cG_1-V_1}}=\abs{E_{\cG_1-V_2}}=\abs{E_{\cG_1-V_3}}$ and that due to the triangle divisibility of~$\cG$,~\cref{item: typicality almost same degrees,item: reserve almost same degrees}, for all distinct~$j_1,j_2,j_3\in[3]$ and~$u\in V_{j_1}$, if~$u\notin U_1$, we have
    \begin{equation*}
      \begin{aligned}
        \abs{N_{\cG_1}(u)\cap V_{j_2}}
        &=\abs{N_{\cG}(u)\cap V_{j_2}}-\abs{\cset{v\in V_{j_2}}{uv\in R}}\\
        &=\abs{N_{\cG}(u)\cap V_{j_3}}-\abs{\cset{v\in V_{j_3}}{uv\in R}}\pm n^{5/8}
        =\abs{N_{\cG_1}(u)\cap V_{j_3}}\pm n^{2/3}
      \end{aligned}
    \end{equation*}
    and if~$u\in U_1$, then
    \begin{equation*}
      \begin{aligned}
        \abs{N_{\cG_1}(u)\cap V_{j_2}}
        &=\abs{N_{\cG}(u)\cap V_{j_2}}- \abs{N_{\cG}(u)\cap U_1\cap V_{j_2}}-\abs{\cset{v\in V_{j_2}}{uv\in R}}\\
        &=\abs{N_{\cG}(u)\cap V_{j_3}}- \abs{N_{\cG}(u)\cap U_1\cap V_{j_3}}-\abs{\cset{v\in V_{j_3}}{uv\in R}}\pm 2n^{5/8+\eps}\\
        &=\abs{N_{\cG_1}(u)\cap V_{j_3}}\pm n^{2/3}
      \end{aligned}
    \end{equation*}
    as desired.
  \end{proof}

  We now aim to obtain a matching~$M$ as above from \cref{lemma: pseudorandom}.
  To this end, we first define a suitable set~$W$ of functions~$w\colon E_{\cH_1'}\to \set{0,1}$.
  For all~$u\in V_{\cG_1}$, we use~$w_u\colon E_{\cH_1'}\to \set{0,1}$ to denote the indicator function of~$E_u:=\cset{e\in E_{\cH_1'}}{u\in V_e}$.
  Furthermore, we set~$\Delta:=(1+17n^{-1/4})p^2qn/2$ and we define~$W:=\cset{w_u}{u\in V_{\cG_1}}$.
  Note that~$\Delta_2(\cH_1')\leq 1\leq \Delta^{1/2}$ and~$\abs{E_{\cH_1'}}\leq n^3\leq \exp(\Delta^{10^{-6}})$ hold.
  Observe that for all~$u\in V_{\cG_1}$, from~\cref{item: typicality edges,item: reserve typicality edges}, we obtain~$d_{\cG_1}(u)\geq d_{\cG}(u)-\abs{U_1}-\abs{N_{\cG}(u)\setminus N_{(\cG\setminus R)}(u)}\geq pn/2$.
  Consequently, for all~$u\in V_{\cG_1}$, we have
  \begin{equation*}
    \sum_{e\in E_{\cH_1'}}w_u(e)
    =\abs{E_u}
    =\frac{1}{2}\sum_{v\in N_{\cG_1}(u)}d_{(\cH_1')^*}(uv)
    \geq \frac{1}{2}\cdot \frac{pn}{2} \cdot \frac{p^2qn}{3}
    \geq \Delta^{3/2}.
  \end{equation*}
  Thus, we may apply \cref{lemma: pseudorandom} with~$1/2$ and~$\cH_1'$ playing the roles of~$\delta$ and~$\cH$ to obtain a matching~$M\subseteq E_{\cH_1'}\subseteq E_{\cH_1}$ such that for all~$u\in V_{\cG_1}$, we have
  \begin{equation*}
    \begin{aligned}
      \abs{\cset{ e\in E_{\cG_1\setminus V_{M}} }{ u\in e }}\hspace{-3.25cm}\\
      &=d_{\cG_1}(u)-2\abs{E_u\cap M}
      =d_{\cG_1}(u)-2\sum_{e\in M} w_u(e)
      \leq d_{\cG_1}(u)-2(1-\Delta^{-10^{-3}})\frac{\sum_{e\in E_{\cH_1'}} w_u(e)}{\Delta}\\
      &= d_{\cG_1}(u)-(1-\Delta^{-10^{-3}})\frac{\sum_{v\in N_{\cG_1}(u)}d_{(\cH_1')^*}(uv)}{\Delta}
      \leq d_{\cG_1}(u)-(1-\Delta^{-10^{-3}})(1-n^{-1/5})d_{\cG_1}(u)\\
      &\leq n^{1-10^{-4}}
    \end{aligned}
  \end{equation*}
  as desired.
\end{proof}

We may now turn to the second step in our construction.
Let~$\cG_2:=\cG\setminus (E_{\cG[U_1]}\cup V_{M_1})$ and~$\cH_2:=\cH[E_{\cG_2}]$ and, relying on \cref{lemma: external edges} below, let~$M_2\subseteq E_{\cH_2}$ denote a matching such that the following hold.
\begin{enumerate}[label=\textup{(M$_2$\arabic*)}]
  \item\label{item: M_2 covers} $E_{\cG-U_1}\subseteq V_{M_1\cup M_2}$.
  \item\label{item: property of M_2} For all~$v\in U_0\setminus U_1$, we have~$\abs{\cset{ e\in R\cap V_{M_2} }{ v\in e }}\leq n^{1-10^{-4}}$.
\end{enumerate}

\begin{lemma}\label{lemma: external edges}
   There exists a matching~$M_2\subseteq E_{\cH_2}$ such that~\cref{item: M_2 covers,item: property of M_2} are satisfied.
\end{lemma}

\begin{proof}
  Since for all~$e\in E_{\cG-U_1}$, by~\cref{item: reserve large enough}, the set~$N_{\cH[R\cup\set{e}]^*}(e)$ is sufficiently large, we may simply employ the following greedy approach.
  Consider an enumeration~$e_1,\ldots,e_m$ of~$E_{\cG-U_1}\setminus V_{M_1}$ without repetitions.
  For~$i\in[m]$, assuming~$e_i=uv$, inductively set~$f_{i}:=\set{uv,uw_{i},vw_{i}}$ where~$w_{i}$ is an arbitrary vertex in~$N_{\cH[R\cup\set{e_i}]^*}(e_i)\setminus \cset{ w_{j}\in \set{w_{1},\ldots,w_{i-1}} }{ e_j\cap e_i\neq\emptyset  }$.
  Then, set~$M_2:=\set{f_1,\ldots,f_m}$.

  First, note that for all~$i\in[m]$, assuming~$e_i=uv$, by~\cref{item: reserve large enough,item: property of M_1} and relying on~$\rho\leq 10^{-5}$, we have
  \begin{equation*}
    \begin{aligned}
      \abs{N_{\cH[R\cup\set{e_i}]^*}(e_i)}
      \geq n^{1-8\rho}
      &\geq \abs{\cset{ e\in E_{\cG-U_1}\setminus V_{M_1} }{ u\in e }}+\abs{\cset{ e\in E_{\cG-U_1}\setminus V_{M_1} }{ v\in e }}\\
      &\geq \abs{\cset{ e\in E_{\cG-U_1}\setminus V_{M_1} }{ e\cap e_i\neq\emptyset }}
    \end{aligned}
  \end{equation*}
  and thus~$N_{\cH[R\cup\set{e_i}]^*}(e_i)\setminus \cset{ w_{j}\in \set{w_{1},\ldots,w_{i-1}} }{ e_j\cap e_i\neq\emptyset  }\neq\emptyset$, so~$M_2$ is a well-defined set of edges of~$\cH$.
  Furthermore, for all distinct~$f_{i},f_j\in M_2$, we have~$e_i\cap e_j=\emptyset$ or~$w_i\neq w_j$ and hence~$f_i\cap f_j=\emptyset$.
  This shows that~$M_2$ is a matching.
  Since by construction we have~$M_2\subseteq E_{\cH_2}$ and~$E_{\cG-U_1}\subseteq V_{M_1\cup M_2}$, to complete the proof, it suffices to show that~\cref{item: property of M_2} is satisfied.

  Consider~$v\in U_0\setminus U_1$.
  Note that for all~$f\in M_2$, we have~$\abs{\cset{e\in f\cap R}{v\in e}}\leq 1$, so it suffices to show that~$\abs{\cset{f\in M_2}{ v\in V_f }}\leq n^{1-10^{-4}}$.
  Observe that for~$f_i\in M_2$, since~$w_i\in U_1$, we have~$v\in V_{f_i}$ if and only if~$v\in e_i$, so it suffices to obtain~$\abs{\cset{ e\in E_{\cG-U_1}\setminus V_{M_1} }{ v\in e }}\leq n^{1-10^{-4}}$.
  Due to~$\cG-U_1\subseteq \cG_1$, this is a consequence of~\cref{item: property of M_1}.
\end{proof}

Turning to the third and final step of our construction, we set~$\cG_3:=\cG\setminus (E_{\cG[U_2]}\cup V_{M_1\cup M_2})$ and~$\cH_3:=\cH[E_{\cG_3}]$ and, relying on \cref{lemma: crossing edges} below, we choose a matching~$M_3\subseteq E_{\cH_3}$ such that the following hold.
\begin{enumerate}[label=\textup{(M$_3$\arabic*)}]
  \item\label{item: M_3 covers} $E_{\cG_3\setminus \cG[U_1]}\subseteq V_{M_3}$.
  \item\label{item: property of M_3} For all~$v\in U_{1}$ and~$k'\in\set{1,2}$, we have~$\abs{(N_{\cG}(v)\setminus N_{\cG\setminus V_{M_3}}(v))\cap U_{k'}}\leq n^{(1-\rho)^{k'}-6\lambda/7}$.
\end{enumerate}

\begin{lemma}\label{lemma: crossing edges}
  There exists a matching~$M_3\subseteq E_{\cH_3}$ such that~\cref{item: M_3 covers,item: property of M_3} are satisfied.
\end{lemma}

\begin{proof}
  For all~$u\in U_0\setminus U_1$, consider the graph~$\cL_u$ with vertex set~$V_u:=N_{\cG_3}(u)$ and edge set~$\cset{ vw\subseteq V_u }{ uvw\in E_{\cH_3^*} }$.
  For all~$u\in U_0\setminus U_1$, relying on~\cref{item: reserve link size,item: reserve link degrees,item: reserve link strong codegrees} to apply \cref{lemma: robust perfect matching}, we construct a suitably well-distributed perfect matching~$M_u\subseteq E_{\cL_{u}}$ such that all these matchings are disjoint.
  Then,
  \begin{equation*}
    M_3:=\bigcup_{u\in U_0\setminus U_1}\cset{ \set{uv, vw, wu} }{ vw\in M_u }\subseteq E_{\cH_3}
  \end{equation*}
  is a matching that satisfies~\cref{item: M_3 covers}, and that~\cref{item: property of M_3} holds follows from the well-distributedness. 
  This overall approach is similar to~\cite[Section~10.3]{kwan_sah_sawhney_simkin:2024} and the outline given in~\cite[Section~8]{kwan_sah_sawhney_simkin:2023}, and below we also employ a similar sparsification approach to obtain such disjoint matchings.

  In detail, we argue as follows.
  First, we show that for all~$j_3\in[3]$ and~$u\in (U_0\setminus U_1)\cap V_{j_3}$, the graph~$\cL_u$ is a~$(pq,\eps^{1/4})$-pseudorandom balanced bipartite graph.

  To this end, consider distinct~$j_1,j_2\in[3]\setminus\set{j_3}$, for~$j\in[2]$, set~$W_j:=V_u\cap V_{j_j}$, and observe that since~$\cG$ is triangle-divisible, we have~$n_u:=\abs{W_1}=\abs{N_{\cG\setminus V_{M_1\cup M_2}}(u)\cap V_{j_1}}=\abs{N_{\cG\setminus V_{M_1\cup M_2}}(u)\cap V_{j_2}}=\abs{W_2}$.
  We proceed by estimating~$n_u$.
  Note that
  \begin{equation*}
    \cset{v\in U_1\cap V_{j_1}}{uv\in R}\setminus \cset{v\in U_1}{ uv\in R\cap V_{M_2} }
    \subseteq W_1
  \end{equation*}
  and
  \begin{equation*}
    W_1\subseteq \cset{v\in U_1\cap V_{j_1}}{uv\in R}\cup \cset{v\in U_1}{uv\in E_{\cG_1\setminus V_{M_1}}}.
  \end{equation*}
  Due to~\cref{item: reserve link size}, we have%
  \begin{equation*}
    \abs{\cset{v\in U_1\cap V_{j_1}}{uv\in R}}
    =(1\pm \eps^{1/2})pn^{1-4\rho}
  \end{equation*}
  and by~\cref{item: property of M_1,item: property of M_2}, we have
  \begin{equation}\label{equation: both matching properties}
    \abs{\cset{ w\in U_1 }{ uw\in E_{\cG_1\setminus V_{M_1}} }}\leq n^{1-10^{-4}}\qtand 
    \abs{\cset{ w\in U_1 }{ uw\in R\cap V_{M_2} }}\leq n^{1-10^{-4}},
  \end{equation}
  so from the above inclusions, using~$\rho\leq 10^{-5}$, we obtain
  \begin{equation}\label{equation: size of V_u}
    n_u
    =\abs{W_1}=(1\pm \eps^{1/2})pn^{1-4\rho}\pm n^{1-10^{-4}}
    =(1\pm \eps^{1/3})pn^{1-4\rho}.
  \end{equation}

  Next, we consider~$v\in V_u$ and estimate~$d_{\cL_u}(v)$.
  Similarly as above, we have
  \begin{equation*}
    \cset{ w\in N_{\cH^*}(uv) }{ uw\in R }
    \setminus \cset{ w\in U_1 }{ uw\in R\cap V_{M_2} }
    \subseteq N_{\cL_u}(v)
  \end{equation*}
  and
  \begin{equation*}
    N_{\cL_u}(v)
    \subseteq \cset{ w\in N_{\cH^*}(uv) }{ uw\in R }\cup \cset{ w\in U_1 }{ uw\in E_{\cG_1\setminus V_{M_1}} }.
  \end{equation*}
  Due to~\cref{item: reserve link degrees}, we have
  \begin{equation*}
    \abs{\cset{ w\in N_{\cH^*}(uv) }{ uw\in R }}
    =(1\pm \eps^{1/2})p^2 qn^{1-4\rho},
  \end{equation*}
  so again by~\cref{equation: both matching properties}, from the above inclusions, again using~$\rho\leq 10^{-5}$, we obtain
  \begin{equation*}
    d_{\cL_u}(v)
    =(1\pm \eps^{1/2})p^2qn^{1-4\rho}\pm n^{1-10^{-4}}
    =(1\pm \eps^{1/3})p^2qn^{1-4\rho}.
  \end{equation*}
  Combining this with~\cref{equation: size of V_u}, we obtain~$d_{\cL_u}(v)=(1\pm \eps^{1/4})pqn_u$ as desired.

  Next, consider~$v\in V_u$.
  Again similarly as above, for all~$w\in V_u\setminus\set{v}$, we have
  \begin{equation*}
    \cset{x\in N_{\cH^*}(uv,uw)}{ ux\in R }\setminus\cset{x\in U_1}{ux\in R\cap V_{M_2}}
    \subseteq N_{\cL_u}(vw)
  \end{equation*}
  and
  \begin{equation*}
    N_{\cL_u}(vw)
    \subseteq\cset{ x\in N_{\cH^*}(uv,uw) }{ ux\in R }\cup\cset{ x\in U_1 }{ ux\in E_{\cG_1\setminus V_{M_1}} }.
  \end{equation*}
  Thus, again by~\cref{equation: both matching properties}, for all~$w\in V_u\setminus\set{v}$, setting~$X_w:=\cset{x\in N_{\cH^*}(uv,uw)}{ ux\in R }$, we obtain
  \begin{equation}\label{equation: codegree deviation}
    d_{\cL_u}(vw)=\abs{X_w}\pm n^{1-10^{-4}}.
  \end{equation}
  If~$\abs{X_w}\leq (1+\eps^{1/2})p^3q^2n^{1-4\rho}$, then similarly as above~\cref{equation: codegree deviation} together with~\cref{equation: size of V_u} yields~$d_{\cL_u}(vw)\leq (1+\eps^{1/4})(pq)^2n_u$.
  Consequently, for all~$v\in V_u$, we have
  \begin{equation*}
    \begin{aligned}
      \cset{ w\in V_u\setminus\set{v} }{ d_{\cL_u}(vw)>(1+\eps^{1/4})(pq)^2n_u }\hspace{-7cm}\\
      &\subseteq \cset{ w\in V_u\setminus\set{v} }{ uw\in R\stand d_{\cL_u}(vw)>(1+\eps^{1/4})(pq)^2n_u }\\&\hphantom{\subseteq}\mathrel{}\quad\cup \cset{ w\in U_1 }{uw\in E_{\cG_1\setminus V_{M_1}}}\\
      &\subseteq \cset{ w\in V_u\setminus\set{v}  }{ uw\in R\stand\abs{X_w}>(1+\eps^{1/2})p^3q^2n^{1-4\rho} }\cup \cset{ w\in U_1 }{uw\in E_{\cG_1\setminus V_{M_1}}}.
    \end{aligned}
  \end{equation*}
  Due to~\cref{item: reserve link strong codegrees} and the first inequality in~\cref{equation: both matching properties}, this, again similarly as above, yields
  \begin{equation*}
    \abs{\cset{ w\in V_u\setminus\set{v} }{ d_{\cL_u}(vw)>(1+\eps^{1/4})(pq)^2n_u }}
    \leq 2\eps n^{1-4\rho}+n^{1-10^{-4}}
    \leq 3\eps n^{1-4\rho}.
  \end{equation*}
  Combining this with~\cref{equation: size of V_u}, we conclude that
  \begin{equation*}
    \abs{\cset{ w\in V_u\setminus\set{v} }{ d_{\cL_u}(v,w)>(1+\eps^{1/4})(pq)^2n_u }}
    \leq \eps^{1/4} n_u.
  \end{equation*}
  Thus,~$\cL_u$ is indeed~$(pq,\eps^{1/4})$-pseudorandom.

  Recall that our goal is to find a suitable perfect matching~$M_u\subseteq E_{\cL_u}$ for all~$u\in U_0\setminus U_1$ such that all these matchings are disjoint.
  To facilitate this, for~$u\in U_0\setminus U_1$, we consider an independent random sparsification~$\cL_u'$ of~$\cL_u$ where we retain every edge independently with probability~$n_u^\rho/(pqn_u)$.
  Then, we consider the subgraph~$\cL_u^-\subseteq\cL_u'$ with vertex set~$V_u$ and edge set~$\cset{e\in E_{\cL_u'}}{ e\in E_{\cL_v'}\stforsome v\neq u }$ and the subgraph~$\cL_u'':=\cL_u'\setminus \cL_u^-\subseteq\cL_u'$ with the goal of obtaining a matching~$M_u\subseteq E_{\cL_u''}$ as desired from \cref{lemma: robust perfect matching}.

  Note that it suffices to show that with probability at least~$1/2$, our sparsifications yield outcomes such that for~$\cL':=\bigcup_{u\in U_0\setminus U_1}\cL_u'$, the following hold.
  \begin{enumerate}[label=\textup{(S\arabic*)}]
    \item\label{item: sparsification removal} For all~$u\in U_0\setminus U_1$ and~$v\in V_u$, we have~$d_{\cL_u^-}(v)\leq n_u^\rho/8$.
    \item\label{item: sparsification degrees} For all~$v\in V_{\cL'}$ and~$k'\in\set{1,2}$, we have~$\abs{N_{\cL'}(v)\cap U_{k'}}\leq n^{(1-\rho)^{k'}-6\lambda/7}$.
  \end{enumerate}
  First, let us turn to~\cref{item: sparsification removal}.
  
  Let~$u\in U_0\setminus U_1$ and~$v\in V_u$.
  Note that for all~$e\in E_{\cG[U_1]}$, due to~\cref{item: reserve spread,item: property of M_1}, we have
  \begin{equation}\label{equation: triangles on edge bound}
    \abs{N_{\cH[E_{\cG_2}\cup\set{e}]^*}(e)\cap (U_0\setminus U_1)}\leq 2n^{1-10^{-4}}+2n^{1-6\rho}\leq 3n^{1-6\rho}.
  \end{equation}
  Thus, by Markov's inequality and~\cref{equation: size of V_u}, for all~$w\in N_{\cL_u}(v)$, we have
  \begin{equation*}
    \begin{aligned}
      \pr{vw\in E_{\cL_u^-}}
      &=\pr{vw\in E_{\cL_u'}}\pr{\abs{ \cset{ x\in (U_0\setminus U_1)\setminus\set{u} }{ vw\in E_{\cL_x'} } }\geq 1}\\
      &\leq \frac{n_u^\rho}{pq n_u}\ex{\abs{ \cset{ x\in U_0\setminus U_1 }{ vw\in E_{\cL_x'} } }}\\
      &= \frac{n_u^\rho}{pq n_u}\ex{\abs{ \cset{ x\in (N_{\cH[E_{\cG_2}\cup\set{vw}]^*}(vw)\cap (U_0\setminus U_1)) }{ vw\in E_{\cL_x'} } }}\\
      &\leq \frac{4n^{1-6\rho}}{p^3 q^2 n^{(1-2\rho)(1-4\rho)}n_u}
      \leq \frac{1}{n_u}.
    \end{aligned}
  \end{equation*}
  Thus, we obtain~$\ex{d_{\cL_u^-}(v)}\leq 1$, so \cref{lemma: chernoff} together with~\cref{equation: size of V_u} yields~$\pr{d_{\cL_u^-}(v)\geq n_u^\rho/8}\leq \exp(-n^{\rho/2})$, which, as we will see below, is sufficiently small to complete the proof using a union bound, so let us now turn to~\cref{item: sparsification degrees}.

  Let~$j\in[3]$,~$v\in U_{1}\setminus V_j$ and~$k'\in\set{1,2}$.
  Similarly as above, using Markov's inequality,~\cref{equation: triangles on edge bound,equation: size of V_u}, for all~$w\in N_{\cG}(v)\cap U_{k'}\cap V_j$, we have
  \begin{equation*}
    \begin{aligned}
      \pr{vw\in E_{\cL'}}
      &=\pr{\abs{ \cset{ x\in U_0\setminus U_1 }{ vw\in E_{\cL_x'} } }\geq 1}
      \leq \ex{\abs{ \cset{ x\in U_0\setminus U_1 }{ vw\in E_{\cL_x'} } }}\\
      &= \ex{\abs{ \cset{ x\in (N_{\cH[E_{\cG_2}\cup\set{vw}]^*}(vw)\cap (U_0\setminus U_1)) }{ vw\in E_{\cL_x'} } }}
      \leq \frac{4}{p^2qn^{\rho}}
      \leq \frac{4}{p^2qn^{\lambda}}.
    \end{aligned}
  \end{equation*}
  Thus, for all~$v\in V_{\cL'}$, relying on~\cref{item: typicality edges}, \cref{lemma: chernoff} yields
  \begin{equation*}
    \pr{\abs{N_{\cL'}(v)\cap U_{k'}}\geq n^{(1-\rho)^{k'}-6\lambda/7}}\leq \exp(-n^{\lambda/8}).
  \end{equation*}
  A union bound completes the proof.
\end{proof}

Since we have~$E_{\cG_3}\cap V_{M_1}\subseteq E_{\cG_2}\cap V_{M_1}=\emptyset$ and~$E_{\cG_3}\cap V_{M_2}=\emptyset$ by construction, the edge set~$M:=M_1\cup M_2\cup M_3\subseteq E_\cH$ is a matching and by construction of~$M_1$,~$M_2$,~$M_3$, we have~$E_{\cG\setminus\cG[U_1]}\subseteq V_M$, so it remains to show that for~$\cG':=\cG[U_1]\setminus V_{M}$ and~$\cH':=\cH[E_{\cG'}]$, the pair~$(\cG',\cH')$ is~$(p,q,3\eps,\delta/3)$-typical for~$U_1,\ldots,U_\ell$.

\begin{lemma}\label{lemma: is again typical}
  The pair~$(\cG',\cH')$ is~$(p,q,3\eps,\delta/3)$-typical for~$U_1,\ldots,U_\ell$.
\end{lemma}

\begin{proof}
  Let~$n_1:=\floor{n^{1-\rho}}$,~$k\in[2;\ell]$ and~$j\in[3]$.
  To see that~\cref{item: typicality edges} with~$\cG',3\eps$ playing the roles of~$\cG,\eps$ holds, note that due to~\cref{item: property of M_3} and due to the fact that~$\cG'[U_2]=\cG[U_2]$ holds, for all~$W\subseteq U_{k-1}\setminus V_j$ with~$\abs{W}\in[2]$ and~$k'\in\set{k-1,k}$, we have
  \begin{equation*}
    \abs{(N_\cG(W)\setminus N_{\cG'}(W))\cap U_{k'}\cap V_j}\leq 2 n^{(1-\rho)^{k'}-6\lambda/7}
  \end{equation*}
  and therefore
  \begin{equation*}
    \begin{aligned}
      \abs{N_\cG'(W)\cap U_{k'}\cap V_j}
      &=\abs{N_\cG(W)\cap U_{k'}\cap V_j}\pm 2 n^{(1-\rho)^{k'}-6\lambda/7}
      =(1\pm 2\eps)p^{\abs{W}}n^{(1-\rho)^{k'}}\\
      &=(1\pm 3\eps)p^{\abs{W}}n_1^{(1-\rho)^{k'-1}}.
    \end{aligned}
  \end{equation*}
  Similarly, to see that~\cref{item: typicality regular} with~$\cG',\cH',3\eps$ playing the roles of~$\cG,\cH,\eps$ holds, note that for all~$e\in E_{\cG'[U_{k-1}]-V_j}$ and~$k'\in\set{k-1,k}$, we have
  \begin{equation*}
    \abs{(N_{\cH^*}(e)\setminus N_{(\cH')^*}(e))\cap U_{k'}\cap V_j}\leq 2 n^{(1-\rho)^{k'}-6\lambda/7}
  \end{equation*}
  and therefore
  \begin{equation*}
    \begin{aligned}
      \abs{N_{(\cH')^*}(e)\cap U_{k'}\cap V_j}
      &=\abs{N_{\cH^*}(e)\cap U_{k'}\cap V_j}\pm 2 n^{(1-\rho)^{k'}-6\lambda/7}
      =(1\pm 2\eps)p^{2}qn^{(1-\rho)^{k'}}\\
      &=(1\pm 3\eps)p^{2}qn_1^{(1-\rho)^{k'-1}}.
    \end{aligned}
  \end{equation*}
  Further, to see that~\cref{item: typicality extendable} with~$\cG',\cH',\delta/3$ playing the roles of~$\cG,\cH,\delta$ holds, note that~$\cF_{k-1,j}$ is~$n_1^{-3(1-\rho)^{k-2}/4}$-thin in~$V_{\cG'[U_{k-1}]-V_j}$ and that again similarly as above, for all nonempty~$E\subseteq E_{\cG'[U_{k-1}]-V_j}$ with~$\abs{E},\abs{V_E}\leq 6$ and~$V_E\notin\cF_{k-1,j}$ and~$k'\in\set{k-1,k}$, we have
  \begin{equation*}
    \abs{(N_{\cH^*}(E)\setminus N_{(\cH')^*}(E))\cap U_{k'}}
    \leq 6n^{(1-\rho)^{k'}-6\lambda/7}
  \end{equation*}
  and therefore
  \begin{equation*}
    \begin{aligned}
      \abs{N_{(\cH')^*}(E)\cap U_{k'}}
      &=\abs{N_{\cH^*}(E)\cap U_{k'}}\pm 6n^{(1-\rho)^{k'}-6\lambda/7}
      \geq \frac{\delta}{2}n^{(1-\rho)^{k'}}
      \geq \frac{\delta}{3}n_1^{(1-\rho)^{k'-1}}.
    \end{aligned}
  \end{equation*}
  Next, note that for all~$uv\in E_{\cG[U_{k-1}]}$, we have
  \begin{equation*}
    \begin{aligned}
      \abs{\cset{w\in U_k\setminus\set{u,v}}{\abs{N_{(\cH')^*}(uv,uw)\cap U_k}>(1+3\eps)p^3q^2n_1^{(1-\rho)^{k-1}}}}\hspace{-10.5cm}\\
      &\leq \abs{\cset{w\in U_k\setminus\set{u,v}}{\abs{N_{\cH^*}(uv,uw)\cap U_k}>(1+\eps)p^3q^2n^{(1-\rho)^k}}}
      \leq \eps n^{(1-\rho)^k}
      \leq 2\eps n_1^{(1-\rho)^{k-1}}.
    \end{aligned}
  \end{equation*}
  Finally, note that for all~$v\in U_{k}\cap V_j$ and distinct~$j_1,j_2\in[3]\setminus\set{j}$, due to~$\cG'[U_2]=\cG[U_2]$, we have
  \begin{equation*}
    \begin{aligned}
      \abs{\abs{N_{\cG'}(v)\cap U_k\cap V_{j_1}}-\abs{N_{\cG'}(v)\cap U_k\cap V_{j_2}}}
      &=\abs{\abs{N_{\cG}(v)\cap U_k\cap V_{j_1}}-\abs{N_{\cG}(v)\cap U_k\cap V_{j_2}}}\\
      &\leq n^{3(1-\rho)^k/5+\eps}
      \leq n_1^{3(1-\rho)^{k-1}/5+3\eps},
    \end{aligned}
  \end{equation*}
  which completes the proof.
\end{proof}

\begin{proof}[Proof of \cref{lemma: cover down}]
  Considering our construction of the matching~$M$ in this section, this is an immediate consequence of \cref{lemma: is again typical}.
\end{proof}

\subsection{Proof of~\texorpdfstring{\cref{theorem: pseudorandom triangle decomposition}}{Theorem~1.4}}\label{section: proof pseudorandom triangle decomposition}

In this section, we assemble the parts presented in \cref{section: vortex,section: absorber,section: cover down} to obtain a proof of \cref{theorem: pseudorandom triangle decomposition} as outlined in the beginning of \cref{section: triangle decompositions}.

\begin{proof}[Proof of \cref{theorem: pseudorandom triangle decomposition}]
  Let~$\delta,p,q\in(0,1]$,~$\lambda\in (0,10^{-7})$ and~$\rho:=10^{-6}$ and choose~$\ell\geq 1$ such that~$50\lambda\leq 50(1-\rho)^\ell\leq 1/16$, suppose that~$\eps>0$ is sufficiently small in terms of~$\delta,p,q,\ell$ and that~$n\geq 1$ is sufficiently large in terms of~$\eps$ and~$\lambda$.
  Suppose that~$\cG$ is a triangle-divisible equitable tripartite graph with tripartition~$V_1,V_2,V_3$ and~$\floor{\abs{V_\cG}/3}=n$ and that~$\cH$ is a triangle graph for~$\cG$ such that~$(\cG,\cH)$ is~$(p,q,\eps,\delta)$-pseudorandom.

  First, relying on \cref{lemma: vortex existence}, let~$U_0,\ldots,U_\ell$ denote a~$(\rho,\ell)$-vortex in~$\cG$ such that~$(\cG,\cH)$ is~$(p,q,3\eps,\delta/2)$-typical for~$U_0,\ldots,U_\ell$.
  Let~$\cA_1'$ with tripartition~$W_{1}',W_{2}',W_{3}'$ denote a tripartite graph~$\cA$ with tripartition~$V_1,V_2,V_3$ as in \cref{lemma: path cover exists} with~$\cG[U_\ell]$ and~$V_1\cap U_\ell,V_2\cap U_\ell,V_3\cap U_\ell$ playing the roles of~$\cG$ and~$U_1,U_2,U_3$.
  Furthermore, let~$\cA_2'$ denote a tripartite graph~$\cA$ as in \cref{lemma: union absorber exists} with~$\cA_1'\cup\cG[U_\ell]$ and~$W_{1}',W_{2}',W_{3}'$  playing the roles of~$\cG$ and~$U_1,U_2,U_3$ and let~$\cB$ denote a triangle graph for~$\cA_2'\cup \cA_1'\cup\cG[U_\ell]$ as also provided by \cref{lemma: union absorber exists} in this setting.
  We now aim to find an \emph{embedding}~$\iota$ of~$\cA':=\cA_2'\cup \cA_1'$ into~$\cG$, that is an injection~$\iota\colon V_{\cA'}\to V_\cG$ with~$\iota(e)\in E_{\cG}$ for all~$e\in E_{\cA'}$, such that the following hold.
  \begin{enumerate}[label=\textup{(I\arabic*)}]
    \item\label{item: iota range} $\iota(V_{\cA'})\subseteq (U_0\setminus U_1)\cup U_\ell$.
    \item\label{item: iota on U_ell} $\iota\restr_{U_\ell}=\id_{U_\ell}$.
    \item\label{item: iota on triangles} $\iota(e)\in E_{\cH^*}$ for all~$e\in E_{\cB^*}$.
  \end{enumerate}

  To this end, first observe that
  \begin{equation}\label{equation: size of absorber}
    \abs{V_{\cA'}}=\abs{V_{\cA_2'}}\leq 36\abs{V_{\cA_1'}}^9\leq 10^{7}\abs{U_\ell}^{36}\leq n^{50(1-\rho)^\ell}\leq n^{1/16}.
  \end{equation}
  Thus, since for all~$v\in V_{\cA_1'}\setminus U_\ell$, we have~$d_{\cA_1'}(v)\leq 2$ while for all~$j\in[3]$ and~$u,v\in V_{\cG-V_j}$, due to the~$(p,q,\eps,\delta)$-pseudorandomness of~$(\cG,\cH)$, we have~$\abs{(N_\cG(uv)\setminus U_1)\cap V_j}\geq p^{2}n/2-n^{1-\rho}\geq  n^{1/2}$, we may simply define an embedding~$\iota_1$ of~$\cA_1'$ into~$\cG$ inductively vertex by vertex in an arbitrary order such that~\cref{item: iota range,item: iota on U_ell} hold with~$\iota_1$ playing the role of~$\iota$ and such that~$\iota_1(W_{j}')\subseteq V_j$ for all~$j\in[3]$.

  Next, by choice of~$\cA_2'$, there exists an ordering~$v_1,\ldots,v_{m}$ as in \cref{lemma: union absorber exists}~\cref{item: union absorber ordering} with~$\cA_2'$ and~$\cA_1'\cup\cG[U_\ell]$ playing the roles of~$\cA$ and~$\cG$.
  Then, again since due to the~$(p,q,\eps,\delta)$-pseudorandomness of~$(\cG,\cH)$, for all~$j\in[3]$,~$\cF_j$ as in~\cref{item: pseudorandom extendable} and nonempty~$E\subseteq E_{\cG-V_j}$ with~$\abs{E},\abs{V_E}\leq 8$ and~$V_E\notin \cF_j$, we have~$\abs{(N_{\cH^*}(E)\cap V_j)\setminus U_1}\geq \delta n-n^{1-\rho}\geq \delta n/2$, we may find an embedding~$\iota$ of~$\cA_2'$ into~$\cG$ that extends~$\iota_1$ in the sense that~$\iota\restr_{V_{\cA_1'}}=\iota_1$ as follows.
  We simply define the embedding inductively vertex by vertex using the order given by~$v_1,\ldots,v_{m}$ such that~$\iota$ is an embedding of~$\cA'$ into~$\cG$ as desired while, relying on~\cref{equation: size of absorber} and the fact that for all~$j\in[3]$, the set~$\cF_j$ is~$n^{-3/4}$-thin in~$V_{\cG-V_j}$, ensuring that for all~$W\subseteq V_{\cA'}$ with~$\abs{W}\leq 8$ and~$\abs{W\cap V_{\cA_1'}}\leq 2$, we have~$\iota(W)\notin \cF_1\cup\cF_2\cup\cF_3$.
  Let~$\cA$ denote the graph with vertex set~$\iota(V_{\cA'})$ and edge set~$\cset{ \iota(e) }{ e\in E_{\cA'} }$.
  Observe that by choice of~$\cA_1'$,~$\cA_2'$, and~$\cB$, for all triangle-divisible~$\cG'\subseteq\cG[U_\ell]$, the hypergraph~$\cH[E_{\cA\cup\cG'}]$ admits a perfect matching.
  Thus, it suffices to show that for~$\cG_0:=\cG\setminus\cA$ and~$\cH_0:=\cH[E_{\cG_0}]$, there exists a matching~$M\subseteq E_{\cH_0}$ with~$E_{\cG_0\setminus \cG_0[U_\ell]}\subseteq V_M$. %
  
  To this end, we first observe that~$(\cG_0,\cH_0)$ is~$(p,q,4\eps,\delta/3)$-typical for~$U_0,\ldots,U_\ell$.
  To see this, consider~$k\in[\ell]$ and~$j\in[3]$.
  Since~$(\cG,\cH)$ is~$(p,q,3\eps,\delta/2)$-typical for~$U_0,\ldots,U_\ell$, if~$k=1$, then~\cref{item: typicality edges,item: typicality regular,item: typicality extendable} with~$\cG_0,4\eps,\delta/3$ playing the roles of~$\cG,\eps,\delta$ hold due to~\cref{equation: size of absorber}, and if~$k\geq 2$, then~\cref{item: typicality edges,item: typicality regular,item: typicality extendable} even with~$\cG_0,3\eps,\delta/2$ playing the roles of~$\cG,\eps,\delta$ hold due to~\cref{item: iota range} since~$U_\ell$ is an independent set in~$\cA'$.
  Furthermore,~\cref{item: strong typicality of triangles} with any spanning subgraph~$\cG'$ of~$\cG$,~$\cH[E_{\cG'}]$,~$3\eps$ playing the roles of~$\cG$,~$\cH$,~$\eps$ holds.
  Finally, note that~\cref{item: typicality almost same degrees} holds as a consequence of~\cref{item: iota range} and the fact that~$U_\ell$ is an independent set in~$\cA'$.
  Thus,~$(\cG_0,\cH_0)$ is indeed~$(p,q,4\eps,\delta/3)$-typical for~$U_0,\ldots,U_\ell$.

  Since we assume that~$\eps$ is sufficiently small in terms of~$\ell$ and since~$\cA$ and therefore~$\cG_0$ is triangle-divisible, we may iteratively apply \cref{lemma: cover down} to obtain matchings~$M_0,\ldots,M_{\ell-1}\subseteq E_{\cH_0}$ such that for all~$i\in[0;\ell-1]$, we have~$M_{i}\subseteq E_{\cH_i}$ and~$E_{\cG_{i}\setminus\cG_i[U_{i+1}]}\subseteq V_{M_{i}}$ where~$\cG_i:=\cG_{i-1}[U_i]\setminus V_{M_{i-1}}$ and~$\cH_i:=\cH_{i-1}[E_{\cG_i}]$ if~$i\geq 1$.
  In particular, these matchings are disjoint, and for~$M:=\bigcup_{i\in[0;\ell-1]} M_i$, we have~$E_{\cG_0\setminus \cG_0[U_\ell]}\subseteq V_M$, so~$M$ is a matching as desired.
\end{proof}

\section{Concluding remarks}\label{section: concluding remarks}

It would be interesting to investigate whether our translation to the decomposition setting can be refined to provide a more natural or more general pseudorandomness version of \cref{theorem: random trees} beyond \cref{theorem: pseudorandom transversal trees}.
Perhaps this could be achieved using a more sophisticated seed construction, possibly in combination with more general or flexible decomposition theorems that respect more encoded structure similar to those in~\cite{kwan_sah_sawhney_simkin:2023,kwan_sah_sawhney_simkin:2024,delcourt_henderson_lesgourgues_postle:2025}.
More concretely, for example, our seed extension construction using triangle decompositions is set up in such a way that when we extend our star-like transversal seed, the height of the trees increases by at most one, and it might be an interesting or useful further direction to adjust the seed structure and to employ decomposition statements that allow a more flexible extension step.

\subsection*{Acknowledgement} We thank Lisa Sauermann for bringing the problem to our attention.%
\subsection*{Declaration of AI use}

OpenAI's ChatGPT (GPT-5.6) provided us with references to the papers~\cite{keevash:2019,andren_casselgren_carl_markstrom:2019,jain_pham:2024,keevash:2022} and specifically pointed us to~\cite[Theorem~7.6]{keevash:2018} and~\cite[Theorem~7.4]{keevash:2019} when explicitly asked about literature on existence results about triangle decompositions in tripartite graphs.
Furthermore, the models GPT-6, GPT-6.2, and GPT-6.2 Astra were used for linguistic proofreading and to identify potential mathematical errors.

All original mathematical ideas, constructions, and arguments presented in this paper, as well as all mathematical corrections made during proofreading, are due solely to the author.
The author takes full responsibility for the exposition and the mathematical correctness of the presented content.


\begin{thebibliography}{10}

\bibitem{aharoni_berger:2006}
R.~Aharoni and E.~Berger, \emph{The intersection of a matroid and a simplicial complex}, Trans. Amer. Math. Soc. \textbf{358} (2006), 4895--4917.

\bibitem{aharoni_berger_guo_kotlar:2025}
R.~Aharoni, E.~Berger, H.~Guo, and D.~Kotlar, \emph{Coloring, list coloring, and fractional coloring in intersections of matroids}, Combinatorica \textbf{45} (2025), Paper No. 46, 36.

\bibitem{andren_casselgren_carl_markstrom:2019}
L.~J. Andr\'{e}n, C.~J. Casselgren, and K.~Markstr\"{o}m, \emph{Restricted completion of sparse partial {L}atin squares}, Combin. Probab. Comput. \textbf{28} (2019), 675--695.

\bibitem{arndt_moseley_pruhs_swamy_zlatin:2026}
S.~Arndt, B.~Moseley, K.~Pruhs, C.~Swamy, and M.~Zlatin, \emph{Approximation algorithms for matroid-intersection coloring with applications to {R}ota's basis conjecture}, arXiv:2604.03735.

\bibitem{barber_glock_kuehn_lo_montgomery_osthus:2020}
B.~Barber, S.~Glock, D.~K\"{u}hn, A.~Lo, R.~Montgomery, and D.~Osthus, \emph{Minimalist designs}, Random Structures Algorithms \textbf{57} (2020), 47--63.

\bibitem{barber_kuehn_lo_osthus:2016}
B.~Barber, D.~K\"{u}hn, A.~Lo, and D.~Osthus, \emph{Edge-decompositions of graphs with high minimum degree}, Adv. Math. \textbf{288} (2016), 337--385.

\bibitem{barber_kuehn_lo_osthus_taylor:2017}
B.~Barber, D.~K\"{u}hn, A.~Lo, D.~Osthus, and A.~Taylor, \emph{Clique decompositions of multipartite graphs and completion of {L}atin squares}, J. Combin. Theory Ser. A \textbf{151} (2017), 146--201.

\bibitem{bowditch_dukes:2019}
F.~C. Bowditch and P.~J. Dukes, \emph{Fractional triangle decompositions of dense 3-partite graphs}, J. Comb. \textbf{10} (2019), 255--282.

\bibitem{bowtell_keevash:2021}
C.~Bowtell and P.~Keevash, \emph{The $n$-queens problem}, arXiv:2109.08083.

\bibitem{bucic_kwan_pokrovskiy_sudakov:2020}
M.~Buci\'{c}, M.~Kwan, A.~Pokrovskiy, and B.~Sudakov, \emph{Halfway to {R}ota's basis conjecture}, Int. Math. Res. Not. IMRN  (2020), 8007--8026.

\bibitem{cayley:1889}
A.~Cayley, \emph{A theorem on trees}, Quart. J. Math. \textbf{23} (1889), 376--378.

\bibitem{delcourt_henderson_lesgourgues_postle:2025}
M.~Delcourt, C.~Henderson, T.~Lesgourgues, and L.~Postle, \emph{Erd{\H{o}}s meets {N}ash-{W}illiams}, arXiv:2507.23624.

\bibitem{delcourt_postle:2024}
M.~Delcourt and L.~Postle, \emph{Refined absorption: A new proof of the existence conjecture}, arXiv:2402.17855.

\bibitem{delcourt_postle:2026}
M.~Delcourt and L.~Postle, \emph{A proof of {N}ash-{W}illiams' conjecture}, arXiv:2606.11178.

\bibitem{dong_geelen:2019}
S.~Dong and J.~Geelen, \emph{Improved bounds for {R}ota's basis conjecture}, Combinatorica \textbf{39} (2019), 265--272.

\bibitem{drisko:1997}
A.~A. Drisko, \emph{On the number of even and odd {L}atin squares of order {$p+1$}}, Adv. Math. \textbf{128} (1997), 20--35.

\bibitem{ehard_glock_joos:2020}
S.~Ehard, S.~Glock, and F.~Joos, \emph{Pseudorandom hypergraph matchings}, Combin. Probab. Comput. \textbf{29} (2020), 868--885.

\bibitem{fountoulakis_kang_makai:2020}
N.~Fountoulakis, M.~Kang, and T.~Makai, \emph{Resolution of a conjecture on majority dynamics: rapid stabilization in dense random graphs}, Random Structures Algorithms \textbf{57} (2020), 1134--1156.

\bibitem{geelen_humphries:2006}
J.~Geelen and P.~J. Humphries, \emph{Rota's basis conjecture for paving matroids}, SIAM J. Discrete Math. \textbf{20} (2006), 1042--1045.

\bibitem{geelen_webb:2007}
J.~Geelen and K.~Webb, \emph{On {R}ota's basis conjecture}, SIAM J. Discrete Math. \textbf{21} (2007), 802--804.

\bibitem{glock_kuehn_lo_montgomery_osthus:2019}
S.~Glock, D.~K\"{u}hn, A.~Lo, R.~Montgomery, and D.~Osthus, \emph{On the decomposition threshold of a given graph}, J. Combin. Theory Ser. B \textbf{139} (2019), 47--127.

\bibitem{glock_kuehn_lo_osthus:2023}
S.~Glock, D.~K\"{u}hn, A.~Lo, and D.~Osthus, \emph{The existence of designs via iterative absorption: hypergraph {$F$}-designs for arbitrary {$F$}}, Mem. Amer. Math. Soc. \textbf{284} (2023), v+131.

\bibitem{glynn:2010}
D.~G. Glynn, \emph{The conjectures of {A}lon-{T}arsi and {R}ota in dimension prime minus one}, SIAM J. Discrete Math. \textbf{24} (2010), 394--399.

\bibitem{henderson_postle:2025}
C.~Henderson and L.~Postle, \emph{On the hypergraph {N}ash-{W}illiams' conjecture}, arXiv:2512.04071.

\bibitem{hoeffding:1963}
W.~Hoeffding, \emph{Probability inequalities for sums of bounded random variables}, J. Amer. Statist. Assoc. \textbf{58} (1963), 13--30.

\bibitem{huang_rota:1989}
R.~Huang and G.-C. Rota, \emph{On the relations of various conjectures on {L}atin squares and straightening coefficients}, Discrete Math. \textbf{128} (1994), 225--236.

\bibitem{jain_pham:2024}
V.~Jain and H.~T. Pham, \emph{Optimal thresholds for {L}atin squares, {S}teiner triple systems, and edge colorings}, in \emph{Proceedings of the 2024 {A}nnual {ACM}-{SIAM} {S}ymposium on {D}iscrete {A}lgorithms ({SODA})}, SIAM, Philadelphia, PA (2024), 1425--1436.

\bibitem{joos_kim_kuehn_osthus:2019}
F.~Joos, J.~Kim, D.~K\"{u}hn, and D.~Osthus, \emph{Optimal packings of bounded degree trees}, J. Eur. Math. Soc. (JEMS) \textbf{21} (2019), 3573--3647.

\bibitem{keevash:2018}
P.~Keevash, \emph{The existence of designs {II}}, arXiv:1802.05900.

\bibitem{keevash:2019}
P.~Keevash, \emph{Coloured and directed designs}, in \emph{Building bridges {II}---mathematics of {L}\'{a}szl\'{o} {L}ov\'{a}sz}, vol.~28 of \emph{Bolyai Soc. Math. Stud.}, Springer, Berlin ([2019] \copyright 2019), 279--315.

\bibitem{keevash:2022}
P.~Keevash, \emph{The optimal edge-colouring threshold}, arXiv:2212.04397.

\bibitem{keevash:2014}
P.~Keevash, \emph{The existence of designs}, arXiv:1401.3665.

\bibitem{kirkman:1847}
T.~P. Kirkman, \emph{On a problem in combinatorics}, Cambridge and Dublin Math. J. \textbf{2} (1847), 191--204.

\bibitem{knox_kuehn_osthus:2015}
F.~Knox, D.~K\"{u}hn, and D.~Osthus, \emph{Edge-disjoint {H}amilton cycles in random graphs}, Random Structures Algorithms \textbf{46} (2015), 397--445.

\bibitem{kuehn_osthus:2013}
D.~K\"{u}hn and D.~Osthus, \emph{Hamilton decompositions of regular expanders: a proof of {K}elly's conjecture for large tournaments}, Adv. Math. \textbf{237} (2013), 62--146.

\bibitem{kwan_sah_sawhney_simkin:2023}
M.~Kwan, A.~Sah, M.~Sawhney, and M.~Simkin, \emph{Substructures in {L}atin squares}, Israel J. Math. \textbf{256} (2023), 363--416.

\bibitem{kwan_sah_sawhney_simkin:2024}
M.~Kwan, A.~Sah, M.~Sawhney, and M.~Simkin, \emph{High-girth {S}teiner triple systems}, Ann. of Math. (2) \textbf{200} (2024), 1059--1156.

\bibitem{montgomery:2017}
R.~Montgomery, \emph{Fractional clique decompositions of dense partite graphs}, Combin. Probab. Comput. \textbf{26} (2017), 911--943.

\bibitem{montgomery:2024}
R.~Montgomery, \emph{Transversals in {L}atin squares}, in \emph{Surveys in combinatorics 2024}, vol. 493 of \emph{London Math. Soc. Lecture Note Ser.}, Cambridge Univ. Press, Cambridge (2024), 131--158.

\bibitem{montgomery_sauermann:2025}
R.~Montgomery and L.~Sauermann, \emph{Asymptotically-tight packing and covering with transversal bases in {R}ota's basis conjecture}, arXiv:2508.05601.

\bibitem{onn:1997}
S.~Onn, \emph{A colorful determinantal identity, a conjecture of {R}ota, and {L}atin squares}, Amer. Math. Monthly \textbf{104} (1997), 156--159.

\bibitem{piga_sanhueza-matamala:2023}
S.~Piga and N.~Sanhueza-Matamala, \emph{Cycle decompositions in 3-uniform hypergraphs}, Combinatorica \textbf{43} (2023), 1--36.

\bibitem{pokrovskiy:2022}
A.~Pokrovskiy, \emph{Rainbow subgraphs and their applications}, in \emph{Surveys in combinatorics 2022}, vol. 481 of \emph{London Math. Soc. Lecture Note Ser.}, Cambridge Univ. Press, Cambridge (2022), 191--214.

\bibitem{pokrovskiy:2025}
A.~Pokrovskiy, \emph{Rota's basis conjecture holds asymptotically}, Proc. Amer. Math. Soc. \textbf{153} (2025), 4101--4118.

\bibitem{polymath12}
D.~H.~J. Polymath, \emph{Rota's basis conjecture: Polymath 12}, Polymath Wiki Page, \url{https://polymathprojects.org/2017/03/06/rotas-basis-conjecture-polymath-12-2/}.

\bibitem{pruefer:1918}
H.~Prüfer, \emph{Neuer {B}eweis eines {S}atzes über {P}ermutationen}, Arch. Math. Phys. \textbf{27} (1918), 742--744.

\bibitem{sauermann:2024}
L.~Sauermann, \emph{Rota's basis conjecture holds for random bases of vector spaces}, European J. Combin. \textbf{121} (2024), Paper No. 103836, 18.

\bibitem{shamir_sudakov:2017}
E.~Shamir and B.~Sudakov, \emph{Two-sided, unbiased version of {H}all's marriage theorem}, Amer. Math. Monthly \textbf{124} (2017), 79--80.

\bibitem{sudakov:2024}
B.~Sudakov, \emph{Restricted subgraphs of edge-colored graphs and applications}, arXiv:2412.13945.

\bibitem{wild:1994}
M.~Wild, \emph{On {R}ota's problem about {$n$} bases in a rank {$n$} matroid}, Adv. Math. \textbf{108} (1994), 336--345.

\bibitem{wilson:1972}
R.~M. Wilson, \emph{An existence theory for pairwise balanced designs. {I}. {C}omposition theorems and morphisms}, J. Combinatorial Theory Ser. A \textbf{13} (1972), 220--245.

\bibitem{wilson:1972b}
R.~M. Wilson, \emph{An existence theory for pairwise balanced designs. {II}. {T}he structure of {PBD}-closed sets and the existence conjectures}, J. Combinatorial Theory Ser. A \textbf{13} (1972), 246--273.

\bibitem{wilson:1975}
R.~M. Wilson, \emph{An existence theory for pairwise balanced designs. {III}. {P}roof of the existence conjectures}, J. Combinatorial Theory Ser. A \textbf{18} (1975), 71--79.

\end{thebibliography}
\end{document}